\PassOptionsToPackage{hypertexnames=false}{hyperref}
\documentclass[pdflatex,sn-mathphys-num]{sn-jnl}
\usepackage{amsmath,amssymb,mathtools}
\usepackage{graphicx}
\usepackage{placeins}
\usepackage{tikz}
\IfFileExists{algpseudocode.sty}{\usepackage{algpseudocode}}{\usepackage{arxiv-pseudocode}}
\usepackage{graphicx,booktabs,array,float,enumitem,placeins,xcolor}
\usepackage[T1]{fontenc}
\usepackage{mathptmx}

\usepackage[expansion=false]{microtype}
\usepackage{tikz}
\usetikzlibrary{arrows.meta,positioning,fit,calc,backgrounds}
\definecolor{RedEdge}{HTML}{AA4038}
\definecolor{BlueEdge}{HTML}{285F8C}
\definecolor{Accent}{HTML}{007C83}
\definecolor{Ink}{HTML}{27343C}
\definecolor{Quiet}{HTML}{676E73}
\tikzset{>=Stealth, every picture/.style={font=\small},
  vertex/.style={circle,draw=Ink,line width=.65pt,fill=white,inner sep=1.4pt,minimum size=6.0mm},
  fixed/.style={vertex,rectangle,rounded corners=1pt,fill=black!10},
  assignment/.style={->,draw=Ink,line width=.8pt},
  rededge/.style={draw=RedEdge,line width=1.1pt},
  blueedge/.style={draw=BlueEdge,densely dashed,line width=1.1pt},
  conflict/.style={draw=Ink,line width=1.25pt,double=white,double distance=.55pt},
  dep/.style={->,dashed,draw=Accent,line width=.9pt},
  component/.style={draw=Ink!70,rounded corners=2pt,inner sep=5pt,line width=.6pt},
  group/.style={draw=Accent,densely dotted,rounded corners=3pt,line width=1pt,inner sep=8pt},
  panel/.style={font=\small\bfseries,anchor=west},
  heading/.style={font=\small,anchor=north,align=center}}
\definecolor{PlotInk}{HTML}{172C3C}
\definecolor{PlotSlate}{HTML}{536578}
\definecolor{PlotTeal}{HTML}{006E72}
\definecolor{PlotRust}{HTML}{BE501E}
\definecolor{PlotViolet}{HTML}{744E94}
\definecolor{PlotBlue}{HTML}{245C99}
\definecolor{PlotGrid}{HTML}{D6E0E6}
\definecolor{PlotLink}{HTML}{96AEBB}
\definecolor{PlotRule}{HTML}{B7C7CE}
\definecolor{PlotBand}{HTML}{D6E8E8}
\definecolor{PlotShade}{HTML}{DBEBEB}
\definecolor{plot7EB5B7}{HTML}{7EB5B7}
\definecolor{plotF5F9F9}{HTML}{F5F9F9}
\definecolor{plotC35C2E}{HTML}{C35C2E}
\definecolor{plot9EA8B3}{HTML}{9EA8B3}
\definecolor{plot91C0C2}{HTML}{91C0C2}
\definecolor{plotCD7953}{HTML}{CD7953}
\definecolor{plotFCF8F6}{HTML}{FCF8F6}
\definecolor{plotEAECEE}{HTML}{EAECEE}
\definecolor{plotD28562}{HTML}{D28562}
\definecolor{plotE3B39E}{HTML}{E3B39E}
\definecolor{plotDA9C80}{HTML}{DA9C80}
\definecolor{plotB5BCC5}{HTML}{B5BCC5}
\definecolor{plot3B9093}{HTML}{3B9093}
\definecolor{plot388E91}{HTML}{388E91}
\definecolor{plot84B9BB}{HTML}{84B9BB}
\definecolor{plot7DB5B7}{HTML}{7DB5B7}
\definecolor{plotA2CACB}{HTML}{A2CACB}
\definecolor{plotE7BFAD}{HTML}{E7BFAD}
\definecolor{plotA7B1BA}{HTML}{A7B1BA}
\definecolor{plot96C3C5}{HTML}{96C3C5}
\definecolor{plotA3ADB7}{HTML}{A3ADB7}
\definecolor{plotACB5BE}{HTML}{ACB5BE}
\definecolor{plotB2BAC2}{HTML}{B2BAC2}
\definecolor{plotC0C7CE}{HTML}{C0C7CE}
\definecolor{plotF1F5F7}{HTML}{F1F5F7}
\definecolor{plotC4DEDF}{HTML}{C4DEDF}
\definecolor{plotCDDAE8}{HTML}{CDDAE8}
\definecolor{plotD7DCE0}{HTML}{D7DCE0}
\definecolor{plot479799}{HTML}{479799}
\definecolor{plotF2F5F6}{HTML}{F2F5F6}
\definecolor{plotF1D8CE}{HTML}{F1D8CE}
\definecolor{plotBDD9DA}{HTML}{BDD9DA}
\tikzset{
  coap chart/.style={x=1bp,y=1bp,line join=round,
    every node/.style={inner sep=0pt,outer sep=0pt,text=PlotInk}},
  plot text/.style={font=\normalfont\fontsize{#1bp}{#1bp}\selectfont}
}
\def\PlotDisc(#1,#2){%
  \pgfpathcircle{\pgfqpoint{#1bp}{#2bp}}{\PointRadius}\pgfusepathqfill}
\def\PlotDiamond(#1,#2){%
  \pgfpathmoveto{\pgfqpoint{#1bp}{\dimexpr#2bp+\PointRadius\relax}}%
  \pgfpathlineto{\pgfqpoint{\dimexpr#1bp+\PointRadius\relax}{#2bp}}%
  \pgfpathlineto{\pgfqpoint{#1bp}{\dimexpr#2bp-\PointRadius\relax}}%
  \pgfpathlineto{\pgfqpoint{\dimexpr#1bp-\PointRadius\relax}{#2bp}}%
  \pgfpathclose\pgfusepathqfill}
\def\PlotTriangle(#1,#2){%
  \pgfpathmoveto{\pgfqpoint{#1bp}{\dimexpr#2bp+\PointRadius\relax}}%
  \pgfpathlineto{\pgfqpoint{\dimexpr#1bp-\PointRadius\relax}{\dimexpr#2bp-\PointRadius\relax}}%
  \pgfpathlineto{\pgfqpoint{\dimexpr#1bp+\PointRadius\relax}{\dimexpr#2bp-\PointRadius\relax}}%
  \pgfpathclose\pgfusepathqfill}
\floatstyle{ruled}
\newfloat{algorithm}{tbp}{loa}
\floatname{algorithm}{Algorithm}
\theoremstyle{thmstyleone}
\newtheorem{theorem}{Theorem}
\newtheorem{lemma}[theorem]{Lemma}
\newtheorem{proposition}[theorem]{Proposition}
\newtheorem{corollary}[theorem]{Corollary}
\newtheorem{conjecture}[theorem]{Conjecture}
\newtheorem{claim}{Claim}
\theoremstyle{thmstylethree}
\newtheorem{example}[theorem]{Example}
\DeclareMathOperator{\supp}{supp}
\DeclareMathOperator{\OPT}{OPT}
\DeclareMathOperator{\dom}{dom}
\DeclareMathOperator{\im}{im}
\newcommand{\ind}{\mathbf{1}}
\newcommand{\ceil}[1]{\left\lceil #1\right\rceil}
\newcommand{\base}{\textup{Base}}
\newcommand{\dz}{\textup{DZ}}
\newcommand{\dc}{\textup{DC}}
\newcommand{\dtwo}{\textup{D2}}
\newcommand{\zfull}{\textup{ZF}}
\newcommand{\ranked}{\textup{Ranked}}
\providecommand{\doi}[1]{\url{https://doi.org/#1}}
\setlist[enumerate]{topsep=3pt,itemsep=2pt,parsep=0pt,leftmargin=*,label=\textup{(\roman*)}}
\setlist[itemize]{topsep=3pt,itemsep=2pt,parsep=0pt,leftmargin=*}
\renewcommand{\tablebodyfont}{\normalfont\fontsize{9bp}{10.7bp}\selectfont}

\hypersetup{bookmarksdepth=2,colorlinks=true,citecolor=blue!45!black,linkcolor=blue!45!black,urlcolor=blue!45!black,pdftitle={Untangling graph packings with minimum recourse},pdfauthor={Manting Guo, Peiru Kuang, Yan Wang}}

\begin{document}
\raggedbottom
\title{Untangling graph packings with minimum recourse}
\author{\fnm{Manting} \sur{Guo}}
\author{\fnm{Peiru} \sur{Kuang}}
\author{\fnm{Yan} \sur{Wang}}

\abstract{
In dynamic assignment problems, modifying an existing solution can be costly. Even a single conflict may require extensive reassignment. In this paper, we study the minimum-recourse graph packing problem. Given two graphs on the same vertex set, the objective is to make them edge-disjoint by moving as few vertices as possible while keeping a prescribed subset of vertices fixed. We show that the decision version is NP-complete even for instances that admit a packing. We establish a sharp degree condition under which the minimum recourse is at most twice the minimum number of free vertices needed to cover all common edges.
In general, even a single conflict can force arbitrarily many vertices to move. We develop an exact algorithm and a local search heuristic. The exact algorithm exploits the restrictions imposed by fixed vertices to decompose the problem into independent subproblems subject to an overall recourse budget. The heuristic searches for short cyclic exchanges that eliminate conflicts without introducing new ones and verifies each repair by updating only the affected adjacency lists.
Extensive experiments on large graphs from three public
collections are complemented by targeted tests on synthetic
instances. Decomposition roughly halves the median running
time on instances built from independent copies.
Cycle search is particularly effective at high packing loads.
On SuiteSparse instances, the local search heuristic achieves a median speedup of $2.26\times$ over a baseline combining safe transpositions, cycle search and tabu search, increasing to $3.66\times$ at high packing loads. At least $95.5\%$ of the first repairs found by the heuristic are provably optimal. For interacting conflicts, our selection rule favors exchanges that reuse previously moved vertices and eliminate more conflicts. Compared with a fixed vertex order, it more than doubles the number of instances solved to optimality and reduces the average optimality gap by approximately $65\%$.
}

\maketitle

\section{Introduction}\label{sec:intro}

A small change in the constraints of an assignment problem may require extensive changes to an existing solution. When reassignment is costly, it is desirable to restore feasibility while retaining as much of the original assignment as possible. Consider, for example, a warehouse in which each storage location holds exactly one item. Incompatible items must be stored in nonadjacent locations~\cite{oncan}. Suppose that two items in adjacent locations become incompatible. Swapping them leaves the conflict unresolved, while exchanging either with a third item may create new conflicts. If certain items must remain in place, what is the minimum number of items that must be moved to restore feasibility?

We formulate this problem in terms of graph packing. Let $V$ be the set of storage locations and identify each item with its current location. Define two graphs $R$ and $B$ on $V$, where the edges of $R$ represent pairs of incompatible items and those of $B$ represent pairs of adjacent locations. A permutation $\pi$ of $V$ assigns the item at location $v$ to location $\pi(v)$. Given a prescribed set $F\subseteq V$ of items that must remain in place, we call $\pi$ a \emph{repair} if it fixes $F$ pointwise and makes $\pi(R)$ and $B$ edge-disjoint. The \emph{recourse} of a repair is the number of vertices it moves. The \emph{minimum-recourse graph packing problem} asks for a repair of minimum recourse. We denote this minimum by $\OPT(R,B,F)$.

Let $H=(V,E(R)\cap E(B))$ be the \emph{conflict graph} and let $P=V\setminus F$ be the set of \emph{free vertices}. Every repair must move at least one endpoint of each edge of $H$. Thus, the vertices moved by a repair form a vertex cover of $H$ contained in $P$. Denoting the minimum size of such a cover by $\tau=\tau_P(H)$, we obtain the lower bound $\tau\leq\OPT(R,B,F)$. We investigate the tightness of this bound and develop algorithms that exploit the structure of the problem to find repairs with low recourse.

\subsection{Related work}

The study of graph packing dates back to the 1970s. Two graphs $R$ and $B$ of order $n$ are said to \emph{pack} if they admit copies on the same vertex set with disjoint edge sets. Write $a=\Delta(R)$, $b=\Delta(B)$ and $d=\min\{a,b\}$. Catlin~\cite{catlin} and Sauer and Spencer~\cite{sauer} proved that $R$ and $B$ pack whenever $2ab<n$. Bollob\'as and Eldridge~\cite{bollobas} and, independently, Catlin~\cite{catlinthesis} proposed the following conjecture.

\begin{conjecture}[Bollob\'as--Eldridge--Catlin]\label{conj:bec}
Let $R$ and $B$ be two graphs of order $n$. If $(\Delta(R)+1)(\Delta(B)+1)\leq n+1$, then $R$ and $B$ pack.
\end{conjecture}

Several results have narrowed the gap between these bounds. Kaul, Kostochka and Yu~\cite{kaulyu} showed that $(a+1)(b+1)\leq 0.6n+1$ suffices when $d\geq300$. Cames van Batenburg and Kang~\cite{CBK} established further cases under restrictions on codegrees and maximum degrees. Kim and Liu~\cite{kimliu} established the asymptotic form of the conjecture. For every fixed $0<r<1$, they showed that $ab\leq(1-r)n$ suffices when $d$ is sufficiently large. They also proved Conjecture~\ref{conj:bec} for bounded $d$ and sufficiently large $n$.

List packing~\cite{gyori} extends classical graph packing by restricting the possible images of individual vertices. This includes the case where a prescribed set of vertices remains fixed. In our setting, the current assignment provides a further structure. The objective is to find a packing with minimum recourse.
The number of overlapping edges can be expressed as a quadratic assignment objective~\cite{koopmans,lawler}. Relaxation approaches include semidefinite programming for sparse graphs~\cite{bravo} and proximal DC programming~\cite{jiang}. Seeded graph matching~\cite{fishkind} also allows prescribed assignments while minimizing disagreement between graphs. Our problem requires zero overlap and minimizes the number of moved vertices. This leads to an assignment problem with conflicts~\cite{oncan}. Two assignments are incompatible precisely when their sources form an edge of $R$ and their targets form an edge of $B$. We exploit this structure to decompose the feasible set.

The cost of modifying an existing solution arises in rescheduling~\cite{vieira}, timetable repair with minimum perturbation~\cite{lindahl} and combinatorial reoptimization~\cite{schieber}. Dynamic graph coloring~\cite{barba} also considers the number of changes after graph updates. In our setting, each repair starts from the latest assignment. Its recourse counts the distinct vertices used during the repair.
Under the degree condition of Kim and Liu, we show that all conflicts at a given free vertex can be eliminated by moving a bounded number of vertices, even when a small positive proportion of the vertices are fixed.

\begin{theorem}\label{thm:layer}
For every $0<r<1$ there exist positive integers $D_*(r)$ and $M(r)$ and a constant $\eta(r)>0$ with the following property. Suppose that $ab\leq(1-r)n$, $d\geq D_*(r)$ and $|F|\leq\eta(r)n$. For every $w\in P$, there is a permutation $\pi$ of $V$ that fixes $F$ pointwise, moves $w$ and at most $M(r)-1$ other vertices, and leaves no common edge of $\pi(R)$ and $B$ incident with any vertex moved by $\pi$. Consequently, if $H[F]$ is edgeless, then
\[
    \tau_P(H)\leq\OPT(R,B,F)\leq M(r)\tau_P(H).
\]
\end{theorem}

The proof, together with explicit bounds on the parameters, is given in Appendix~\ref{app:bec}.

\subsection{Complexity and recourse bounds}

The minimum recourse problem remains difficult even when the existence of a repair is guaranteed. Deciding whether $\OPT(R,B,F)\leq K$ is NP-complete even when $F=\varnothing$, $n=2ab+1$, $B$ consists of a clique and isolated vertices, and $R$ is a $2$-connected triangle-free graph with minimum degree two and maximum degree three. Every such instance admits a repair and satisfies $\OPT(R,B,F)=2\tau$ (Theorem~\ref{thm:hard}).

Suppose that every conflict has a free endpoint and let $p=|P|$. If $p>2ab$, we can turn any cover of the conflicts by $k$ free vertices into a repair using at most $k$ transpositions. The construction adapts switching arguments from graph packing~\cite{kaulyu,CBK} and yields
\[
    \tau\leq\OPT(R,B,F)\leq 2\tau.
\]
Theorem~\ref{thm:positive} gives a sharper condition in terms of the number of free neighbors. At $p=2ab$, a single conflict may require three vertices to move (Appendix~\ref{app:sharp}).

Under the degree condition, approximating the cover within a factor of two gives a polynomial time $4$-approximation for minimum recourse. The ratio improves to two whenever a minimum cover in $P$ can be found in polynomial time. Finding a repair that moves at most $2\tau$ vertices is itself NP-hard.

A single conflict can also require a much larger repair. Even $p\geq(a+1)(b+1)$ does not guarantee constant recourse. For every $d\geq3$, we construct a feasible instance with $a=b=d$, $p=(d+1)^2$ and a single conflict for which the minimum recourse is $\lceil(d+1)/2\rceil$ (Theorem~\ref{thm:fixed-obstruction}). These results motivate the study of dependencies among the cycles of a repair.

\subsection{Algorithms and computational results}

Our central idea is to solve interacting assignments jointly and repair locally wherever safe exchanges exist. We develop two complementary algorithms based on this idea.

The decomposition algorithm exploits a simple observation. If $\pi(u)=v$, every vertex in $N_R(u)\cap N_B(v)$ must move. We therefore discard the assignment $u\mapsto v$ whenever this intersection contains a fixed vertex. The remaining assignments define a digraph on $P$ whose strongly connected components are preserved by every repair. We group interacting components into independent subproblems. The minimum recourse is then the sum of the group optima (Theorem~\ref{thm:factor}). The problem is thus fixed-parameter tractable with respect to the size of the largest group containing an endpoint of a conflict (Corollary~\ref{cor:fpt}). Two branch-and-bound algorithms solve the subproblems. One branches on conflicting assignments, as in~\cite{oncan}, and the other on the set of vertices to be moved.

For online repair, we develop a heuristic based on cyclic exchanges. Such exchanges are widely used in neighborhood search~\cite{ahuja}. Neighborhood reduction and fast move evaluation are also used in graph layout~\cite{cavero}. Yang et al.~\cite{yang} study related moves on connected subgraphs in integer programming. Our algorithm searches for short directed cycles of compatible assignments. Each accepted cycle removes at least one conflict and creates none. A transposition selection rule favors previously moved vertices and exchanges that remove more conflicts. Verification requires updating only the affected adjacency lists. We also establish a limit of sequential exchanges through a six-vertex instance whose unique repair consists of two $3$-cycles that must be executed simultaneously (Example~\ref{ex:atomic}).

The computational results show substantial gains in both global optimization and online repair. On instances with independent copies, decomposition cuts the median time of support search by about half. Online experiments cover large graphs from SuiteSparse, COLOR and SNAP. On SuiteSparse, the median speedup of cycle search over the baseline exceeds two on common first repairs and approaches four at high packing loads. Over $95\%$ of its successful first repairs are certified optimal. With simultaneous conflicts, ranking transposition partners yields more than twice as many optimal repairs as selection by vertex label. The mean gap to the optimum falls by nearly two thirds.

Section~\ref{sec:model} presents the formulation and complexity results. Section~\ref{sec:structure} establishes the structural results and recourse guarantees. Sections~\ref{sec:exact} and~\ref{sec:heuristic} describe the two algorithms. Section~\ref{sec:results} reports the computational results, and Section~\ref{sec:conclusions} concludes the paper.

\section{Problem formulation and complexity}\label{sec:model}

\subsection{Problem definition and notation}\label{sec:recourse}

Let $R=(V,E_R)$ and $B=(V,E_B)$ be simple graphs on the same set of $n$ vertices. We call the edges of $R$ red and those of $B$ blue. Their common edges form the \emph{conflict graph} $H=(V,E_R\cap E_B)$. The vertices in $F\subseteq V$ are fixed. The free positions form the set $P=V\setminus F$ of size $p$. Write $a=\Delta(R)$ and $b=\Delta(B)$, and let $N_G(u)$ and $d_G(u)$ denote the \emph{neighborhood} and \emph{degree} of $u$ in $G$.

Let $\operatorname{Sym}(V)$ denote the symmetric group on $V$. Write $\mathcal P_F=\{\pi\in\operatorname{Sym}(V):\pi|_F=\mathrm{id}_F\}$. For $\pi\in\operatorname{Sym}(V)$, let $\pi(R)$ denote the graph on $V$ with edge set $E(\pi(R))=\{\pi(u)\pi(v):uv\in E_R\}$. The \emph{support} of $\pi$ is $\supp(\pi)=\{v\in V:\pi(v)\ne v\}$. We call $\pi\in\mathcal P_F$ a \emph{repair} if $E(\pi(R))\cap E_B=\varnothing$.

The \emph{recourse} of a repair $\pi$ is the number of vertices it moves, $|\supp(\pi)|$. The \emph{minimum recourse} is
\begin{equation}\label{eq:initial}
    \OPT(R,B,F)
    =\min\bigl\{|\supp(\pi)|:\pi\in\mathcal P_F,\,
    E(\pi(R))\cap E_B=\varnothing\bigr\},
\end{equation}
where $\min\varnothing=+\infty$.
The \emph{minimum-recourse graph packing problem} asks for a repair of minimum recourse or a certificate of infeasibility.

\begin{figure}[htbp]
\centering
\definecolor{rpInk}{HTML}{27343C}
\definecolor{rpRed}{HTML}{AA4038}
\definecolor{rpBlue}{HTML}{285F8C}
\definecolor{rpTeal}{HTML}{007C83}
\resizebox{.98\linewidth}{!}{%
\begin{tikzpicture}[
  font=\small, line cap=round,
  rp vertex/.style={circle,draw=rpInk,text=rpInk,fill=white,
    line width=.65pt,minimum size=5.9mm,inner sep=0pt},
  rp moved/.style={rp vertex,draw=rpTeal,fill=rpTeal!16,
    text=rpInk,line width=.95pt},
  rp fixed/.style={rp vertex,rectangle,rounded corners=.65pt,fill=black!11},
  rp red/.style={draw=rpRed,line width=1.15pt},
  rp blue/.style={draw=rpBlue,line width=1.1pt,dash pattern=on 3pt off 2pt},
  rp title/.style={text=rpInk,font=\small\bfseries,text height=1.7ex,text depth=.5ex},
  rp note/.style={text=rpInk,text height=1.7ex,text depth=.5ex},
  rp key/.style={anchor=west,text=rpInk,inner sep=0pt}
]
\newcommand{\rpVertices}[4]{%
  \begin{scope}[xshift=#2cm]
    \node[#3] (rp#1-1) at (-.74, 1.06) {1};
    \node[#4] (rp#1-2) at (-.74,-1.06) {2};
    \node[#3] (rp#1-3) at ( .74,-1.06) {3};
    \node[#4] (rp#1-4) at ( .74, 1.06) {4};
    \node[rp fixed] (rp#1-5) at (-1.52,0) {5};
    \node[rp fixed] (rp#1-6) at ( 1.52,0) {6};
  \end{scope}%
}
\rpVertices{a}{-4.38}{rp vertex}{rp vertex}
\node[rp title] at (-4.38,1.87) {(a)\enspace Initial state};
\foreach \u/\v in {1/5,3/6}{
  \draw[rp red]  (rpa-\u) to[bend right=10] (rpa-\v);
  \draw[rp blue] (rpa-\u) to[bend left=10]  (rpa-\v);
}
\node[rp note] at (-4.38,-1.86) {Two conflicts};

\rpVertices{b}{0}{rp moved}{rp vertex}
\node[rp title] at (0,1.87) {(b)\enspace $\pi=(1,3)$};
\draw[rp blue] (rpb-1)--(rpb-5) (rpb-3)--(rpb-6);
\draw[rp red]  (rpb-3)--(rpb-5) (rpb-1)--(rpb-6);
\node[rp note] at (0,-1.86) {Recourse 2 (optimal)};

\rpVertices{c}{4.38}{rp moved}{rp moved}
\node[rp title] at (4.38,1.87) {(c)\enspace $\sigma=(1,2)(3,4)$};
\draw[rp blue] (rpc-1)--(rpc-5) (rpc-3)--(rpc-6);
\draw[rp red]  (rpc-2)--(rpc-5) (rpc-4)--(rpc-6);
\node[rp note] at (4.38,-1.86) {Recourse 4};

\draw[rp red] (-5.32,-2.66)--(-4.64,-2.66);
\node[rp key] at (-4.47,-2.66) {Red edge};
\draw[rp blue] (-2.70,-2.66)--(-2.02,-2.66);
\node[rp key] at (-1.85,-2.66) {Blue edge};
\node[rp moved,minimum size=3.4mm] at (.25,-2.66) {};
\node[rp key] at (.60,-2.66) {Moved vertex};
\node[rp fixed,minimum size=3.4mm] at (3.36,-2.66) {};
\node[rp key] at (3.71,-2.66) {Fixed vertex};
\end{tikzpicture}%
}
\caption{Two repairs with $F=\{5,6\}$. In (a), the edges $15$ and $36$ belong to both graphs. The optimal repair in (b) moves only $1$ and $3$, whereas the repair in (c) moves all four vertices outside $F$.}
\label{fig:recourse}
\end{figure}
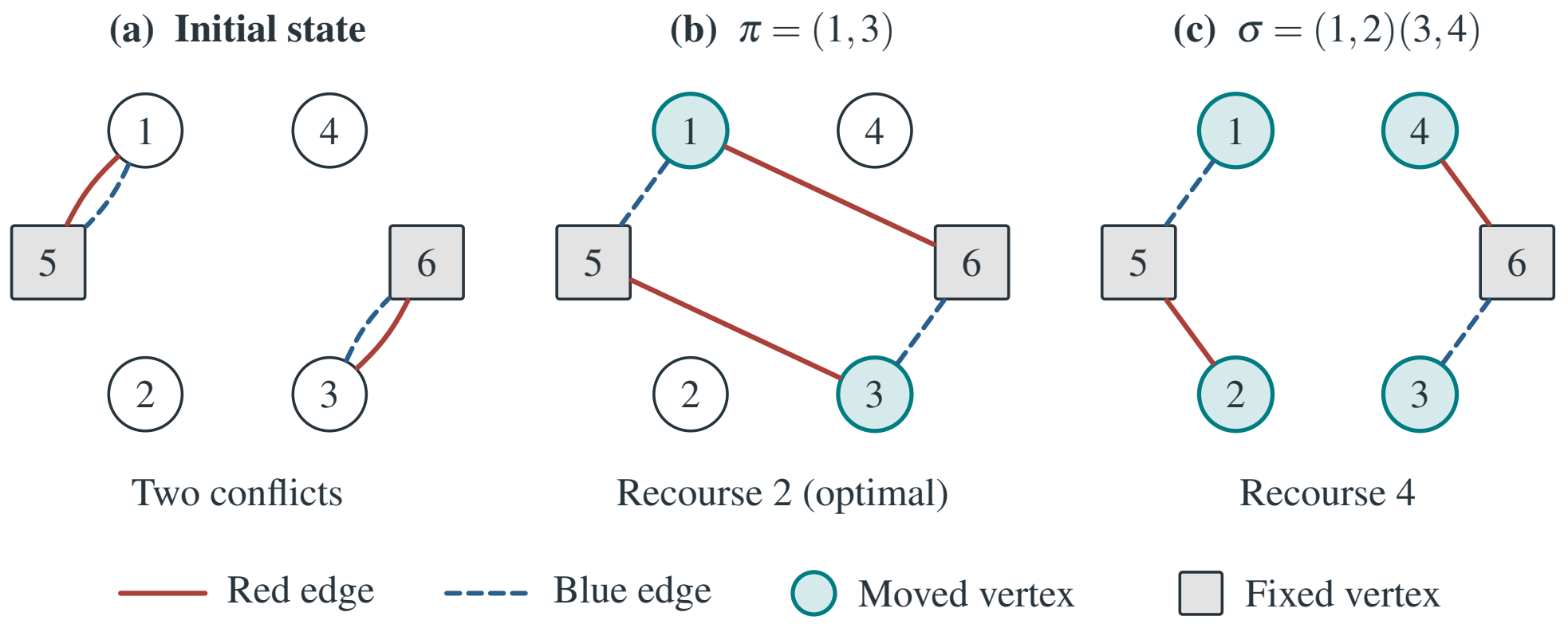

\begin{example}\label{ex:recourse}
Let $V=\{1,\ldots,6\}$, $F=\{5,6\}$ and $E_R=E_B=\{15,36\}$. Since $5$ and $6$ are fixed, every repair $\pi$ satisfies $\{1,3\}\subseteq\supp(\pi)$. The transposition $\pi=(1,3)$ yields $E(\pi(R))=\{35,16\}$. Hence $\OPT(R,B,F)=2$. The permutation $\sigma=(1,2)(3,4)$ is also a repair, since $E(\sigma(R))=\{25,46\}$, but $|\supp(\sigma)|=4$.
The two repairs are illustrated in Fig.~\ref{fig:recourse}.
\end{example}

A repair can be realized by a sequence of transpositions. Let $\Gamma=(\gamma_1,\ldots,\gamma_m)$ be a sequence of transpositions of vertices in $P$, and let $\pi_\Gamma=\gamma_m\circ\cdots\circ\gamma_1$ be the resulting permutation. We define the \emph{recourse} of $\Gamma$ to be
\begin{equation}\label{eq:sequence-recourse}
    \operatorname{rec}(\Gamma)
    =\left|\bigcup_{j=1}^{m}\supp(\gamma_j)\right|.
\end{equation}
Each vertex counts once, even if it moves several times. Thus $|\supp(\pi_\Gamma)|\leq\operatorname{rec}(\Gamma)$. The inequality can be strict. For instance, the sequence $\Gamma=((1,2),(2,3),(1,2))$ satisfies $\pi_\Gamma=(1,3)$ and $\operatorname{rec}(\Gamma)=3$.

After a sequence of transpositions, let $R$ denote the current red graph and $T\subseteq P$ the set of vertices moved so far. For the current instance $(R,B,F,T)$, we define
\begin{equation}\label{eq:objective}
    \OPT(R,B,F,T)
    =\min\bigl\{|T\cup\supp(\pi)|:\pi\in\mathcal P_F,\,
    E(\pi(R))\cap E_B=\varnothing\bigr\}.
\end{equation}
In particular, $\OPT(R,B,F,\varnothing)=\OPT(R,B,F)$. Given a budget $K$, the \emph{budgeted decision problem} asks whether $\OPT(R,B,F,T)\leq K$.

\begin{proposition}\label{prop:cost}
Suppose that any two vertices in $P$ may be exchanged and that feasibility is required only at the end of the repair. For every repair $\pi$ of $(R,B,F)$, the minimum additional recourse required to realize $\pi$ is $|\supp(\pi)\setminus T|$. Consequently, the minimum total recourse over all completions of the prescribed prefix is $\OPT(R,B,F,T)$.
\end{proposition}

\begin{proof}
Let $\Gamma=(\gamma_1,\ldots,\gamma_m)$ be a sequence of transpositions such that $\gamma_m\circ\cdots\circ\gamma_1=\pi$. Since
$\supp(\pi)\subseteq\bigcup_{j=1}^{m}\supp(\gamma_j)$,
the additional recourse incurred by $\Gamma$ is at least $|\supp(\pi)\setminus T|$.

Conversely, by decomposing each nontrivial cycle of $\pi$ into transpositions of its vertices, we obtain a sequence $\Gamma$ such that $\bigcup_{j=1}^{m}\supp(\gamma_j)=\supp(\pi)$. Hence, the lower bound is attained. The second assertion follows from
$|T|+|\supp(\pi)\setminus T|=|T\cup\supp(\pi)|$
and \eqref{eq:objective}.
\end{proof}

Each update starts from the final assignment of the previous update. We reset $T$ to $\varnothing$ and minimize recourse for the new update. Section~\ref{sec:structure} considers sequences of exchanges that introduce no new conflicts at any step.

Table~\ref{tab:packing-notation} summarizes the main notation.

\begin{table}[htbp]
\centering
\caption{Notations}\label{tab:packing-notation}
\begin{tabular*}{0.9\linewidth}{@{\extracolsep{\fill}}ll@{}}
\toprule
Symbol & Meaning \\
\midrule
$R,B$ & Red and blue graphs on $V$ \\
$a,b$ & Maximum degrees of $R$ and $B$ \\
$F,P$ & Fixed vertices and free positions \\
$n,p$ & Sizes of $V$ and $P$ \\
$H$ & Conflict graph $(V,E_R\cap E_B)$ \\
$\mathcal P_F$ & Permutations that fix every vertex in $F$ \\
$\supp(\pi)$ & Vertices moved by $\pi$ \\
$T$ & Vertices already moved in the current update \\
$K$ & Recourse budget for the current update \\
\bottomrule
\end{tabular*}
\end{table}

\subsection{Integer programming model}\label{sec:assignment-model}

A conflict between two fixed vertices makes the instance infeasible. We therefore assume $E(H[F])=\varnothing$ in this subsection. For each $(u,v)\in P\times P$, define the \emph{obstruction set} of the assignment $\pi(u)=v$ by
\begin{equation}\label{eq:obstruction}
    L(u,v)=N_R(u)\cap N_B(v).
\end{equation}
Let $\pi$ be a repair with $\pi(u)=v$. If $w\in L(u,v)$, then $uw\in E_R$ and $vw\in E_B$. Fixing $w$ would map $uw$ to the blue edge $vw$. Thus $L(u,v)\subseteq\supp(\pi)$ and $L(u,v)\cap F=\varnothing$.

The assignments compatible with the fixed vertices form the set
\begin{equation}\label{eq:admissible}
    \mathcal A_F=\{(u,v)\in P\times P:L(u,v)\cap F=\varnothing\}.
\end{equation}
Two assignments $(u,v),(w,z)\in\mathcal A_F$ are \emph{incompatible} if $uw\in E_R$ and $vz\in E_B$. Let
\begin{equation}\label{eq:incompatible}
    \mathcal I=\bigl\{\{(u,v),(w,z)\}:(u,v),(w,z)\in\mathcal A_F,\,
    uw\in E_R,\,vz\in E_B\bigr\}
\end{equation}
denote the set of all incompatible pairs of assignments.

For each $(u,v)\in\mathcal A_F$, let $x_{uv}$ indicate whether $\pi(u)=v$. Let $d_{uv}$ be the additional recourse of this assignment. Then
\(
    x_{uv}=\ind\{\pi(u)=v\},
    \quad
    d_{uv}=\ind\{u\notin T,\ u\neq v\}.
\)
The resulting binary integer program is
\begin{align}
    \min_x\quad
    & |T|+\sum_{(u,v)\in\mathcal A_F}d_{uv}x_{uv}
    \label{eq:apc}\\
    \text{s.t.}\quad
    & \sum_{v:(u,v)\in\mathcal A_F}x_{uv}=1
    && (u\in P),\label{eq:apc_rows}\\
    & \sum_{u:(u,v)\in\mathcal A_F}x_{uv}=1
    && (v\in P),\label{eq:apc_cols}\\
    & x_{uv}+x_{wz}\leq 1
    && (\{(u,v),(w,z)\}\in\mathcal I),\label{eq:apc_confs}\\
    & x_{uv}\in\{0,1\}
    && ((u,v)\in\mathcal A_F).
    \label{eq:apc_binary}
\end{align}

Constraints~\eqref{eq:apc_rows}, \eqref{eq:apc_cols} and \eqref{eq:apc_binary} define a bijection on $P$. We extend it to a permutation $\pi\in\mathcal P_F$ by setting $\pi(u)=u$ for all $u\in F$. By the definition of $\mathcal A_F$, no red edge with exactly one endpoint in $F$ is mapped to a blue edge. Constraints~\eqref{eq:apc_confs} encode pairwise incompatibilities between assignment variables~\cite{atamturk} and ensure that the same holds for every red edge with both endpoints in $P$. Together with the assumption that $E(H[F])=\varnothing$, this implies that $\pi$ is a repair. Conversely, every repair induces a feasible solution to \eqref{eq:apc_rows}--\eqref{eq:apc_binary}.

For each feasible solution $x$ and its repair $\pi$, we have
\[
    |T|+\sum_{(u,v)\in\mathcal A_F}d_{uv}x_{uv}
    =|T|+|\supp(\pi)\setminus T|
    =|T\cup\supp(\pi)|.
\]
Thus, the optimal value of \eqref{eq:apc}--\eqref{eq:apc_binary} is $\OPT(R,B,F,T)$.

Dropping constraints~\eqref{eq:apc_confs} gives a linear assignment problem. Its optimal value is a lower bound on $\OPT(R,B,F,T)$. In Section~\ref{sec:results}, we use the integer program to verify the algorithm on small instances.

\subsection{Lower bounds and computational complexity}\label{sec:lower}

For a graph $G$, a set $C\subseteq V(G)$ is a \emph{vertex cover} of $G$ if $e\cap C\neq\varnothing$ for every $e\in E(G)$. Given a set $U\subseteq V(G)$, we define
\begin{equation}\label{eq:restricted-cover}
    \tau_U(G)=\min\bigl\{|C|:C\subseteq U,\ e\cap C\neq\varnothing
    \text{ for all }e\in E(G)\bigr\},
\end{equation}
where $\min\varnothing=+\infty$. In particular, $\tau_{V(G)}(G)=\tau(G)$ is the vertex cover number of $G$. The value $\tau_P(H)$ is finite exactly when $P$ covers $H$, or equivalently, when $F$ is independent in $H$.

Every repair $\pi$ moves at least one endpoint of each edge of $H$. Otherwise, that edge would remain a conflict. Thus $\supp(\pi)\subseteq P$ covers $H$ and $|\supp(\pi)|\geq\tau_P(H)$.
If $E(H)\neq\varnothing$, every repair moves at least two vertices since a permutation cannot move just one. Hence $\OPT(R,B,F)\geq\max\{2,\tau_P(H)\}$.

For $T\subseteq P$, let $H-T=H[V\setminus T]$. Every edge of $H-T$ has both endpoints outside $T$. Thus $\supp(\pi)\setminus T$ covers $H-T$, and
\[
    |T\cup\supp(\pi)|
    =|T|+|\supp(\pi)\setminus T|
    \geq |T|+\tau_{P\setminus T}(H-T).
\]
Taking the minimum over all repairs $\pi$, we obtain
\begin{equation}\label{eq:coverbound}
    \OPT(R,B,F,T)\geq |T|+\tau_{P\setminus T}(H-T).
\end{equation}

A clique in either graph yields a second lower bound. Let $Q$ be a clique in $B$ and let $\pi$ be a repair. The set $X=\{v\in Q:\pi(v)\notin Q\}$ covers $R[Q]$, since the images of two adjacent vertices of $R$ cannot both lie in $Q$. As $\pi$ is a bijection, exactly $|X|$ vertices outside $Q$ are mapped into $Q$. Since $X\subseteq P\cap Q$, we obtain
\begin{equation}\label{eq:cliquebound}
    \OPT(R,B,F)\geq 2\tau_{P\cap Q}(R[Q]).
\end{equation}
The analogous bound for a clique in $R$ follows by applying the same argument to $\pi^{-1}$.

We next show that the lower bound in \eqref{eq:cliquebound} is attained under a sharp condition on the number of vertices outside the clique that may be moved.

\begin{proposition}\label{prop:clique-exact}
Suppose that $B$ consists of a clique $Q$ of order $b+1$ and isolated vertices. If $|P\setminus Q|\geq ab$, then
\begin{equation}\label{eq:clique-exact}
    \OPT(R,B,F)=2\tau_P(H).
\end{equation}
Moreover, if $E(H[F])=\varnothing$, a repair can be found in polynomial time.
\end{proposition}

\begin{proof}
Since $E(H)=E(R[Q])$, we have $\tau_P(H)=\tau_{P\cap Q}(R[Q])$. It follows from \eqref{eq:cliquebound} that $\OPT(R,B,F)\geq 2\tau_P(H)$. We may therefore assume that $E(H[F])=\varnothing$.

Let $C\subseteq P\cap Q$ be a vertex cover of $R[Q]$ and let $W=P\cup Q$. Then $Q\setminus C$ is an independent set in $R$ containing $F\cap Q$. We first show that $Q\setminus C$ can be extended to an independent set $I$ of order $b+1$ in $R[W]$. Indeed, for any independent set $S\subseteq W$ with $|S|\leq b$, we have
\[
    |N_R[S]|\leq (a+1)|S|\leq (a+1)b
    <|Q|+|P\setminus Q|=|W|.
\]
Hence, $W\setminus N_R[S]\neq\varnothing$, and we may greedily extend $Q\setminus C$ to the desired independent set $I$.

Since $Q\setminus C\subseteq I$ and $|I|=|Q|$, we have $Q\setminus I\subseteq C$ and $|Q\setminus I|=|I\setminus Q|$. Write $Q\setminus I=\{x_1,\ldots,x_t\}$ and $I\setminus Q=\{y_1,\ldots,y_t\}$, and define $\pi=\prod_{i=1}^{t}(x_i,y_i)$. As $Q\triangle I\subseteq P$, we have $\pi\in\mathcal P_F$. Furthermore, $\pi^{-1}(Q)=I$, and hence
\[
    E(\pi(R))\cap E_B=E(\pi(R)[Q])=\varnothing,
\]
where the last equality follows from the independence of $I$ in $R$. Thus, $\pi$ is a repair satisfying
\[
    |\supp(\pi)|=|Q\triangle I|
    =2|Q\setminus I|\leq 2|C|.
\]
Taking $C$ to be a minimum vertex cover of $R[Q]$ contained in $P\cap Q$ yields $\OPT(R,B,F)\leq 2\tau_P(H)$, proving \eqref{eq:clique-exact}.

Finally, since $E(H[F])=\varnothing$, the set $P\cap Q$ is itself a vertex cover of $R[Q]$. Taking $C=P\cap Q$ in the above construction gives a repair in polynomial time.
\end{proof}

When $F=\varnothing$, the condition $|P\setminus Q|\geq ab$ is equivalent to $n\geq(a+1)b+1$. The following construction shows that this bound is best possible even when a repair exists.

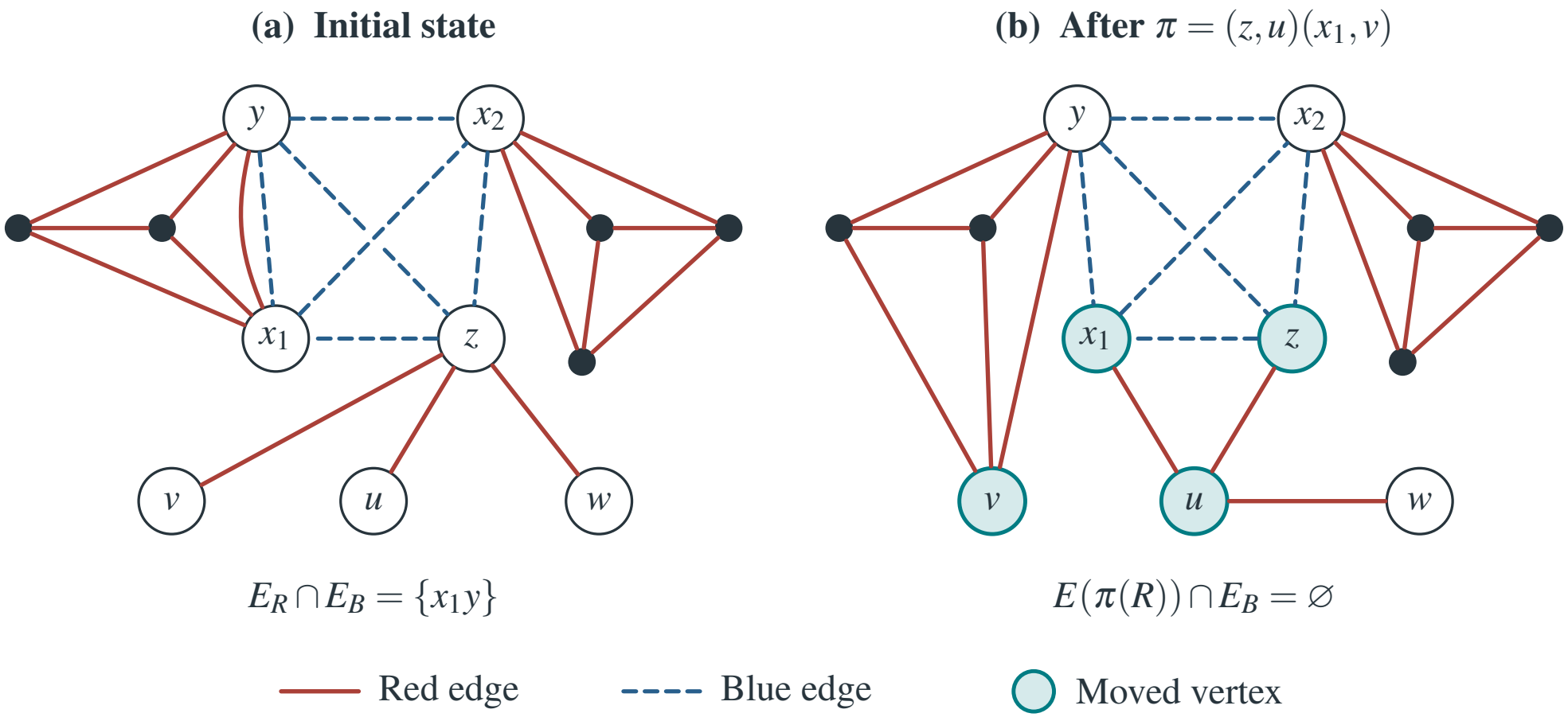
\begin{figure}[htbp]
\centering
\definecolor{scInk}{HTML}{27343C}
\definecolor{scRed}{HTML}{AA4038}
\definecolor{scBlue}{HTML}{285F8C}
\definecolor{scTeal}{HTML}{007C83}
\resizebox{.99\linewidth}{!}{%
\begin{tikzpicture}[
  font=\normalsize, line cap=round, line join=round, text=scInk,
  sc red/.style={draw=scRed,line width=1.15pt},
  sc blue/.style={draw=scBlue,line width=1.1pt,dash pattern=on 3.4pt off 2.3pt},
  sc vertex/.style={circle,draw=scInk,fill=white,line width=.7pt,
    inner sep=0pt,minimum size=6.2mm},
  sc moved/.style={sc vertex,draw=scTeal,fill=scTeal!16,line width=1.05pt},
  sc dot/.style={circle,fill=scInk,inner sep=0pt,minimum size=2.6mm},
  sc title/.style={font=\normalsize\bfseries,text height=1.8ex,text depth=.5ex},
  sc key/.style={anchor=west,inner sep=0pt}
]
\foreach \panel/\shift in {0/-3.86,1/3.86}{
  \begin{scope}[xshift=\shift cm]
    \ifnum\panel=0
      \tikzset{sc marked/.style={sc vertex}}
    \else
      \tikzset{sc marked/.style={sc moved}}
    \fi
    \node[sc vertex] (Y)  at (-1.10, 1.55) {$y$};
    \node[sc vertex] (Xb) at ( 1.10, 1.55) {$x_2$};
    \node[sc marked] (Xa) at (-0.92,-0.52) {$x_1$};
    \node[sc marked] (Z)  at ( 0.92,-0.52) {$z$};
    \node[sc marked] (V)  at (-1.90,-2.05) {$v$};
    \node[sc marked] (U)  at ( 0.00,-2.05) {$u$};
    \node[sc vertex] (W)  at ( 2.12,-2.05) {$w$};
    \node[sc dot] (L) at (-3.34, 0.52) {};
    \node[sc dot] (M) at (-1.99, 0.52) {};
    \node[sc dot] (A) at ( 3.34, 0.52) {};
    \node[sc dot] (D) at ( 1.96,-0.74) {};
    \node[sc dot] (C) at ( 2.13, 0.52) {};

    \draw[sc blue] (Y)--(Xb) (Xb)--(Z) (Z)--(Xa) (Y)--(Z);
    \fill[white] (0,.423) circle[radius=2.8pt];
    \draw[sc blue] (Xa)--(Xb) (Y)--(Xa);
    \draw[sc red] (Xb)--(A) (A)--(D) (D)--(Xb)
                  (C)--(Xb) (C)--(A) (C)--(D)
                  (Y)--(L) (L)--(M) (M)--(Y) (Z)--(U);
    \ifnum\panel=0
      \node[sc title] at (0,2.42) {(a)\enspace Initial state};
      \draw[sc red] (Y) to[bend right=18] (Xa);
      \draw[sc red] (Xa)--(L) (Xa)--(M) (Z)--(V) (Z)--(W);
      \node at (0,-2.96) {$E_R\cap E_B=\{x_1y\}$};
    \else
      \node[sc title] at (0,2.42) {(b)\enspace After $\pi=(z,u)(x_1,v)$};
      \draw[sc red] (V)--(Y) (V)--(L) (V)--(M) (U)--(Xa) (U)--(W);
      \node at (0,-2.96) {$E(\pi(R))\cap E_B=\varnothing$};
    \fi
  \end{scope}
}
\begin{scope}[xshift=2.7mm]
\draw[sc red] (-5.00,-3.84)--(-4.27,-3.84);
\node[sc key] at (-4.09,-3.84) {Red edge};
\draw[sc blue] (-1.78,-3.84)--(-1.05,-3.84);
\node[sc key] at (-.87,-3.84) {Blue edge};
\node[sc moved,minimum size=3.8mm] at (2.08,-3.84) {};
\node[sc key] at (2.47,-3.84) {Moved vertex};
\end{scope}
\end{tikzpicture}%
}
\caption{Sharpness of the order bound for $a=b=3$, $n=12$ and $F=\varnothing$. The only conflict is $x_1y$. Every repair must move at least two leaves of the star into $Q=\{x_1,y,x_2,z\}$ and two vertices out of $Q$. The repair in (b) attains this bound.}
\label{fig:clique-sharpness}
\end{figure}

Let $a,b\geq 2$ and let $R$ be the disjoint union of $b-1$ copies $G_1,\ldots,G_{b-1}$ of $K_{a+1}$ and a star $S=K_{1,a}$ with center $z$. For each $i\in\{1,\ldots,b-1\}$, choose $x_i\in V(G_i)$ and let $y\in V(G_1)\setminus\{x_1\}$. Let $Q=\{z,y,x_1,\ldots,x_{b-1}\}$ and let $B$ be the graph on $V(R)$ with $E_B=\binom{Q}{2}$. Then $n=(a+1)b$, $E(H)=\{x_1y\}$ and $\tau(H)=1$. The construction for $a=b=3$ is illustrated in Fig.~\ref{fig:clique-sharpness}.

Let $\pi$ be a repair and let $I=\pi^{-1}(Q)$. Since $I$ is an independent set of order $b+1$ in $R$ and $|I\cap V(G_i)|\leq 1$ for each $1\leq i\leq b-1$, we have
\[
    |I\cap V(S)|
    =|I|-\sum_{i=1}^{b-1}|I\cap V(G_i)|
    \geq (b+1)-(b-1)=2.
\]
Thus, $I$ contains at least two leaves of $S$, neither of which belongs to $Q$. It follows that $|\supp(\pi)|\geq |Q\triangle I|=2|I\setminus Q|\geq 4$. Conversely, let $u,v$ be two distinct leaves of $S$ and let $\sigma=(z,u)(x_1,v)$. Since $\sigma^{-1}(Q)=\{u,v,y,x_2,\ldots,x_{b-1}\}$ is an independent set in $R$, $\sigma$ is a repair with $|\supp(\sigma)|=4$. Consequently, $\OPT(R,B,\varnothing)=4>2\tau(H)$.

Deciding whether a repair exists is NP-complete even when $F=\varnothing$. Membership in NP is immediate. To establish NP-hardness, we give a reduction from \emph{Hamiltonian Cycle}~\cite{karp}. Given a graph $G$ of order $n\geq 3$, let $R=C_n$ and $B=\overline{G}$. A permutation $\pi$ is a repair if and only if $E(\pi(R))\subseteq E(G)$. Hence, a repair exists if and only if $G$ contains a Hamiltonian cycle.

Proposition~\ref{prop:clique-exact} guarantees that a repair can be found in polynomial time under certain degree and order conditions. We next show that finding a repair of minimum recourse remains NP-hard even under more restrictive assumptions.

\begin{theorem}\label{thm:hard}
For every fixed integer $s\geq 4$, the budgeted decision problem is NP-complete even when $F=T=\varnothing$, $n=sb+1$, $B$ consists of a clique and isolated vertices, and $R$ is a $2$-connected triangle-free graph with $\delta(R)=2$ and $\Delta(R)=3$. Moreover, every such instance admits a repair and satisfies $\OPT(R,B,\varnothing)=2\tau(H)$.
\end{theorem}

\begin{proof}
Fix an integer $s\geq 4$. Since $a=3$ and $n=sb+1\geq(a+1)b+1$, the second assertion follows from Proposition~\ref{prop:clique-exact}. The decision problem belongs to NP, since both the feasibility and the recourse of a given permutation can be verified in polynomial time.

To establish NP-hardness, we reduce from \emph{Vertex Cover} on graphs of maximum degree at most three~\cite[Theorem~2.6]{GJS76}. Let $(G,k)$ be an instance of this problem. We may assume that $G$ has at least one edge and no isolated vertices. Let $r=|E(G)|$ and let $G'$ be obtained from $G$ by subdividing every edge exactly twice. More precisely, each edge $e=uv\in E(G)$ is replaced by a path $P_e=ux_ey_ev$, where all subdivision vertices are distinct. We first show that
\begin{equation}\label{eq:subdivision-cover}
    \tau(G')=\tau(G)+r.
\end{equation}

Let $C$ be a minimum vertex cover of $G$. For each $e=uv\in E(G)$, choose one of $x_e$ and $y_e$ adjacent to the endpoint of $e$ outside $C$, if such an endpoint exists, and choose either one otherwise. Together with $C$, these $r$ vertices form a vertex cover of $G'$. Hence, $\tau(G')\leq\tau(G)+r$.

Conversely, let $D$ be a minimum vertex cover of $G'$, and let $D_0=D\cap V(G)$ and $t=|E(G-D_0)|$. For each edge $e$, the cover $D$ contains at least one of $x_e$ and $y_e$. If $e\in E(G-D_0)$, it contains both. It follows that $|D|\geq |D_0|+r+t$. Since adding one endpoint of each edge of $G-D_0$ to $D_0$ yields a vertex cover of $G$, we obtain
\[
    \tau(G)\leq |D_0|+t\leq |D|-r=\tau(G')-r.
\]
This proves \eqref{eq:subdivision-cover}.

Let $Q=V(G')$, $b=|Q|-1$ and $n=sb+1$. Choose a set $W$ disjoint from $Q$ with $|W|=n-|Q|=(s-1)b$, and let $V=Q\cup W$. Define $B$ by $E_B=\binom{Q}{2}$. To construct $R$, let $R[Q]=G'$ and let $R[W]$ be a cycle. Set
\[
    U=\{v\in Q:d_{G'}(v)\leq 2\}.
\]
Since $|W|=(s-1)b>|Q|\geq |U|$, there exists an injection $f:U\to W$. Complete the construction of $R$ by adding the matching $\{vf(v):v\in U\}$ between $Q$ and $W$. The construction is illustrated in Fig.~\ref{fig:vc-reduction}.

By construction, $\delta(R)=2$ and $\Delta(R)=3$. Moreover, both $G'$ and $R[W]$ are triangle-free, and the edges between $Q$ and $W$ form a matching. Hence, $R$ is triangle-free.

\begin{figure}[htbp]
\centering
\definecolor{rdInk}{HTML}{27343C}
\definecolor{rdRed}{HTML}{AA4038}
\definecolor{rdTeal}{HTML}{007C83}
\resizebox{.79\linewidth}{!}{%
\begin{tikzpicture}[
    font=\normalsize,text=rdInk,line cap=round,line join=round,
    rd edge/.style={draw=rdInk,line width=1.05pt},
    rd cycle/.style={draw=rdRed,line width=1.05pt},
    rd match/.style={draw=rdTeal,line width=1.05pt,
        dash pattern=on 3.0pt off 2.0pt},
    rd orig/.style={circle,fill=rdInk,inner sep=0pt,minimum size=3.3mm},
    rd sub/.style={circle,draw=rdInk,line width=1.0pt,fill=white,
        inner sep=0pt,minimum size=2.8mm},
    rd outer/.style={circle,fill=rdRed,inner sep=0pt,minimum size=2.3mm},
    rd title/.style={font=\normalsize\bfseries,text height=1.9ex,text depth=.5ex},
    rd value/.style={text height=1.9ex,text depth=.5ex},
    rd key/.style={anchor=west,inner sep=0pt,font=\small}
]
\foreach \rdPanel/\rdShift/\rdScale in {0/1.82/1.12,1/6.04/1.12,2/11.16/1}{
  \begin{scope}[xshift=\rdShift cm]
    \begin{scope}[scale=\rdScale]
      \coordinate (u) at (0,0.28);
      \coordinate (v) at (0,1.90);
      \coordinate (p) at (-1.44,-1.34);
      \coordinate (q) at ( 1.44,-1.34);
      \ifnum\rdPanel=0
        \draw[rd edge] (v)--(u)--(p)--(q)--(u);
        \node[right=2pt] at (0,1.09) {$e$};
      \else
        \coordinate (xe) at (0,0.82);
        \coordinate (ye) at (0,1.36);
        \coordinate (pl) at (-0.48,-0.26);
        \coordinate (pr) at (-0.96,-0.80);
        \coordinate (ql) at ( 0.48,-0.26);
        \coordinate (qr) at ( 0.96,-0.80);
        \coordinate (bl) at (-0.48,-1.34);
        \coordinate (br) at ( 0.48,-1.34);
        \ifnum\rdPanel=2
          \foreach \j in {0,...,32}
            \coordinate (w\j) at ({90-360*\j/33}:2.58);
          \draw[rd cycle] (w0) \foreach \j in {1,...,32}{--(w\j)} --cycle;
          \foreach \a/\j in {v/0,ye/3,ql/6,qr/9,q/12,br/15,
                             bl/18,p/21,pr/24,pl/27,xe/30}
            \draw[rd match] (\a)--(w\j);
          \foreach \j in {0,...,32} \node[rd outer] at (w\j) {};
        \fi
        \draw[rd edge] (v)--(ye)--(xe)--(u)--(pl)--(pr)--(p)
                       --(bl)--(br)--(q)--(qr)--(ql)--(u);
        \foreach \a in {xe,ye,pl,pr,ql,qr,bl,br}
          \node[rd sub] at (\a) {};
        \ifnum\rdPanel=1
          \node[right=5pt] at (xe) {$x_e$};
          \node[right=5pt] at (ye) {$y_e$};
        \fi
      \fi
      \foreach \a in {u,v,p,q} \node[rd orig] at (\a) {};
      \node[right=5pt] at (u) {$u$};
      \ifnum\rdPanel<2
        \node[right=5pt] at (v) {$v$};
        \node[below=5pt] at (p) {$p$};
        \node[below=5pt] at (q) {$q$};
      \fi
    \end{scope}
    \ifcase\rdPanel
      \node[rd title] at (0,3.18) {(a)\enspace Original graph $G$};
      \node[rd value] at (0,-3.21) {$\tau(G)=2$};
    \or
      \node[rd title] at (0,3.18) {(b)\enspace Subdivision $G'$};
      \node[rd value] at (0,-3.21) {$\tau(G')=6$};
    \or
      \node[rd title] at (0,3.18) {(c)\enspace Red graph $R$};
      \node[rd value] at (0,-3.21) {$\operatorname{OPT}(R,B,\varnothing)=12$};
    \fi
  \end{scope}
}
\begin{scope}[xshift=3.4mm]
\node[rd orig] at (.22,-4.06) {};
\node[rd key] at (.53,-4.06) {Original vertex};
\node[rd sub] at (3.67,-4.06) {};
\node[rd key] at (3.98,-4.06) {Subdivision vertex};
\node[rd outer] at (7.60,-4.06) {};
\node[rd key] at (7.89,-4.06) {Vertex in $W$};
\draw[rd match] (10.32,-4.06)--(11.04,-4.06);
\node[rd key] at (11.20,-4.06) {Matching edge};
\end{scope}
\end{tikzpicture}%
}
\caption{The reduction from \emph{Vertex Cover} with $s=4$, $b=11$ and $n=45$. In (c), $R[Q]=G'$ and $R[W]=C_{33}$. The dashed edges match $U=Q\setminus\{u\}$ to distinct vertices of $W$. The blue graph $B$ has edge set $\binom{Q}{2}$.}
\label{fig:vc-reduction}
\end{figure}
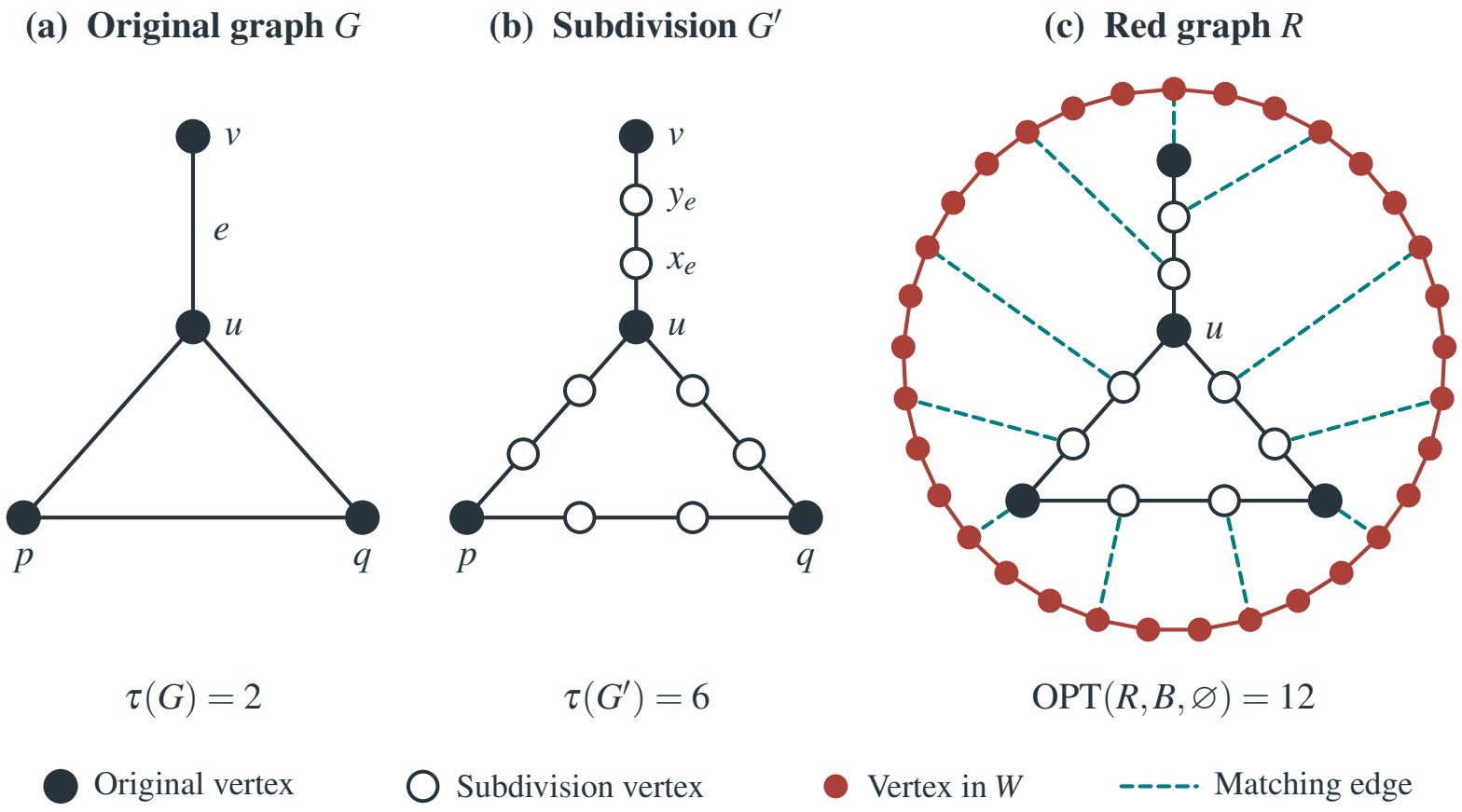

We claim that $R$ is $2$-connected. Let $v\in V$. If $v\in W$, then $R[W]-v$ is connected. Since every component of $G'$ contains at least two subdivision vertices, each component has a neighbor in $W\setminus\{v\}$. If $v\in Q$, then every vertex of $U\setminus\{v\}$ has a neighbor in $W$, while every vertex of $Q\setminus(U\cup\{v\})$ has at least two neighbors in $U\setminus\{v\}$. In either case, $R-v$ is connected, proving the claim.

Finally, let $F=T=\varnothing$ and $K=2(k+r)$. Since $E(H)=E(G')$, Proposition~\ref{prop:clique-exact} and \eqref{eq:subdivision-cover} yield
\[
    \OPT(R,B,\varnothing)
    =2\tau(H)
    =2\tau(G')
    =2\tau(G)+2r.
\]
Consequently, $\OPT(R,B,\varnothing)\leq K$ if and only if $\tau(G)\leq k$. Since the construction can be carried out in polynomial time, the proof is complete.
\end{proof}

The choices $s=4$ and $s=6$ correspond to $n=(a+1)b+1$ and $n=2ab+1$, respectively. The degree bound is also sharp within the class of Proposition~\ref{prop:clique-exact} with $F=T=\varnothing$. If $a\leq 2$, then every component of $H$ is a path or a cycle, so a minimum vertex cover and an optimal repair can both be found in polynomial time.
\section{Structural properties and approximation guarantees}\label{sec:structure}

By the cover bound \eqref{eq:coverbound}, for every $T\subseteq P$,
\(
    \OPT(R,B,F,T)\ge |T|+\tau_{P\setminus T}(H-T)\ge \tau_P(H),
\)
because $T$ together with a minimum cover of $H-T$ in $P\setminus T$ covers $H$. Thus the minimum recourse is bounded below by $\tau_P(H)$, the least number of vertices of $P$ that meet every edge of $H$. In words, no repair moves fewer than $\tau_P(H)$ vertices, whatever the update set $T$.
 In this section, we establish a sufficient degree condition under which this lower bound is tight up to a factor of two. To this end, we first characterize safe exchanges and derive a local degree condition for the existence of a safe transposition. We then show that, in the presence of fixed vertices, even a single conflict may force every repair to contain a cycle of arbitrarily large length. Finally, we investigate the dependencies among the disjoint cycles of a repair and characterize the collections of cycles that can be executed simultaneously as a safe exchange.

\subsection{Feasibility of local exchanges}\label{sec:safety}

For $\gamma\in\mathcal P_F$, let $S=\supp(\gamma)$ and let $H_\gamma=(V,E(\gamma(R))\cap E_B)$ be the conflict graph after applying $\gamma$. We call $\gamma$ a \emph{safe exchange} if no edge of $H_\gamma$ has an endpoint in $S$. Since $\gamma$ fixes $V\setminus S$ pointwise, this is equivalent to $E(H_\gamma)=E(H-S)$. Thus a safe exchange is a repair if and only if its support covers $H$.

For a single cycle $\gamma$, the swap lemmas of Kaul, Kostochka and Yu~\cite[Lemma~1]{kaulyu} and Cames van Batenburg and Kang~\cite[Lemma~2.1]{CBK} imply that $\gamma$ is safe if $L(u,\gamma(u))=\varnothing$ for all $u\in S$ and condition~\textup{(ii)} below holds. The following characterization allows obstructions within $S$ and applies to arbitrary permutations in $\mathcal P_F$.

\begin{lemma}\label{lem:safety}
Let $\gamma\in\mathcal P_F$ and $S=\supp(\gamma)$. Then $\gamma$ is a safe exchange if and only if the following conditions hold.
\begin{enumerate}
    \item $L(u,\gamma(u))\subseteq S$ for every $u\in S$.
    \item $\gamma(u)\gamma(v)\notin E_B$ for every $uv\in E(R[S])$.
\end{enumerate}
\end{lemma}

\begin{proof}
For every $u\in S$, the identity $\gamma(w)=w$ for all $w\notin S$ gives
\[
    N_{H_\gamma}(\gamma(u))\setminus S
    =(N_R(u)\setminus S)\cap N_B(\gamma(u))
    =L(u,\gamma(u))\setminus S.
\]
As $\gamma(S)=S$, condition~\textup{(i)} holds if and only if no edge of $H_\gamma$ joins $S$ to $V\setminus S$. Condition~\textup{(ii)} holds if and only if $E(H_\gamma[S])=\varnothing$. The result follows.
\end{proof}

Define the \emph{zero-arc digraph} $Z$ on $P$ by $A(Z)=\{(u,v)\in P\times P:u\neq v,\ L(u,v)=\varnothing\}$. We call each arc of $Z$ a \emph{zero arc}. For distinct $u,v\in P$, neither $u$ nor $v$ belongs to $L(u,v)$, and the transposition $(u,v)$ maps the pair $\{u,v\}$ to itself. By Lemma~\ref{lem:safety}, $(u,v)$ is safe if and only if $(u,v),(v,u)\in A(Z)$ and $uv\notin E(H)$.

Every directed cycle of $Z$ satisfies \textup{(i)}. However, even for a $3$-cycle, the zero-arc condition is neither necessary nor sufficient for safety. To see this, let $P=V=\{u,v,w\}$, $E_R=\{uv\}$ and $E_B=\{uv,vw\}$. The cycle $(u,v,w)$ is a directed cycle of $Z$ but violates \textup{(ii)}, since it maps $uv$ to $vw\in E_B$. Its inverse $(u,w,v)$ maps $uv$ to $uw\notin E_B$ and is therefore a repair, even though $L(u,w)=\{v\}$.

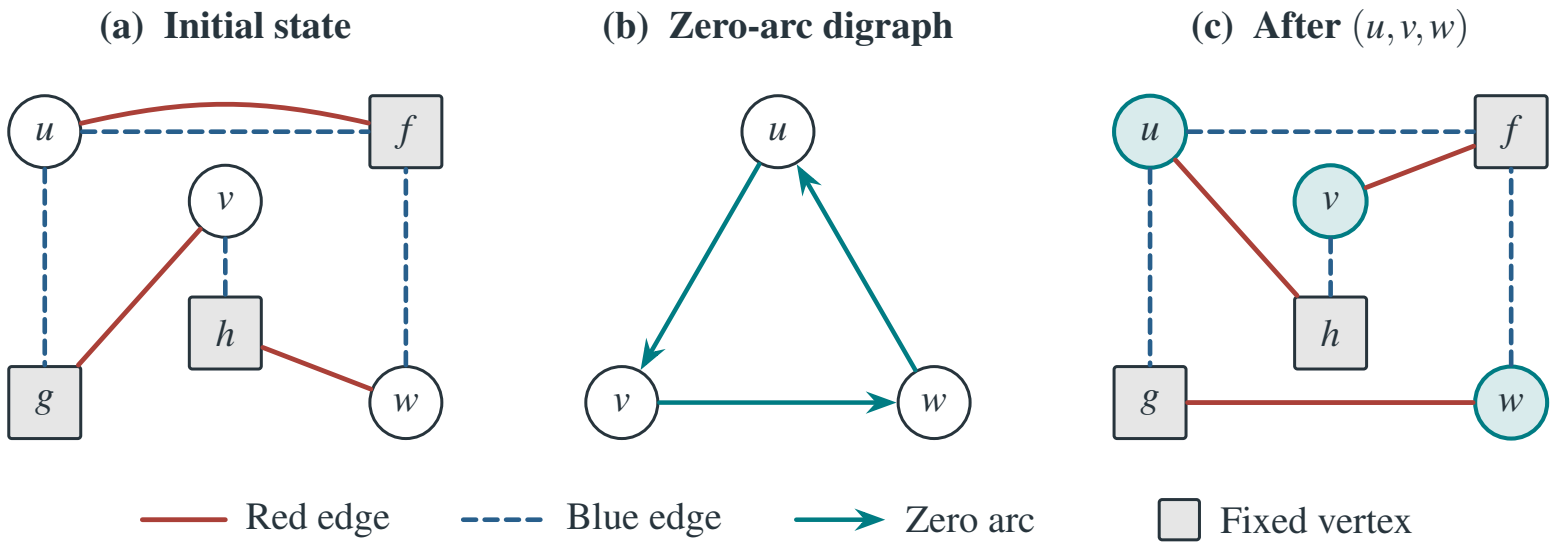
\begin{figure}[htbp]
\centering
\definecolor{seInk}{HTML}{27343C}
\definecolor{seRed}{HTML}{AA4038}
\definecolor{seBlue}{HTML}{285F8C}
\definecolor{seTeal}{HTML}{007C83}
\resizebox{.78\linewidth}{!}{%
\begin{tikzpicture}[
    font=\small,line cap=round,text=seInk,
    se vertex/.style={circle,draw=seInk,fill=white,line width=.7pt,
       inner sep=0pt,minimum size=5.9mm},
    se fixed/.style={se vertex,rectangle,rounded corners=.7pt,fill=black!10},
    se moved/.style={se vertex,draw=seTeal,fill=seTeal!15,line width=.95pt},
    se red/.style={draw=seRed,line width=1.12pt},
    se blue/.style={draw=seBlue,line width=1.08pt,dash pattern=on 3pt off 2pt},
    se arc/.style={draw=seTeal,-{Stealth[length=2.5mm,width=1.8mm]},line width=1.05pt},
    se title/.style={font=\small\bfseries,text height=1.8ex,text depth=.5ex},
    se key/.style={anchor=west,inner sep=0pt}
]
\foreach \sePanel/\seOffset in {0/-4.53,1/4.53}{
  \begin{scope}[xshift=\seOffset cm]
    \ifnum\sePanel=0
      \tikzset{se mobile/.style={se vertex}}
      \node[se title] at (0,1.98) {(a)\enspace Initial state};
    \else
      \tikzset{se mobile/.style={se moved}}
      \node[se title] at (0,1.98) {(c)\enspace After $(u,v,w)$};
    \fi
    \node[se mobile] (U) at (-1.48, 1.11) {$u$};
    \node[se mobile] (V) at ( 0.00, 0.54) {$v$};
    \node[se mobile] (W) at ( 1.48,-1.11) {$w$};
    \node[se fixed]  (F) at ( 1.48, 1.11) {$f$};
    \node[se fixed]  (G) at (-1.48,-1.11) {$g$};
    \node[se fixed]  (H) at ( 0.00,-0.54) {$h$};
    \draw[se blue] (U)--(F) (W)--(F) (U)--(G) (V)--(H);
    \ifnum\sePanel=0
      \draw[se red] (U) to[bend left=13] (F);
      \draw[se red] (V)--(G) (W)--(H);
    \else
      \draw[se red] (V)--(F) (W)--(G) (U)--(H);
    \fi
  \end{scope}
}
\node[se title] at (0,1.98) {(b)\enspace Zero-arc digraph};
\node[se vertex] (zu) at (0,1.11) {$u$};
\node[se vertex] (zv) at (-1.28,-1.11) {$v$};
\node[se vertex] (zw) at ( 1.28,-1.11) {$w$};
\draw[se arc] (zu)--(zv);
\draw[se arc] (zv)--(zw);
\draw[se arc] (zw)--(zu);
\draw[se red] (-5.21,-2.07)--(-4.53,-2.07);
\node[se key] at (-4.37,-2.07) {Red edge};
\draw[se blue] (-2.58,-2.07)--(-1.90,-2.07);
\node[se key] at (-1.74,-2.07) {Blue edge};
\draw[se arc] (.15,-2.07)--(.88,-2.07);
\node[se key] at (1.04,-2.07) {Zero arc};
\node[se fixed,minimum size=3.3mm] at (3.29,-2.07) {};
\node[se key] at (3.62,-2.07) {Fixed vertex};
\end{tikzpicture}%
}
\caption{A repair by a $3$-cycle. The only conflict in (a) is $uf$. The directed cycle in (b) gives the repair in (c), where the images of $uf$, $vg$ and $wh$ are $vf$, $wg$ and $uh$, respectively.}
\label{fig:cycle}
\end{figure}

Figure~\ref{fig:cycle} illustrates an example without safe transposition. Let $P=\{u,v,w\}$, $F=\{f,g,h\}$, $E_R=\{uf,vg,wh\}$ and $E_B=\{uf,wf,ug,vh\}$. Then $A(Z)=\{(u,v),(v,w),(w,u)\}$, which contains no pair of opposite arcs. Since $E(R[P])=\varnothing$, the cycle $\gamma=(u,v,w)$ also satisfies \textup{(ii)}. Its support covers the unique conflict $uf$, so $\gamma$ is a repair. As no transposition is safe, $\OPT(R,B,F)=3$.

\subsection{Recourse bounds and approximation ratios}\label{sec:bounds}

We now construct a repair from a vertex cover $C\subseteq P$ of $H$. For $G\in\{R,B\}$ and $v\in V$, write $d_G(v,P)=|N_G(v)\cap P|$. Define
\[
    a_P=\max_{v\in V}d_R(v,P),
    \qquad
    b_P=\max_{v\in V}d_B(v,P).
\]
Then $a_P\leq a$ and $b_P\leq b$.

\begin{lemma}\label{lem:localdegree}
Let $C\subseteq P$ be a vertex cover of $H$. If
\begin{equation}\label{eq:localdegree}
    b_Pd_R(x)+a_Pd_B(x)<p
    \qquad\text{for every }x\in C,
\end{equation}
then a repair of recourse at most $2|C|$ can be obtained in polynomial time by performing at most $|C|$ safe transpositions.
\end{lemma}

\begin{proof}
Let $C=\{x_1,\ldots,x_k\}$. We process the vertices of $C$ in this order. At each step, let $R'$ and $H'$ denote the current red graph and conflict graph, respectively. If $d_{H'}(x_i)=0$, we proceed to the next vertex. Otherwise, let $x=x_i$ and $h=d_{H'}(x)\geq 1$.

Since all preceding transpositions are safe, no previously moved vertex is incident with an edge of $H'$. In particular, $x$ has not moved, so $d_{R'}(x)=d_R(x)$. Each transposition preserves $P$ setwise. Thus $\max_{v\in V}d_{R'}(v,P)=a_P$.

For $u,v\in P$, let $L'(u,v)=N_{R'}(u)\cap N_B(v)$. By Lemma~\ref{lem:safety}, a transposition $(x,y)$ with $y\in P\setminus\{x\}$ is safe if and only if
\[
    L'(x,y)=L'(y,x)=\varnothing
    \quad\text{and}\quad xy\notin E(H').
\]

Let $U=\{y\in P:L'(x,y)\neq\varnothing\}$ and $W=\{y\in P:L'(y,x)\neq\varnothing\}$. Double counting gives
\begin{align*}
    \sum_{y\in P}|L'(x,y)|
    &=\sum_{z\in N_{R'}(x)}d_B(z,P)
    \leq b_Pd_R(x),\\
    \sum_{y\in P}|L'(y,x)|
    &=\sum_{z\in N_B(x)}d_{R'}(z,P)
    \leq a_Pd_B(x).
\end{align*}
Since $L'(x,x)=N_{H'}(x)$, we have $x\in U\cap W$ and
\begin{equation}\label{eq:forbidden}
    |U|\leq b_Pd_R(x)-h+1,
    \qquad
    |W|\leq a_Pd_B(x)-h+1.
\end{equation}

Let $Y=U\cup W\cup(N_{H'}(x)\cap P)$ be the set of excluded partners. Since $h\geq 1$, we have
\begin{align*}
    |Y| &\leq |U|+|W|-1+h\\
        &\leq b_Pd_R(x)+a_Pd_B(x)-h+1\\
        &\leq b_Pd_R(x)+a_Pd_B(x)<p.
\end{align*}
Choose any $y\in P\setminus Y$. The transposition $(x,y)$ is safe and removes every conflict incident with $x$.

Since $C$ covers $H$ and each transposition is safe, the resulting permutation is a repair. We perform at most $|C|$ transpositions, each involving at most two previously unmoved vertices. Hence the total recourse is at most $2|C|$. The procedure runs in polynomial time since each step examines at most $p-1$ candidates.
\end{proof}

Fixed neighbors give a stronger bound. For $x\in C$, let $h_F(x)=|N_H(x)\cap F|$. Whenever $x$ needs a transposition, it has yet to move. Its fixed neighbors in $H'$ are therefore the same as in $H$. Only $h-h_F(x)$ neighbors in $H'$ belong to $P$, so
\begin{align*}
    |Y| &\leq |U|+|W|-1+h-h_F(x)\\
        &\leq b_Pd_R(x)+a_Pd_B(x)-h-h_F(x)+1.
\end{align*}
Since $h\geq\max\{1,h_F(x)\}$ whenever a transposition is required, Lemma~\ref{lem:localdegree} remains valid if \eqref{eq:localdegree} is replaced by
\begin{equation}\label{eq:localdegree-refined}
    b_Pd_R(x)+a_Pd_B(x)
    <p+\max\{0,2h_F(x)-1\}
    \qquad (x\in C).
\end{equation}

Applying Lemma~\ref{lem:localdegree} to a minimum cover gives the following bound.

\begin{theorem}\label{thm:positive}
Suppose that $E(H[F])=\varnothing$ and $p>ab_P+ba_P$. Then
\begin{equation}\label{eq:recourse-bound}
    \tau_P(H)\leq\OPT(R,B,F)\leq 2\tau_P(H).
\end{equation}
Moreover, a repair can be obtained by performing at most $\tau_P(H)$ safe transpositions. In particular, both assertions hold whenever $p>2ab$.
\end{theorem}

\begin{proof}
The lower bound follows from \eqref{eq:coverbound} with $T=\varnothing$. Let $C\subseteq P$ be a vertex cover of $H$ with $|C|=\tau_P(H)$. For every $x\in C$, we have
\[
    b_Pd_R(x)+a_Pd_B(x)\leq ab_P+ba_P<p.
\]
Lemma~\ref{lem:localdegree} gives the upper bound and the bound on the number of transpositions. The last assertion follows from $a_P\leq a$ and $b_P\leq b$.
\end{proof}

\paragraph{Approximation guarantees.}

Finding a repair of recourse at most $2\tau_P(H)$ is NP-hard even when $F=\varnothing$ and $p>2ab$. In Theorem~\ref{thm:hard} with $s=6$, we have $p=6b+1=2ab+1$ and $\OPT(R,B,\varnothing)=2\tau(H)$. Every repair meeting the bound is optimal.

We can instead approximate the cover and apply Lemma~\ref{lem:localdegree}.

\begin{corollary}\label{cor:approximation}
Suppose that $E(H[F])=\varnothing$ and $p>ab_P+ba_P$. If a vertex cover $C\subseteq P$ of $H$ satisfying $|C|\leq\alpha\tau_P(H)$ can be found in polynomial time for some $\alpha\geq 1$, then the minimum-recourse graph packing problem admits a polynomial-time $2\alpha$-approximation algorithm. In particular, the problem admits
\begin{enumerate}
    \item a polynomial-time $4$-approximation algorithm, and
    \item a polynomial-time $2$-approximation algorithm whenever a minimum vertex cover of $H$ contained in $P$ can be found in polynomial time.
\end{enumerate}
\end{corollary}

\begin{proof}
Let $C\subseteq P$ be a vertex cover of $H$ satisfying $|C|\leq\alpha\tau_P(H)$. By Lemma~\ref{lem:localdegree}, we can construct in polynomial time a repair $\pi$ with
\[
    |\supp(\pi)|
    \leq 2|C|
    \leq 2\alpha\tau_P(H)
    \leq 2\alpha\OPT(R,B,F).
\]
This proves the first assertion. Taking $\alpha=1$ gives \textup{(ii)}.

To prove \textup{(i)}, let $D=N_H(F)\cap P$ and let $M$ be a maximal matching in $H-D$. Since $E(H[F])=\varnothing$, every vertex of $F$ is isolated in $H-D$. In particular, $V(M)\subseteq P\setminus D$. By the maximality of $M$, the set $C=D\cup V(M)$ is a vertex cover of $H$ contained in $P$.

Every vertex cover of $H$ contained in $P$ must contain $D$ and at least one endpoint of each edge of $M$. Hence $\tau_P(H)\geq |D|+|M|$, which gives
\[
    |C|=|D|+2|M|
    \leq 2\tau_P(H)-|D|
    \leq 2\tau_P(H).
\]
A maximal matching can be found in polynomial time. Taking $\alpha=2$ completes the proof.
\end{proof}

\paragraph{Updating the cover.}

The same recourse bound holds if we recompute a minimum cover after each transposition. Let $H_i$ and $T_i$ denote the conflict graph and the set of vertices moved after $i$ transpositions. Initially $H_0=H$ and $T_0=\varnothing$.

While conflicts remain, choose a minimum cover $C_i\subseteq P$ of $H_i$ and any $x\in C_i$. Under the assumptions of Theorem~\ref{thm:positive}, the proof of Lemma~\ref{lem:localdegree} gives a safe transposition involving $x$. Then $C_i\setminus\{x\}$ covers $H_{i+1}$ and at most two new vertices move. Hence
\[
    |T_{i+1}|+2\tau_P(H_{i+1})
    \leq |T_i|+2\tau_P(H_i).
\]
If the procedure terminates after $k$ transpositions, then $|T_k|\leq 2\tau_P(H)$.

\paragraph{Sharpness of the bound.}

Both the factor $2$ in \eqref{eq:recourse-bound} and the degree condition $p>2ab$ are sharp. Let $t\geq 1$ be an integer and let $R=B$ be the disjoint union of $K_{t+1}$ and $2t^2-t$ isolated vertices. Let $F=\varnothing$. Then $a=b=t$, $p=2t^2+1=2ab+1$ and $\tau(H)=t$. Proposition~\ref{prop:clique-exact} gives $\OPT(R,B,\varnothing)=2\tau(H)=2t$.

The construction in Appendix~\ref{app:sharp} gives feasible instances with $p=2ab$ and $\tau_P(H)=1$ for which $\OPT(R,B,F)=3$. Thus equality in the degree threshold can already invalidate the bound.

The condition $p>ab_P+ba_P$ can be substantially weaker than $p>2ab$. Let $R=B$ be the disjoint union of a star $K_{1,m}$ and $2m$ isolated vertices, where $m\geq 2$. Let $F$ consist of the $m$ leaves of the star. Then $a=b=m$, $a_P=b_P=1$ and $p=2m+1$. Hence
\[
    ab_P+ba_P=2m<p=2m+1<2m^2=2ab.
\]

\subsection{Lower bounds on repair cycle length}\label{sec:fixed-obstructions}

A single conflict can force a long cycle even when $p\geq(a+1)(b+1)$. We construct instances in which $P$ is independent in both graphs and the ratio $\OPT(R,B,F)/\tau_P(H)$ grows without bound.

Partition $P$ into $G_0,\ldots,G_{m-1}$ and let $\mathcal D\subseteq\mathbb Z_m^2$. For each $(i,j)\notin\mathcal D$, introduce a distinct fixed vertex $f_{ij}$ with $N_R(f_{ij})=G_i$ and $N_B(f_{ij})=G_j$. We call these vertices \emph{guards}. Let $F$ consist of all guards and add no other edges. Then
\[
    \mathcal A_F
    =\bigcup_{(i,j)\in\mathcal D}G_i\times G_j.
\]
Since every edge joins $P$ to $F$, a permutation $\pi\in\mathcal P_F$ is a repair if and only if $(u,\pi(u))\in\mathcal A_F$ for all $u\in P$. Singleton groups realize any prescribed relation on $P$.

\begin{theorem}\label{thm:fixed-obstruction}
For all integers $d\geq 3$ and $1\leq r\leq d$, there exists a feasible instance in which $P$ is independent in both graphs, $a=b=d$, $p=d(d+2)+r\geq(d+1)^2$ and $\tau_P(H)=r$. The $r$ conflicts have a common fixed endpoint $f$, and
\begin{equation}\label{eq:obstruction-value}
    \OPT(R,B,F)
    =r\left\lceil\frac{d+1}{2}\right\rceil.
\end{equation}
In every repair, each cycle containing $k\geq 1$ vertices of $N_H(f)$ has length at least $k\lceil(d+1)/2\rceil$.
\end{theorem}

\begin{proof}
Let $m=d+3$ and partition $P$ into $m$ groups with $|G_0|=r$ and $|G_i|=d$ for $1\leq i\leq m-1$. We take indices modulo $m$.

Let $\mathcal D_0=\{(i,i+j):i\in\mathbb Z_m,\,j\in\{0,1,2\}\}$. Set
\[
    \mathcal D
    =(\mathcal D_0\setminus\{(0,0)\})
    \cup\{(0,3),(m-3,0)\}.
\]
Apply the guard construction to $\mathcal D$. Each row and column of $\mathcal D$ contains at least three pairs, with equality in row $0$ and column $0$. Thus every free vertex has degree at most $m-3=d$ in each graph, with equality on $G_0$. Since no group has more than $d$ vertices, each guard has degree at most $d$ in either graph. Hence $a=b=d$ and $p=d(m-1)+r$.

Since $E(H)=\{uf_{00}:u\in G_0\}$ and $f_{00}\in F$, the unique minimum vertex cover of $H$ contained in $P$ is $G_0$. Hence $\tau_P(H)=r$.

Let $\pi$ be a repair and let $C$ be a cycle of $\pi$ with $|C\cap G_0|=k\geq 1$. These vertices divide $C$ into $k$ directed segments between consecutive visits to $G_0$, including the return to the starting vertex.

On a segment of length $h$, let $s_1,\ldots,s_h$ be the successive increments of the group index modulo $m$, taken in $\{0,1,2,3\}$. Only $s_1$ and $s_h$ can equal $3$. Since $(0,0)\notin\mathcal D$, we have $s_1>0$. The total increment is a positive multiple of $m$. Thus
\[
    m\leq\sum_{j=1}^{h}s_j\leq 2h+2.
\]
It follows that $h\geq\lceil(m-2)/2\rceil=\lceil(d+1)/2\rceil$. Hence $|C|\geq k\lceil(d+1)/2\rceil$. Summing over all cycles meeting $G_0$ gives
\[
    |\supp(\pi)|
    \geq |G_0|\left\lceil\frac{d+1}{2}\right\rceil
    =r\left\lceil\frac{d+1}{2}\right\rceil.
\]

Conversely, start at $0$, move to $3$, proceed to $m-3$ in steps of two with a final step of one if necessary, and return to $0$. This gives a cycle of length $2+\lceil(m-6)/2\rceil=\lceil(d+1)/2\rceil$ on the group indices.

Since each group has at least $r$ vertices, we can realize this cycle $r$ times using distinct representatives in each group. The resulting disjoint cycles cover $G_0$. All other vertices may remain fixed since $(i,i)\in\mathcal D$ for $i\ne 0$. This proves \eqref{eq:obstruction-value}.
\end{proof}

For $r=1$, we have $p=(d+1)^2$ and $|E(H)|=1$. Every repair contains a cycle of length at least $\lceil\sqrt p/2\rceil$ through the unique free endpoint of the conflict.

In the construction of Theorem~\ref{thm:fixed-obstruction}, $|F|=m^2-|\mathcal D|=d(d+3)-1$. Thus $|F|/n$ tends to $1/2$ as $d$ tends to infinity.

Appendix~\ref{app:bec} gives a complementary result for a small proportion of fixed vertices. Fix $0<\varepsilon<1$. If $ab\leq(1-\varepsilon)n$, both $a$ and $b$ are sufficiently large and $|F|/n$ is sufficiently small in terms of $\varepsilon$, then each $x\in P$ belongs to the support of a safe exchange $\gamma$ with $|\supp(\gamma)|\leq C(\varepsilon)$. Such an exchange may consist of several cycles.

\subsection{Sequential and simultaneous exchanges}\label{sec:dependencies}

Even if we allow cycles of any length, a repair may require several cycles at once. We characterize the orders in which the cycles of a safe exchange can be executed.

Let $\mathcal C$ be a collection of nontrivial cycles with pairwise disjoint supports in $P$. For each $c\in\mathcal C$, let $S_c=\supp(c)$ and define the \emph{dependency set} of $c$ by
\[
    D(c)=\left(\bigcup_{u\in S_c}L(u,c(u))\right)
    \setminus S_c.
\]
If $c$ occurs in the disjoint cycle decomposition of a safe exchange $\gamma$, then $D(c)\subseteq\supp(\gamma)$. Indeed, for each $w\in D(c)$, there exists $u\in S_c$ such that $uw\in E_R$ and $c(u)w\in E_B$. Fixing $w$ would create a conflict incident with $S_c$.

A cycle $c$ is \emph{internally compatible} if $c(u)c(v)\notin E_B$ for every $uv\in E(R[S_c])$. Two distinct cycles $c,d\in\mathcal C$ are \emph{cross-compatible} if $c(u)d(v)\notin E_B$ for every $uv\in E_R$ with $u\in S_c$ and $v\in S_d$.

For $\mathcal X\subseteq\mathcal C$, write
\[
    S(\mathcal X)=\bigcup_{c\in\mathcal X}S_c,
    \qquad
    \gamma_{\mathcal X}=\prod_{c\in\mathcal X}c.
\]
Since the cycles are disjoint, the order of the factors does not affect $\gamma_{\mathcal X}$ and $\supp(\gamma_{\mathcal X})=S(\mathcal X)$.

\begin{theorem}\label{thm:dependencies}
The permutation $\gamma_{\mathcal C}$ is a repair if and only if the following conditions hold.
\begin{enumerate}
    \item[\textup{(i)}]
    $S(\mathcal C)$ is a vertex cover of $H$.
    \item[\textup{(ii)}]
    $D(c)\subseteq S(\mathcal C)$ for every $c\in\mathcal C$.
    \item[\textup{(iii)}]
    Each cycle in $\mathcal C$ is internally compatible, and any two distinct cycles in $\mathcal C$ are cross-compatible.
\end{enumerate}
Moreover, $\gamma_{\mathcal C}$ is safe if and only if \textup{(ii)} and \textup{(iii)} hold.
\end{theorem}

\begin{proof}
Let $S=S(\mathcal C)$ and $\gamma=\gamma_{\mathcal C}$. Since $S_c\subseteq S$ and $\gamma(u)=c(u)$ for every $u\in S_c$, condition~\textup{(ii)} is equivalent to $L(u,\gamma(u))\subseteq S$ for every $u\in S$.

For each $uv\in E(R[S])$, let $c,d\in\mathcal C$ be the cycles containing $u$ and $v$, respectively. Then $\gamma(u)\gamma(v)=c(u)d(v)$. The cases $c=d$ and $c\ne d$ correspond to internal compatibility and cross-compatibility, respectively. Hence condition~\textup{(iii)} is equivalent to $\gamma(u)\gamma(v)\notin E_B$ for every $uv\in E(R[S])$.

By Lemma~\ref{lem:safety}, conditions~\textup{(ii)} and \textup{(iii)} are necessary and sufficient for $\gamma$ to be safe. The remaining conflicts are precisely the edges of $H-S$. Thus $\gamma$ is a repair if and only if condition~\textup{(i)} also holds.
\end{proof}

Suppose that $\mathcal C\ne\varnothing$ and that $\gamma_{\mathcal C}$ is safe. Define the \emph{dependency digraph} $\Gamma=(\mathcal C,A)$ by
\[
    A=\{(c,d)\in\mathcal C\times\mathcal C:
    c\ne d,\ D(c)\cap S_d\ne\varnothing\}.
\]

Let $\mathcal X\subseteq\mathcal C$. The compatibility conditions in Theorem~\ref{thm:dependencies}\textup{(iii)} also hold for $\mathcal X$. Hence $\gamma_{\mathcal X}$ is safe if and only if $D(c)\subseteq S(\mathcal X)$ for every $c\in\mathcal X$. Since $D(c)\subseteq S(\mathcal C)$, we have
\[
    D(c)\setminus S(\mathcal X)
    =\bigcup_{d\in\mathcal C\setminus\mathcal X}
    \bigl(D(c)\cap S_d\bigr)
    \qquad (c\in\mathcal X).
\]
Thus $\gamma_{\mathcal X}$ is safe with respect to $R$ if and only if no arc of $\Gamma$ leaves $\mathcal X$.

A \emph{schedule} for $\mathcal C$ is an ordered partition $(\mathcal B_1,\ldots,\mathcal B_q)$ of $\mathcal C$. Each set $\mathcal B_i$ is a \emph{batch}. All cycles in $\mathcal B_i$ are executed simultaneously at step $i$.

Let $R_0=R$ and $R_i=\gamma_{\mathcal B_i}(R_{i-1})$ for $i=1,\ldots,q$. A schedule is \emph{safe} if $\gamma_{\mathcal B_i}$ is safe with respect to $(R_{i-1},B)$ at every step. For each $c\in\mathcal C$, let $t(c)$ denote the unique index $i$ such that $c\in\mathcal B_i$.

Let $\mathcal K$ be the family of vertex sets of the strongly connected components of $\Gamma$. The \emph{condensation digraph} of $\Gamma$ is obtained by contracting each strongly connected component into a single vertex and deleting loops and parallel arcs.

\begin{corollary}\label{cor:scheduling}
A schedule for $\mathcal C$ is safe if and only if $t(d)\leq t(c)$ for every $(c,d)\in A$. In particular, all cycles in the same strongly connected component of $\Gamma$ must be executed simultaneously. Conversely, executing the components in reverse topological order of the condensation digraph, with one batch per component, gives a safe schedule.

The minimum number of vertices moved in the largest batch is
\begin{equation}\label{eq:batch-size}
    \min_{(\mathcal B_1,\ldots,\mathcal B_q)\,\text{safe}}
    \max_{1\leq i\leq q}|S(\mathcal B_i)|
    =\max_{K\in\mathcal K}\sum_{c\in K}|S_c|.
\end{equation}
\end{corollary}

\begin{proof}
For $i=1,\ldots,q$, let $\mathcal X_i=\bigcup_{j=1}^i\mathcal B_j$. Since the cycles have pairwise disjoint supports, $R_i=\gamma_{\mathcal X_i}(R)$.

A safe batch removes all conflicts incident with its support and leaves all other conflicts unchanged. By induction, a safe schedule gives
\[
    E(R_i)\cap E_B=E(H-S(\mathcal X_i))
    \qquad (i=1,\ldots,q).
\]
Conversely, this equality implies that no conflict after step $i$ meets $S(\mathcal B_i)$, so each batch is safe.

Thus the schedule is safe exactly when no arc leaves any prefix $\mathcal X_i$. An arc $(c,d)$ leaves $\mathcal X_i$ when $t(c)\leq i<t(d)$. This gives the condition $t(d)\leq t(c)$ for every arc.

It follows that $t(d)\leq t(c)$ whenever there is a directed path from $c$ to $d$ in $\Gamma$. Thus $t$ is constant on each strongly connected component. Since the condensation digraph is acyclic, any reverse topological ordering of its vertices gives a safe schedule.

Every safe schedule places each component $K$ in one batch. That batch moves at least $\sum_{c\in K}|S_c|$ vertices since the supports are disjoint. Taking one batch per component in reverse topological order attains the bound in \eqref{eq:batch-size}.
\end{proof}

\begin{figure}[htbp]
\centering
\resizebox{.98\linewidth}{!}{%
\begin{tikzpicture}[
    >=stealth,
    dgvertex/.style={
        circle,
        draw=black!82,
        fill=white,
        line width=.55pt,
        inner sep=0pt,
        minimum size=5.4mm,
        font=\small
    },
    dgred/.style={
        draw=red!65!black,
        line width=.7pt
    },
    dghit/.style={
        draw=red!72!black,
        line width=1.9pt
    },
    dgimage/.style={
        draw=black!78,
        line width=.9pt
    },
    dgcycle/.style={
        ->,
        draw=black!85,
        line width=.85pt
    },
    dgdep/.style={
        ->,
        draw=blue!58!black,
        dashed,
        line width=.85pt
    },
    dgbox/.style={
        draw=black!40,
        rounded corners=5pt,
        fill=black!2
    },
    dglabel/.style={
        font=\small
    }]


\foreach \off/\id/\a/\b/\c/\d/\e/\f in
    {0/r/0/1/2/3/4/5,
     3.6/g/1/2/0/4/5/3}{
    \begin{scope}[xshift=\off cm]
        \node[dgvertex] (\id-0)
            at (-1,0) {$\a$};
        \node[dgvertex] (\id-1)
            at (0,.85) {$\b$};
        \node[dgvertex] (\id-2)
            at (-1,1.7) {$\c$};
        \node[dgvertex] (\id-3)
            at (1,0) {$\d$};
        \node[dgvertex] (\id-4)
            at (0,-1.04) {$\e$};
        \node[dgvertex] (\id-5)
            at (1,1.7) {$\f$};
    \end{scope}
}


\foreach \u/\v in {0/1,0/2,0/3,1/2,3/4}
    \draw[dgred] (r-\u)--(r-\v);


\foreach \u/\v in {0/4,1/3,2/5,3/5}
    \draw[dghit] (r-\u)--(r-\v);


\foreach \u/\v in
    {0/1,0/2,0/3,0/4,1/2,1/3,2/5,3/4,3/5}
    \draw[dgimage] (g-\u)--(g-\v);


\node[dglabel] at (0,-1.83)
    {(a) $R$};

\node[dglabel] at (3.6,-1.83)
    {(b) $G=\overline B$};


\foreach \off/\id/\a/\b/\c in
    {7.02/c/0/1/2,
     12.18/d/3/4/5}{
    \begin{scope}[xshift=\off cm]

        \draw[dgbox]
            (-1.12,-1.24) rectangle (1.12,1.87);

        \node[dgvertex] (\id-a)
            at (0,1.27) {$\a$};

        \node[dgvertex] (\id-b)
            at (-.65,.02) {$\b$};

        \node[dgvertex] (\id-c)
            at (.65,.02) {$\c$};

        \draw[dgcycle] (\id-a)--(\id-b);
        \draw[dgcycle] (\id-b)--(\id-c);
        \draw[dgcycle] (\id-c)--(\id-a);

        \node[dglabel] at (0,-.79)
            {$\id=(\a,\b,\c)$};

    \end{scope}
}


\draw[dgdep]
    (8.14,.57)
    to[bend left=18]
    node[above,dglabel,text=black]
    {$D(c)=\{3,5\}$}
    (11.06,.57);

\draw[dgdep]
    (11.06,.06)
    to[bend left=18]
    node[below,dglabel,text=black]
    {$D(d)=\{0,2\}$}
    (8.14,.06);

\node[dglabel] at (9.6,-1.83)
    {(c) Cycle dependencies};

\end{tikzpicture}%
}
\caption{The unique repair $\pi=(0,1,2)(3,4,5)$ in Example~\ref{ex:atomic}. Corresponding vertices under $\pi$ occupy the same positions in (a) and (b). The thick edges in (a) represent conflicts. In (c), solid arrows represent the two cycles of $\pi$ and dashed arrows indicate their mutual dependencies.}
\label{fig:atomic}
\end{figure}
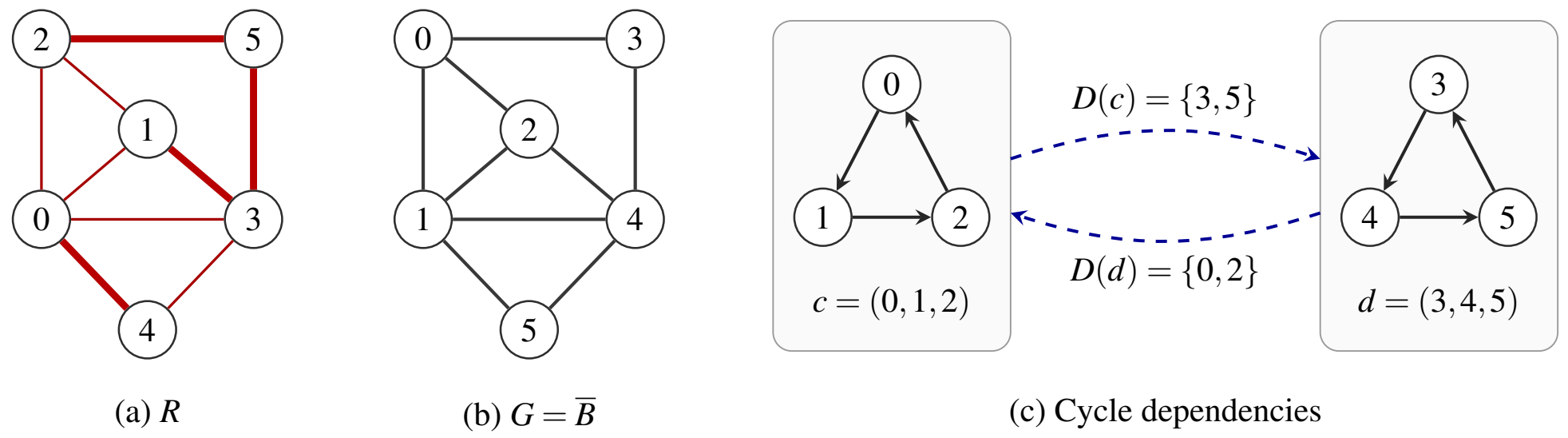

\begin{example}\label{ex:atomic}
A repair may exist even when no single nontrivial cycle is a safe exchange. In the following instance, the unique repair consists of two cycles that must be executed simultaneously.

Let $V=\{0,1,2,3,4,5\}$, $F=\varnothing$, and
\[
\begin{aligned}
    E_R&=\{01,02,03,04,12,13,25,34,35\},\\
    E_B&=\{04,05,13,23,25,35\}.
\end{aligned}
\]
Then $E(H)=\{04,13,25,35\}$. Since $\{04,13,25\}$ is a matching in $H$ and $\{0,3,5\}$ is a vertex cover, we have $\tau_P(H)=3$.

Let $G=\overline B$, $c=(0,1,2)$, $d=(3,4,5)$ and $\pi=cd$. As illustrated in Fig.~\ref{fig:atomic}(a) and (b), we have
\[
    E(\pi(R))
    =\{01,02,03,12,14,15,24,34,45\}
    =E(G).
\]
Thus $\pi$ is a repair. Since $|E_R|=|E(G)|=9$, every repair is an isomorphism from $R$ to $G$.

For each $v\in V$, let $s(v)=\sum_{u\in N_R(v)}d_R(u)$. A direct calculation gives
\[
\begin{array}{c|rrrrrr}
    v      & 0 & 1 & 2 & 3 & 4 & 5 \\ \hline
    d_R(v) & 4 & 3 & 3 & 4 & 2 & 2 \\
    s(v)   & 12 & 11 & 9 & 11 & 8 & 7
\end{array}
\]
The pairs $(d_R(v),s(v))$ are pairwise distinct and invariant under automorphisms of $R$. Hence $\operatorname{Aut}(R)=\{\mathrm{id}_V\}$. For any repair $\sigma$, we have $\pi^{-1}\sigma\in\operatorname{Aut}(R)$, so $\sigma=\pi$. Consequently,
\[
    \OPT(R,B,\varnothing)=|\supp(\pi)|=6=2\tau_P(H).
\]

Here $D(c)=\{3,5\}\subseteq S_d$ and $D(d)=\{0,2\}\subseteq S_c$. The two arcs in Fig.~\ref{fig:atomic}(c) force $c$ and $d$ into the same batch by Corollary~\ref{cor:scheduling}.

We now show that $\pi$ is the only nonidentity safe exchange. Let $\gamma$ be a safe exchange and let $S=\supp(\gamma)$.

\medskip
\noindent
\textit{Case 1. $3\notin S$.}
Since $N_G(3)=\{0,4\}\subseteq N_R(3)$ and $\gamma(3)=3$, the safety of $\gamma$ gives
\[
    \gamma(N_R(3)\cap S)
    \subseteq N_G(3)\cap S
    \subseteq N_R(3)\cap S.
\]
By bijectivity, equality holds throughout. In particular, $1,5\notin S$ and $\gamma(\{0,4\})=\{0,4\}$. Since $04\in E(H)$, neither endpoint of $04$ can be moved. Hence $S\subseteq\{2\}$, which implies $S=\varnothing$.

\medskip
\noindent
\textit{Case 2. $3\in S$.}
Safety gives $\gamma(N_R(3))\subseteq N_G(\gamma(3))$. Since $d_R(3)=\Delta(G)=4$, equality holds and $\gamma(3)\in\{1,4\}$.

The only vertex outside $N_R[3]$ is $2$. The only vertices outside $N_G[1]$ and $N_G[4]$ are $3$ and $0$, respectively. Thus
\[
    (\gamma(3),\gamma(2))\in\{(1,3),(4,0)\},
    \qquad \{2,3\}\subseteq S.
\]

If $\gamma(2)=0$, then $0\in S$. Otherwise $\gamma(2)=3$, so $25\in E_R$ implies $\gamma(5)\in N_G(3)=\{0,4\}$. In either case, $S$ meets $\{0,4\}$. Together with $\{2,3\}\subseteq S$, this shows that $S$ covers $H$. Hence $\gamma$ is a repair and must equal $\pi$.

Thus $\pi$ is the only nonidentity safe exchange. In particular, no single nontrivial cycle is safe.
\end{example}

Example~\ref{ex:atomic} shows why a search over individual safe cycles can miss a feasible repair. In the next section, we use the assignment restrictions imposed by fixed vertices to split the problem into independent subproblems.

\section{A decomposition algorithm}\label{sec:exact}

Preprocessing can reduce the size of integer programs on graphs~\cite{chen}. We present an exact algorithm for the minimum-recourse graph packing problem. The algorithm exploits the assignment restrictions imposed by fixed vertices to decompose the feasible set of~\eqref{eq:apc}--\eqref{eq:apc_binary} into a Cartesian product of smaller feasible sets. The decomposition depends only on $R$, $B$ and $F$ and is therefore independent of $T$ and the recourse budget $K$.

We derive lower bounds for the subproblems and use them to allocate the recourse budget. Each subproblem is solved by one of two branch-and-bound algorithms. The first branches on incompatible assignments. The second searches directly over the support of a repair.

\subsection{Decomposition of the feasible set}\label{sec:compatibility}

For $F\subseteq Y\subseteq V$, define the \emph{compatibility digraph} $D_Y$ with vertex set $V\setminus Y$ and arc set
\[
    A(D_Y)=\{(u,v)\in(V\setminus Y)^2:
    L(u,v)\cap Y=\varnothing\}.
\]
Note that $D_Y$ may contain loops and that $D_F=(P,\mathcal A_F)$ by~\eqref{eq:admissible}.

Let $\pi\in\mathcal P_Y$ be a repair. For every $u\in V\setminus Y$, we have $\pi(u)\in V\setminus Y$ and $L(u,\pi(u))\subseteq\supp(\pi)\subseteq V\setminus Y$. Thus $(u,\pi(u))\in A(D_Y)$. Since every cycle of $\pi|_{V\setminus Y}$ is a directed cycle of $D_Y$, we obtain
\begin{equation}\label{eq:scc}
    \pi(C)=C
\end{equation}
for every strongly connected component $C$ of $D_Y$.

For $u\in P$, let $C(u)$ denote the strongly connected component of $D_F$ containing $u$. Let
\[
    U_0=\{u\in P:C(u)=\{u\}\},
    \qquad X=F\cup U_0,
\]
and let $\mathcal K=\{C(u):u\in V\setminus X\}$. We call the members of $\mathcal K$ the \emph{compatibility components}. By~\eqref{eq:scc}, every repair fixes $X$ pointwise and preserves each $C\in\mathcal K$ setwise.

For each $u\in V\setminus X$, define
\[
    A_X(u)=\{v\in C(u):L(u,v)\cap X=\varnothing\}.
\]
Every repair satisfies $\pi(u)\in A_X(u)$.

Assignments in different compatibility components may still interact through red and blue edges. We group the components according to these interactions.

For disjoint sets $Y,Z\subseteq V$, let $E_G(Y,Z)=\{yz\in E(G):y\in Y,\ z\in Z\}$. Define the \emph{conservative interaction graph} $J_{\mathrm c}$ on $\mathcal K$ by joining two distinct components $C,C'\in\mathcal K$ if and only if $E_R(C,C')\ne\varnothing$ and $E_B(C,C')\ne\varnothing$.

Let $\mathcal K_1,\ldots,\mathcal K_s$ be the vertex sets of the connected components of $J_{\mathrm c}$. For $1\leq i\leq s$, let $Q_i=\bigcup_{C\in\mathcal K_i}C$. We call $Q_1,\ldots,Q_s$ the \emph{interaction groups}. They form a partition of $V\setminus X$. By construction,
\begin{equation}\label{eq:cross-group}
    E_B(C(u),C(w))=\varnothing
\end{equation}
for all $uw\in E_R(Q_i,Q_j)$ with $i\ne j$.

Let $\mathcal M$ denote the set of all repairs in $\mathcal P_F$. For $1\leq i\leq s$, let
\[
    E_i=\{uw\in E_R:\{u,w\}\cap Q_i\ne\varnothing\},
    \qquad T_i=T\cap Q_i.
\]
Define the set of \emph{local repairs} on $Q_i$ by
\[
\begin{aligned}
    \mathcal M_i=\{\sigma\in\mathcal P_{V\setminus Q_i}:\
    &\sigma(u)\sigma(w)\notin E_B\\
    &\text{for all }uw\in E_i\}.
\end{aligned}
\]
For $\sigma\in\mathcal M_i$, let $c_i(\sigma)=|\supp(\sigma)\setminus T_i|$ denote its additional recourse and let $m_i=\min_{\sigma\in\mathcal M_i}c_i(\sigma)$.

The following theorem shows that the minimum-recourse graph packing problem can be solved independently on each interaction group.

\begin{theorem}\label{thm:factor}
Suppose that $E(H[X])=\varnothing$. Then the map $\Phi$ defined by
\[
    \Phi(\sigma_1,\ldots,\sigma_s)
    =\sigma_1\circ\cdots\circ\sigma_s
\]
is a bijection from $\mathcal M_1\times\cdots\times\mathcal M_s$ onto $\mathcal M$. Moreover,
\begin{equation}\label{eq:factor}
    \OPT(R,B,F,T)=|T|+\sum_{i=1}^s m_i.
\end{equation}
\end{theorem}

\begin{proof}
We first show that, for every $\sigma\in\mathcal P_{V\setminus Q_i}$, we have $\sigma\in\mathcal M_i$ if and only if
\begin{equation}\label{eq:local-domain}
\begin{aligned}
    &\sigma(u)\in A_X(u)\quad (u\in Q_i),\\
    &E(\sigma(R[Q_i]))\cap E_B=\varnothing.
\end{aligned}
\end{equation}
Indeed, let $\sigma\in\mathcal M_i$. Since $\sigma$ fixes $X$ pointwise, $L(u,\sigma(u))\cap X=\varnothing$ for every $u\in Q_i$. Thus every cycle of $\sigma|_{Q_i}$ is a directed cycle of $D_F$, and hence $\sigma(u)\in C(u)$. It follows that $\sigma(u)\in A_X(u)$. The second condition follows from $E(R[Q_i])\subseteq E_i$.

Conversely, suppose that~\eqref{eq:local-domain} holds. For $uw\in E_R(Q_i,X)$, we have $w\notin L(u,\sigma(u))$ and hence $\sigma(u)\sigma(w)=\sigma(u)w\notin E_B$. For $uw\in E_R(Q_i,Q_j)$ with $i\ne j$, we have $\sigma(u)\in C(u)$ and $\sigma(w)=w\in C(w)$. Thus $\sigma(u)\sigma(w)\notin E_B$ by~\eqref{eq:cross-group}. Together with the second condition in~\eqref{eq:local-domain}, this gives $\sigma\in\mathcal M_i$.

Let $\sigma_i\in\mathcal M_i$ for $1\leq i\leq s$ and let $\pi=\sigma_1\circ\cdots\circ\sigma_s$. Since the supports of the $\sigma_i$ are disjoint, $\pi|_{Q_i}=\sigma_i|_{Q_i}$ for every $i$ and $\pi|_X=\mathrm{id}_X$. By~\eqref{eq:cross-group} and~\eqref{eq:local-domain},
\begin{align*}
    E(\pi(R))\cap E_B
    &=E(H[X])\\
    &\quad\cup\bigcup_{i=1}^s
    \bigl(E(\sigma_i(R[Q_i]))\cap E_B\bigr)\\
    &=\varnothing.
\end{align*}
Hence $\pi\in\mathcal M$.

Conversely, let $\pi\in\mathcal M$. By~\eqref{eq:scc}, $\pi(Q_i)=Q_i$ for every $i$. Since $\pi$ fixes $X$ pointwise, we have $\pi(u)\in A_X(u)$ for every $u\in V\setminus X$. Thus, by~\eqref{eq:local-domain}, extending $\pi|_{Q_i}$ by the identity on $V\setminus Q_i$ gives a unique $\sigma_i\in\mathcal M_i$. Since $\pi=\sigma_1\circ\cdots\circ\sigma_s$, the map $\Phi$ is a bijection.

Finally, since the supports of the local repairs are disjoint,
\[
    |T\cup\supp(\pi)|
    =|T|+\sum_{i=1}^s c_i(\sigma_i).
\]
The local costs can be minimized independently over $\mathcal M_1,\ldots,\mathcal M_s$. This gives~\eqref{eq:factor}.
\end{proof}

If $E_i\cap E_B=\varnothing$, then $\mathrm{id}_V\in\mathcal M_i$ and hence $m_i=0$. Thus it suffices to solve the local problems on the interaction groups meeting a conflict.

\begin{corollary}\label{cor:fpt}
Let $I=\{i:E_i\cap E_B\ne\varnothing\}$, $q_*=\max_{i\in I}|Q_i|$ and $q=\max_{1\leq i\leq s}|Q_i|$, where $\max\varnothing=0$. An optimal repair can be found, or infeasibility established, in time
\[
    O\left(n^3+\sum_{i\in I}|Q_i|^2
    \prod_{C\in\mathcal K_i}|C|!\right).
\]
In particular, both the optimization problem and its decision version are fixed-parameter tractable with respect to $q_*$ and hence also with respect to $q$.
\end{corollary}

\begin{proof}
Using adjacency matrices, we can construct $D_F$ and compute the sets $A_X(u)$ for all $u\in V\setminus X$ in $O(n^3)$ time. The strongly connected components of $D_F$ can be found in $O(n^2)$ time~\cite{tarjan}. By scanning $E_R$ and $E_B$, we can construct $J_{\mathrm c}$ in $O(n^2)$ time.

If $E(H[X])\ne\varnothing$, the instance is infeasible. Otherwise, for each $i\in I$, we enumerate all permutations of $Q_i$ that preserve each $C\in\mathcal K_i$ setwise. There are $\prod_{C\in\mathcal K_i}|C|!$ such permutations, each of which requires $O(|Q_i|^2)$ time to check~\eqref{eq:local-domain} and evaluate $c_i$.

If $\mathcal M_i=\varnothing$ for some $i\in I$, then no repair exists. Otherwise, composing the local minimizers gives an optimal repair by Theorem~\ref{thm:factor}.

Finally,
\begin{align*}
    \sum_{i\in I}|Q_i|^2
    \prod_{C\in\mathcal K_i}|C|!
    &\leq\sum_{i\in I}|Q_i|^2|Q_i|!\\
    &\leq q_*!\sum_{i\in I}|Q_i|^2\\
    &\leq n^2q_*!.
\end{align*}
The running time is therefore $O(n^3+n^2q_*!)$. The assertion follows from $q_*\leq q$.
\end{proof}

The exponential term depends only on the sizes of the interaction groups meeting conflicts. Groups without conflicts require no search.

\subsection{Lower bounds and budget allocation}\label{sec:budget}

Throughout this subsection, assume that $E(H[X])=\varnothing$. For $1\leq i\leq s$, let $H_i=H[Q_i\cup X]$ and $\tau_i=\tau_{Q_i}(H_i)$. By~\eqref{eq:cross-group}, no conflict joins distinct interaction groups. Thus $C\subseteq V\setminus X$ is a vertex cover of $H$ if and only if $C\cap Q_i$ is a vertex cover of $H_i$ for every $i$. Since $V\setminus X\subseteq P$, we have
\[
    \tau_P(H)\leq\tau_{V\setminus X}(H)
    =\sum_{i=1}^s\tau_i.
\]

Even when $\tau_P(H)=\sum_{i=1}^s\tau_i$, a budget of $2\tau_P(H)$ may suffice for the entire instance while a budget of $2\tau_i$ is insufficient for some $Q_i$.

To see this, let $T=\varnothing$ and let $P$ be the disjoint union of $Q_i=\{u_i,v_i,w_i\}$ for $i=1,2$. Let $E(R[P])=E(B[P])=\varnothing$. Using the guards introduced in Sect.~\ref{sec:fixed-obstructions}, construct $D_F$ with arc set
\[
\begin{aligned}
    A(D_F)
    ={}&\bigcup_{i=1}^2
    \{(u_i,v_i),(v_i,w_i),(w_i,u_i)\}\\
    &\cup\{(v_1,v_1),(w_1,w_1),(w_2,w_2)\}.
\end{aligned}
\]
Since the only vertices without loops are $u_1,u_2$ and $v_2$, we have $\tau_1=1$, $\tau_2=2$ and $\tau_P(H)=3$. For each $i\in\{1,2\}$, every repair $\pi$ satisfies $\pi(u_i)=v_i$, which forces $\pi(v_i)=w_i$ and $\pi(w_i)=u_i$. Hence the unique repair is
\[
    \pi=(u_1,v_1,w_1)(u_2,v_2,w_2).
\]
In particular, $m_1=m_2=3$. Thus
$m_1+m_2=2\tau_P(H)$ but $m_1>2\tau_1$.

By Theorem~\ref{thm:factor}, we may discard all groups with $E(H_i)=\varnothing$. Relabel the remaining groups so that $|Q_1|\leq\cdots\leq|Q_r|$.

For each $1\leq i\leq r$ and $\sigma\in\mathcal M_i$, the set $\supp(\sigma)\setminus T_i$ is a vertex cover of $H_i-T_i$ contained in $Q_i\setminus T_i$. Since $\sigma\ne\mathrm{id}_V$, we also have $|\supp(\sigma)\setminus T_i|\geq 2-|T_i|$. Hence
\begin{equation}\label{eq:localbound}
    \ell_i:=\max\left\{
    \tau_{Q_i\setminus T_i}(H_i-T_i),\,
    2-|T_i|\right\}\leq m_i.
\end{equation}

Let $W_i=N_{H_i}(X)\setminus T_i$, where
$N_{H_i}(X)=\bigcup_{x\in X}N_{H_i}(x)$.
Every vertex cover of $H_i-T_i$ contained in $Q_i\setminus T_i$ must contain $W_i$. Thus
\[
    \tau_{Q_i\setminus T_i}(H_i-T_i)
    =|W_i|+\tau\bigl(H_i-(T_i\cup W_i)\bigr).
\]
We compute the latter vertex cover number recursively using
$\tau(G)=1+\min\{\tau(G-u),\tau(G-v)\}$
for any $uv\in E(G)$, with $\tau(G)=0$ if $E(G)=\varnothing$.

Suppose that the first $i-1$ local problems have been solved to optimality. We reserve $\ell_j$ units of recourse for each remaining group $Q_j$. Let $\delta_i$ denote the remaining budget after these lower bounds have been reserved. Then
\[
    \delta_i=K-|T|
    -\sum_{j=1}^{i-1}m_j-\sum_{j=i}^r\ell_j.
\]
The available budget for $Q_i$ is
\begin{equation}\label{eq:localbudget}
\begin{aligned}
    K_i&=\ell_i+\delta_i\\
       &=K-|T|-\sum_{j=1}^{i-1}m_j
         -\sum_{j=i+1}^r\ell_j.
\end{aligned}
\end{equation}
After solving the $i$th subproblem to optimality, we update
$\delta_{i+1}=\delta_i-(m_i-\ell_i)$.

In the preceding example, $K=6$ and $\ell_1=\ell_2=2$. The initial surplus is $\delta_1=2$, giving $K_1=4$. Since $m_1=3$, we obtain $\delta_2=1$ and $K_2=3$. Both local problems can therefore be solved within the common budget.

\subsection{Overall algorithm}\label{sec:overall}

Algorithm~\ref{alg:exact} combines the decomposition, lower bounds and budget allocation. It has two modes. The decision mode seeks a repair within the given budget. The minimization mode seeks one of minimum recourse within that budget.

In both modes, the first $r-1$ local problems are solved to optimality. A local repair with higher cost may consume budget needed by the remaining groups. The last problem is solved according to the selected mode.

Let $\mathrm{LocalSearch}$ denote either of the two procedures described in Sect.~\ref{sec:assignmentsearch}. It returns a pair $(z,\sigma_i)$. If $z\in\{\mathrm{Optimal},\mathrm{Feasible}\}$, then $\sigma_i\in\mathcal M_i$ and $c_i(\sigma_i)\leq K_i$. The status $\mathrm{Optimal}$ also certifies $c_i(\sigma_i)=m_i$. Otherwise, $\sigma_i=\bot$. The status $\mathrm{No}$ certifies $m_i>K_i$, while $\mathrm{Unknown}$ indicates that the search terminated without a decision.

\begin{algorithm}[htbp]
\caption{Decomposition algorithm for minimum-recourse graph packing}
\label{alg:exact}
\small
\algrenewcommand\algorithmicrequire{\textbf{Input}}
\algrenewcommand\algorithmicensure{\textbf{Output}}
\begin{algorithmic}[1]

\Require An instance $(R,B,F,T)$, budget $K$, mode
$\mu\in\{\mathrm{Decide},\mathrm{Minimize}\}$ and search limits $\Lambda$

\Ensure A verified repair $\pi$ and its status $z$,
or a status in $\{\mathrm{No},\mathrm{Unknown}\}$

\State $H\gets(V,E_R\cap E_B)$

\If{$|T|>K$ or $E(H[F])\ne\varnothing$}
    \State \Return $\mathrm{No}$
\ElsIf{$E(H)=\varnothing$}
    \State \Return $(\mathrm{Optimal},\mathrm{id}_V)$
\EndIf

\State \textbf{if} $|T|+\tau_{P\setminus T}(H-T)>K$
       \textbf{then} \Return $\mathrm{No}$

\State Construct $X$ and the interaction groups

\State \textbf{if} $E(H[X])\ne\varnothing$
       \textbf{then} \Return $\mathrm{No}$

\State Retain and relabel the groups meeting a conflict in nondecreasing order of size

\State Compute $\ell_1,\ldots,\ell_r$ by~\eqref{eq:localbound}

\State $\delta\gets K-|T|-\sum_{i=1}^r\ell_i$
       \label{line:initialslack}

\State \textbf{if} $\delta<0$
       \textbf{then} \Return $\mathrm{No}$

\State $\pi\gets\mathrm{id}_V$

\For{$i=1,\ldots,r$}

    \State $K_i\gets\ell_i+\delta$

    \State $\mu_i\gets\mathrm{Minimize}$ if $i<r$
           and $\mu_i\gets\mu$ otherwise

    \State $(z,\sigma_i)\gets
           \mathrm{LocalSearch}(i,K_i,\mu_i,\Lambda)$

    \If{$z\in\{\mathrm{No},\mathrm{Unknown}\}$}
        \State \Return $z$
    \ElsIf{$z=\mathrm{Feasible}$ and $i<r$}
        \State \Return $\mathrm{Unknown}$
    \EndIf

    \State $\pi\gets\pi\circ\sigma_i$

    \State $\delta\gets\delta-(c_i(\sigma_i)-\ell_i)$
           \label{line:slack}

\EndFor

\State Verify $\pi\in\mathcal P_F$ and
       $E(\pi(R))\cap E_B=\varnothing$

\State Verify $|T\cup\supp(\pi)|\leq K$

\State \Return $(z,\pi)$

\end{algorithmic}
\end{algorithm}

\begin{proposition}\label{prop:algexact}
With no search limits, Algorithm~\ref{alg:exact} decides whether $\OPT(R,B,F,T)\leq K$. In minimization mode, it returns an optimal repair whenever this inequality holds.
\end{proposition}

\begin{proof}
The preliminary tests are justified by~\eqref{eq:coverbound}, \eqref{eq:scc}, \eqref{eq:factor} and~\eqref{eq:localbound}.

At the beginning of iteration $i$, we have $c_j(\sigma_j)=m_j$ for every $j<i$. By lines~\ref{line:initialslack} and~\ref{line:slack}, the value of $\delta$ equals $\delta_i$. Hence $K_i=\ell_i+\delta$ satisfies~\eqref{eq:localbudget}.

Combining~\eqref{eq:factor}, \eqref{eq:localbound} and~\eqref{eq:localbudget}, we obtain
\begin{align*}
    \OPT(R,B,F,T)-K
    &=m_i-K_i+\sum_{j=i+1}^r(m_j-\ell_j)\\
    &\geq m_i-K_i.
\end{align*}
Consequently, if $m_i>K_i$ for some $i$, then $\OPT(R,B,F,T)>K$. Conversely, if $\OPT(R,B,F,T)\leq K$, then every local problem can be solved within its allocated budget.

Since $K_r=K-|T|-\sum_{j=1}^{r-1}m_j$, any $\sigma_r\in\mathcal M_r$ with $c_r(\sigma_r)\leq K_r$ yields a repair $\pi=\sigma_1\circ\cdots\circ\sigma_r$ satisfying
\begin{align*}
    |T\cup\supp(\pi)|
    &=|T|+\sum_{j=1}^{r-1}m_j+c_r(\sigma_r)\\
    &\leq K.
\end{align*}
In minimization mode, $c_r(\sigma_r)=m_r$, so $\pi$ is optimal by~\eqref{eq:factor}.
\end{proof}

\subsection{Branch-and-bound algorithms}\label{sec:assignmentsearch}

Fix $1\leq i\leq r$ and write $Q=Q_i$. By~\eqref{eq:local-domain}, the local problem is to find a permutation of $Q$ of minimum cost satisfying $\sigma(u)\in A_X(u)$ for every $u\in Q$ and $E(\sigma(R[Q]))\cap E_B=\varnothing$.

In both algorithms, let $\sigma_i$ be the best local repair found so far and let $b_i=c_i(\sigma_i)$. Initially, $\sigma_i=\bot$ and $b_i=+\infty$. We discard any node with lower bound $a$ whenever $a>K_i$ or $a\geq b_i$. In decision mode, the search terminates upon finding a local repair of cost at most $K_i$. For a permutation $f$ of a subset of $V$, let $\bar f$ denote its extension by the identity to $V$.

\paragraph{Assignment search.}

Algorithm~\ref{alg:assignment} uses the linear assignment relaxation of Sect.~\ref{sec:assignment-model}. If an optimal assignment contains a conflict, we branch on the two incompatible assignments responsible for it.

For each $u\in Q$, let $D(u)\subseteq A_X(u)$ be its current domain and write $D^{-1}(v)=\{u\in Q:v\in D(u)\}$. The lower bound is
\[
    \lambda(D)=
    \min_{\substack{f\in\operatorname{Sym}(Q)\\
                    f(u)\in D(u)\ (u\in Q)}}
    \sum_{u\in Q}d_{u f(u)}.
\]
For a set of assignment constraints $\mathcal C$, let $D[\mathcal C]$ denote the domains obtained by imposing $\mathcal C$ on $D$. Initially, $D(u)=A_X(u)$ for every $u\in Q$.

\begin{algorithm}[t]
\caption{Assignment search}\label{alg:assignment}
\small
\begin{algorithmic}[1]
\Procedure{AssignmentSearch}{$D$}
    \Repeat
        \State Fix $x_{uv}=1$ whenever $D(u)=\{v\}$
               or $D^{-1}(v)=\{u\}$
        \State Delete $v$ from $D(u)$ whenever
               $uw\in E(R[Q])$
               and $D(w)\subseteq N_B(v)\cup\{v\}$
        \State \textbf{if} some row or column is empty
               \textbf{then} \Return
    \Until{no domain changes}
    \State Compute $\lambda(D)$
    \State \textbf{if} $\lambda(D)>K_i$ or $\lambda(D)\geq b_i$
           \textbf{then} \Return
    \State Choose $f$ attaining $\lambda(D)$
    \If{$E(f(R[Q]))\cap E_B=\varnothing$}
        \State $(b_i,\sigma_i)\gets(\lambda(D),\bar f)$
        \State \Return
    \EndIf
    \State Choose $uw\in E(R[Q])$ with $f(u)f(w)\in E_B$
    \State $(v,z)\gets(f(u),f(w))$
    \State \Call{AssignmentSearch}{$D[x_{uv}=0]$}
    \State \Call{AssignmentSearch}{$D[x_{uv}=1,x_{wz}=0]$}
\EndProcedure
\end{algorithmic}
\end{algorithm}

By~\eqref{eq:apc_confs}, the two branches in Algorithm~\ref{alg:assignment} partition the feasible permutations at the current node~\cite{oncan}. In particular, if either $R[Q]$ or $B[Q]$ is edgeless, the assignment relaxation is exact.

\paragraph{Support search.}

For large $|Q|$ and small $K_i$, Algorithm~\ref{alg:support} searches directly over the support of a local repair.

Let $g:S\to Q$ be an injection with $S\subseteq Q$, $g(u)\in A_X(u)\setminus\{u\}$ for $u\in S$ and $g(u)g(w)\notin E_B$ for $uw\in E(R[S])$.

A partial assignment may force additional vertices to move. Define
\[
    U=N_{H_i}(X)\cup S\cup\im(g)
      \cup\bigcup_{u\in S}L(u,g(u)).
\]
Every $\sigma\in\mathcal M_i$ extending $g$ satisfies $U\subseteq\supp(\sigma)$. Since $\supp(\sigma)\setminus(U\cup T_i)$ covers $H_i-(U\cup T_i)$, we obtain
\begin{equation}\label{eq:supportlb}
\begin{aligned}
    c_i(\sigma)&\geq a(g),\\
    a(g)&=|U\setminus T_i|\\
        &\quad+\tau_{Q\setminus(U\cup T_i)}
        \bigl(H_i-(U\cup T_i)\bigr).
\end{aligned}
\end{equation}

For $u\in Q\setminus S$, let
\[
    D_g(u)=A_X(u)\setminus
    \left(\{u\}\cup\im(g)\cup
    \bigcup_{w\in S\cap N_R(u)}N_B(g(w))\right).
\]
These are the possible images of $u$ if it belongs to the support of a completion of $g$.

For $Y\subseteq Q$, let $\nu_g(Y)$ be the maximum matching size in the bipartite graph with parts $U\setminus S$ and $Y$ and edges $uv$ with $v\in D_g(u)\cap Y$, using separate copies of the two parts.

Writing $h=|U\setminus S|$, every feasible completion $\sigma$ satisfies
\begin{equation}\label{eq:matching-bound}
\begin{aligned}
    \nu_g(Q)&=h,\\
    c_i(\sigma)&\geq |U\setminus T_i|
    +h-\nu_g(U\cup T_i).
\end{aligned}
\end{equation}
Indeed, $\sigma|_{U\setminus S}$ induces a matching of size $h$~\cite{hall}, of which at most $\nu_g(U\cup T_i)$ edges have their images in $U\cup T_i$. Each remaining image must also belong to $\supp(\sigma)$ and incurs additional recourse.

\begin{algorithm}[t]
\caption{Support-bounded search}\label{alg:support}
\small
\begin{algorithmic}[1]
\Procedure{SupportSearch}{$g$}
    \State $S\gets\dom(g)$
    \State $U\gets N_{H_i}(X)\cup S\cup\im(g)
           \cup\bigcup_{u\in S}L(u,g(u))$
    \State \textbf{if} $U\not\subseteq Q$
           \textbf{then} \Return
    \State $h\gets |U\setminus S|$
    \State \textbf{if} $\nu_g(Q)<h$
           \textbf{then} \Return
    \State $a\gets\max\{a(g),|U\setminus T_i|+h-\nu_g(U\cup T_i)\}$
    \State \textbf{if} $a>K_i$ or $a\geq b_i$
           \textbf{then} \Return
    \If{$U\ne S$}
        \State Choose $u\in U\setminus S$
        \State $W\gets\{u\}$
    \ElsIf{$E(H_i-U)\ne\varnothing$}
        \State Choose $xy\in E(H_i-U)$
        \State $W\gets\{x,y\}\cap Q$
    \Else
        \State $(b_i,\sigma_i)\gets(|U\setminus T_i|,\bar g)$
        \State \Return
    \EndIf
    \For{$u\in W$}
        \For{$v\in D_g(u)$}
            \State \Call{SupportSearch}{$g\cup\{(u,v)\}$}
        \EndFor
    \EndFor
\EndProcedure
\end{algorithmic}
\end{algorithm}

Algorithm~\ref{alg:support} starts with the empty map.

\paragraph{Correctness and complexity.}

The following proposition establishes the correctness of both algorithms and bounds the depths of their search trees.

\begin{proposition}\label{prop:support}
With no search limits, Algorithms~\ref{alg:assignment} and~\ref{alg:support} decide whether $m_i\leq K_i$ and, in minimization mode, return a local repair of cost $m_i$ whenever $m_i\leq K_i$. The depths of their search trees are at most
$\sum_{u\in Q}|A_X(u)|$ and $\min\{|Q|,K_i+|T_i|\}$, respectively.
\end{proposition}

\begin{proof}
In Algorithm~\ref{alg:assignment}, the domain reductions preserve all feasible permutations, $\lambda(D)$ is a lower bound on their costs, and the two branches partition the feasible set. Each branch strictly decreases $\sum_{u\in Q}|D(u)|$, giving the first depth bound.

In Algorithm~\ref{alg:support}, every feasible completion moves all vertices of $U$ and at least one endpoint of each edge of $H_i-U$. Hence it is consistent with at least one branch.

If $S=U$ and $E(H_i-U)=\varnothing$, then $\im(g)=U$ and $L(u,g(u))\subseteq U$ for every $u\in U$. By Lemma~\ref{lem:safety}, $\bar g\in\mathcal M_i$ and $c_i(\bar g)=|U\setminus T_i|$. The pruning rules follow from~\eqref{eq:supportlb} and~\eqref{eq:matching-bound}.

Finally, each branch of Algorithm~\ref{alg:support} increases $|S|$ by one. By~\eqref{eq:supportlb}, every surviving node satisfies
\[
    |S|\leq |U|\leq K_i+|T_i|.
\]
Equality $|S|=K_i+|T_i|$ forces $S=U$, $T_i\subseteq U$ and $E(H_i-U)=\varnothing$. The algorithm therefore terminates at this node. Since $S\subseteq Q$, the search depth is at most $\min\{|Q|,K_i+|T_i|\}$.
\end{proof}

\FloatBarrier

\section{A heuristic algorithm for online repair}\label{sec:heuristic}

The exact algorithm in Sect.~\ref{sec:exact} may be computationally expensive for large instances. In this section, we present a heuristic algorithm for online repair based on short directed cycles in the zero-arc digraph. Each accepted cycle removes at least one conflict without introducing any new conflict.

\subsection{Cycle search procedure}\label{sec:zero}

Recall that the zero-arc digraph $Z$ has vertex set $P$ and arc set $A(Z)=\{(u,v)\in P^2:u\ne v,\ L(u,v)=\varnothing\}$. For each $x\in P$, its out- and in-neighborhoods are given by
\[
\begin{aligned}
    Z^+(x)&=(P\setminus\{x\})\setminus
    \bigcup_{w\in N_R(x)}N_B(w),\\
    Z^-(x)&=(P\setminus\{x\})\setminus
    \bigcup_{w\in N_B(x)}N_R(w).
\end{aligned}
\]
Throughout this subsection, $R$, $H$ and $Z$ refer to the current red graph, conflict graph and zero-arc digraph, respectively.

For a free endpoint $x$ of a conflict, we search for a safe directed cycle $c=(v_1,\ldots,v_\ell)$ in $Z$ with $v_1=x$. By Lemma~\ref{lem:safety}, it suffices to check that $E(c(R[\supp(c)]))\cap E_B=\varnothing$. Let $T$ be the set of positions used by the preceding exchanges. For a directed path $(v_1,\ldots,v_t)$ with $t<\ell$, write $S_t=\{v_1,\ldots,v_t\}$. We extend the path by a vertex $v$ satisfying
\[
    v\in Z^+(v_t)\setminus
    \left(S_t\cup
    \bigcup_{\substack{1\leq j<t\\v_jv_t\in E_R}}
    N_B(v_{j+1})\right),
    \qquad
    |T\cup S_t\cup\{v\}|\leq K.
\]
For $t=\ell-1$, we additionally require $v\in Z^-(x)$ and check the closing assignment. Since every excluded extension violates either an assignment constraint or the budget constraint, an exhaustive search enumerates all safe directed $\ell$-cycles through $x$ within the budget.

Algorithm~\ref{alg:zero} considers cycle lengths $\ell=2,\ldots,6$ in increasing order. For each $\ell$, it visits the free endpoints of conflicts in nonincreasing order of their degrees in $H$, breaking ties by vertex label. The procedure $\mathrm{FindCycle}$ returns the first admissible cycle found by the depth-first search, or $\bot$ if none is found within the search limits $\Lambda$.

\begin{algorithm}[t]
\caption{Zero-arc switching algorithm (\dz)}\label{alg:zero}
\begin{algorithmic}[1]
\Require $R,B,F,K$ and search limits $\Lambda$
\Ensure A verified repair of cost at most $K$, or $\mathrm{Unknown}$
\State $R_0\gets R$, $T\gets\varnothing$, $\mathcal C\gets()$
\State $H\gets(V,E_R\cap E_B)$
\While{$E(H)\ne\varnothing$ and the search limits are not reached}
    \State Construct the required neighborhoods of $Z$
    \State $c\gets\bot$
    \For{$\ell=2,\ldots,6$}
        \For{$x\in P$ with $d_H(x)>0$ in the prescribed order}
            \State $c\gets\Call{FindCycle}{x,\ell,Z,R,B,T,K,\Lambda}$
            \State \textbf{if} $c\ne\bot$ \textbf{then break}
        \EndFor
        \State \textbf{if} $c\ne\bot$ \textbf{then break}
    \EndFor
    \State \textbf{if} $c=\bot$ \textbf{then break}
    \State $R\gets c(R)$
    \State $H\gets(V,E(H-\supp(c)))$
    \State $T\gets T\cup\supp(c)$
    \State Append $c$ to $\mathcal C$
\EndWhile
\If{$E(H)=\varnothing$}
    \State Verify $\mathcal C$ on $R_0$ as in Sect.~\ref{sec:replay}
    \State \Return $\mathcal C$
\EndIf
\State \Return \Call{Base}{$R_0,B,F,K,\Lambda_{\mathrm{rem}}$}
\end{algorithmic}
\end{algorithm}

If the direct search fails, Algorithm~\ref{alg:zero} discards the preceding exchanges and invokes the baseline algorithm \base\ on the original instance with the remaining search allowance $\Lambda_{\mathrm{rem}}$. The baseline combines safe transpositions with a local search procedure, as described in Sect.~\ref{sec:setup}.

The following proposition bounds the number of exchanges in the direct phase of Algorithm~\ref{alg:zero}.

\begin{proposition}\label{prop:zero}
Let $H_0$ be the initial conflict graph and let $c_1,\ldots,c_t$ be the cycles accepted in the direct phase of Algorithm~\ref{alg:zero}. For $1\leq j\leq t$, let $T_j=\bigcup_{k=1}^j\supp(c_k)$ and let $H_j$ be the conflict graph after applying $c_j$. Then
\[
    E(H_j)=E(H_0-T_j),
    \qquad
    j+1\leq |T_j|\leq K.
\]
In particular, if $K\geq2$, then $t\leq\min\{|E(H_0)|,K-1\}$.
\end{proposition}

\begin{proof}
Let $T_0=\varnothing$. By Lemma~\ref{lem:safety}, $E(H_j)=E(H_{j-1}-\supp(c_j))=E(H_0-T_j)$. Since $\supp(c_j)$ contains an endpoint of an edge of $H_{j-1}$, we have $|E(H_j)|<|E(H_{j-1})|$ and $|T_j|>|T_{j-1}|$. The result follows from $|T_1|\geq2$ whenever $t\geq1$ and the budget constraint.
\end{proof}

Consequently, if $E(H_t)=\varnothing$, then $c_t\circ\cdots\circ c_1$ is a repair with recourse at most $K$. Conversely, failure of the direct search does not imply infeasibility, even with no search limits, as shown by Example~\ref{ex:atomic}.

\subsection{Transposition selection rule}\label{sec:ranking}

For a free endpoint $x$ of a conflict, let
\[
    S_x=\{y\in Z^+(x)\cap Z^-(x):
    xy\notin E(H),\ |T\cup\{x,y\}|\leq K\}.
\]
By Lemma~\ref{lem:safety}, $S_x$ consists precisely of the vertices $y$ for which $(x,y)$ is a safe transposition within the budget. For every $y\in S_x$, the additional recourse is $\ind\{x\notin T\}+\ind\{y\notin T\}$ and the number of conflicts removed is $d_H(x)+d_H(y)$. This motivates the lexicographic selection rule
\begin{equation}\label{eq:rank}
    y^*\in\operatorname*{arg\,min}_{y\in S_x}
    \bigl(\ind\{y\notin T\},-d_H(y),y\bigr).
\end{equation}
For a fixed $x$, this rule minimizes the additional recourse and, subject to this, maximizes the number of conflicts removed. Ties are broken by vertex label.

We denote by \ranked\ the variant of Algorithm~\ref{alg:zero} using~\eqref{eq:rank} in the length-two search. The original algorithm \dz\ selects the admissible partner of smallest label. The two algorithms use the same endpoint order and the same search procedure for longer cycles. If $|E(H)|=1$ and $T=\varnothing$, all vertices of $S_x$ tie on the first two criteria in~\eqref{eq:rank}, so the two selection rules coincide.

For instances with a single conflict, an exhaustive search for safe transpositions yields the following optimality certificate.

\begin{proposition}\label{prop:quality}
Suppose that $|E(H)|=1$, $T=\varnothing$ and $K\geq3$. Let $\ell$ be the length of a cycle returned by the direct phase of Algorithm~\ref{alg:zero}. If $\ell\geq3$, suppose further that the length-two search has been completed. Then
\[
    \min\{3,\ell\}\leq\OPT(R,B,F,\varnothing)\leq\ell.
\]
In particular, every such cycle of length at most three is optimal.
\end{proposition}

\begin{proof}
Every repair moves at least two vertices. A repair of cost two is a safe transposition involving a free endpoint of the unique conflict. Thus the completed length-two search excludes such a repair whenever $\ell\geq3$. The upper bound follows since the selected cycle is safe and its support covers $H$.
\end{proof}

The effect of the selection rule~\eqref{eq:rank} on instances with several conflicts is examined in Sect.~\ref{sec:batches}.

\subsection{	Verification and graph updates}\label{sec:replay}

Let $c_1,\ldots,c_m$ be a sequence of cycles on $P$, $T=\bigcup_{j=1}^m\supp(c_j)$ and $\pi=c_m\circ\cdots\circ c_1$. In this subsection, $R$ and $H$ denote the original red graph and conflict graph, respectively.

Since $\pi$ fixes $V\setminus T$ pointwise, the sequence gives a repair of recourse at most $K$ if and only if $|T|\leq K$, $E(H-T)=\varnothing$ and
\[
    \pi(N_R(u))\cap N_B(\pi(u))=\varnothing
    \qquad\text{for every }u\in T.
\]
Indeed, every red edge with both endpoints outside $T$ remains unchanged, while every other red edge is tested at an endpoint in $T$.

To reconstruct the adjacency lists of $\pi(R)$, let $A=N_R(T)\setminus T$. Since $\pi(T)=T$, we have
\[
    N_{\pi(R)}(\pi(u))=
    \begin{cases}
        \pi(N_R(u)), & u\in T,\\
        (N_R(u)\setminus T)\cup\pi(N_R(u)\cap T), & u\in A,\\
        N_R(u), & u\notin T\cup A.
    \end{cases}
\]
Thus only the adjacency lists indexed by $T\cup A$ need to be reconstructed. We refer to this procedure as \emph{delta replay}. Computing the composition of the cycles on $T$ requires $O(mK)$ time, and the remaining adjacency lists can be retained unchanged.
\section{Computational experiments}\label{sec:results}

We evaluate the decomposition and cycle-based algorithms, followed by the effects of transposition selection, longer cycles and delta replay.

\subsection{Experimental setup}\label{sec:setup}

Unless otherwise stated, each update starts with $T=\varnothing$ and budget $K=24$. All repairs are verified. For a repair sequence $\Gamma$ with a known optimum, we measure the absolute gap $g=\operatorname{rec}(\Gamma)-\OPT(R,B,F,\varnothing)$, with recourse defined in~\eqref{eq:sequence-recourse}.

We use a composite heuristic \base\ that combines
recourse-aware transpositions, cycle search and tabu
search~\cite{glover,taillard}. It first searches for safe
transpositions using at most one fifth of its time allowance.
It visits a restricted vertex cover of $H$ in label order
and selects partners by~\eqref{eq:rank}. If this phase fails,
it restarts from the original graph and seeks cycles that
reduce the number of conflicts, first with disjoint supports
and then allowing reuse. It may restart with tabu search.
Both \base\ and \dz\ receive the same recourse budget and
total time limit. Since \dz\ uses \base\ as its fallback,
the comparison measures the additional benefit of the
proposed cycle search and local verification.

Algorithm~\ref{alg:zero} (\dz) searches for cycles of lengths two to six. For a time limit of $s$ seconds, the direct search uses at most $\min\{0.055,0.15s\}$ seconds and expands at most $1{,}800$ nodes per endpoint and length. The transposition scan at each endpoint counts as one node. If time expires, the search stops before trying a longer cycle. A repair is \emph{direct} if it is found before invoking \base. The variant \ranked\ uses~\eqref{eq:rank} to select transpositions. All heuristics operate without the optimization algorithm of Sect.~\ref{sec:exact}.

For reference values, we check for conflicts within $F$ and use the lower bound $\max\{2,\tau_P(H)\}$ when $E(H)\ne\varnothing$. A verified final permutation $\pi$ gives the upper bound $c=|\supp(\pi)|$ by Proposition~\ref{prop:cost}. After testing supports of size two and three, we use Algorithm~\ref{alg:exact} in minimization mode with budget $\min\{K,c-1\}$ if the bounds differ. Here $c=+\infty$ if no incumbent is available. A negative decision at $K$ certifies that no repair has cost at most $K$.

Algorithm~\ref{alg:exact} uses assignment search for $|Q_i|\leq64$, or for $|Q_i|\leq2{,}048$ if $R[Q_i]$ or $B[Q_i]$ is edgeless. Otherwise it uses support search. Matching bounds~\eqref{eq:matching-bound} are evaluated when $|U\setminus S|\leq32$.

We solve linear assignment problems using SciPy~\cite{jonker,crouse,scipy} and independently solve the integer program~\eqref{eq:apc}--\eqref{eq:apc_binary} using HiGHS through SciPy~\cite{huangfu,scipy}. The experiments use an AMD EPYC 9V74 processor and Python 3.12.16. The repeat decision and simultaneous conflict experiments use NumPy 2.3.5 and SciPy 1.17.0. Numerical libraries use one thread per process.

\subsection{Performance of the decomposition algorithm}\label{sec:exact-results}

We compare support search, support search with the matching bounds~\eqref{eq:matching-bound}, and the decomposed search of Sect.~\ref{sec:exact} on three classes of instances.

\begin{itemize}
    \item Random pairs. Five trials for each combination of $n\in\{64,128,256,512,1024\}$, graph family and degree regime described in Sect.~\ref{sec:batches}, giving 300 instances.
    \item Independent copies. For each $h\in\{1,4,8\}$, we isolate $h$ copies of Example~\ref{ex:atomic} by guards in a packed background. There are 24 instances with budget $6h$, the optimum, and 24 with budget $6h-1$. The total order is at most $4{,}096$.
    \item Hall instances. Eighty instances with independent free sets and prescribed domains. Half admit a perfect matching and half violate Hall's condition.
\end{itemize}

The random pairs and Hall instances use $K=2\tau_P(H)$. All methods receive the cover before timing. We exclude generation and independent replay, rotate method order and use four concurrent workers. Each run uses the same instances and a deadline of 100~ms.

\begin{table}[!htbp]
\caption{Decisions within 100~ms and median wall times in milliseconds over all instances, including timeouts. The three methods are support search (S), support search with matching bounds (M) and decomposed search (D).}\label{tab:exact}
\setlength{\tabcolsep}{3pt}
%
}
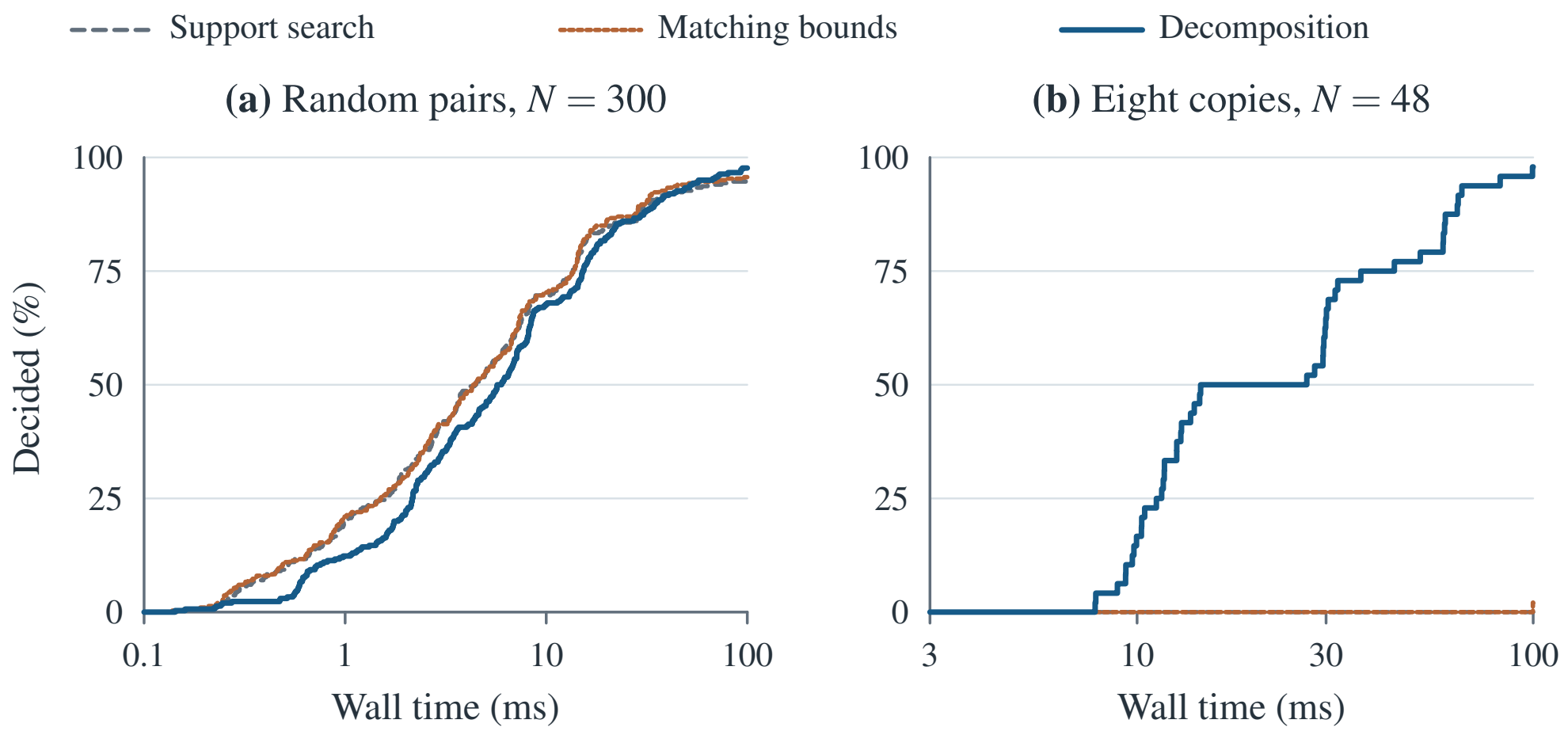
\caption{Decisions by wall time in the repeat run. Percentages include timeouts. The time axes are logarithmic and have different ranges.}\label{fig:times}
\end{figure}

The main gain occurs on instances with many independent groups. In the repeat run, all methods decide every instance with one or four copies. With eight copies, support search decides none of the 48 instances and matching bounds yield one decision. Decomposition yields 47 (Fig.~\ref{fig:times}). The two cycles within each copy must be chosen jointly, but Theorem~\ref{thm:factor} allows the copies to be solved independently. Decomposition reduces the median time on the copy instances from 29.06 to 14.43~ms in the repeat run and from 20.16 to 9.61~ms in the original run.

On random pairs, decomposition increases the median time but yields more decisions by the deadline. All three methods decide every Hall instance. We also compare Algorithm~\ref{alg:exact} with the integer program on 120 random instances of orders 10 to 16, including 67 instances with $K>2\tau_P(H)$. With 1.5~s per solver, they agree on 71 optima.

\subsection{Performance of algorithm}\label{sec:public}

We use public graphs as $B$ and generate $R$, $F$ and the updates. SuiteSparse~\cite{davis} contributes 837 square matrices with $100\leq n\leq4{,}000$ and $2n\leq\mathrm{nnz}\leq0.4n^2$. We take their off-diagonal patterns. DIMACS/COLOR~\cite{dimacs,colorarchive} and SNAP~\cite{snap} contribute 80 and 21 graphs, respectively. The SNAP graphs have published order at most 20,000. All graphs are made simple and undirected.

For a requested load $\lambda^\star\in\{1.5,3.5\}$, we generate a nearly regular red graph with target mean degree $\lambda^\star n/\bar d_B$, subject to the available complement degrees and a cap of $\lfloor0.45n\rfloor$. For SNAP with $n>4{,}000$ we also cap degrees at $\min\{512,\lfloor2{,}000{,}000/n\rfloor\}$. The achieved load is $\lambda=\bar d_R\bar d_B/n$. Since $ab\geq\lambda n$, instances with $\lambda\geq3$ satisfy neither $p>2ab$ nor the product condition in Appendix~\ref{app:bec}. We omit construction failures for both methods, leaving 1,666 SuiteSparse, 151 COLOR and 42 SNAP instances. The scientific subset consists of 1,185 SuiteSparse instances constructed by the main generator from 632 matrices in 31 scientific and engineering categories.

We fix $60\%$ of positions and introduce one conflict per update by degree-preserving switches, keeping both endpoints free. The methods receive identical initial states and matched seeds, and their order is randomized. Each repair determines the next state. A generation or repair failure ends the sequence. The time limit per repair is 1.5~s for $n\leq1{,}500$, 3~s for $1{,}500<n\leq4{,}000$ and 5~s otherwise.

\paragraph{Solution quality.}
For a successful first repair by \dz, let $c_i$ be its recourse and let $\ell_i=3$ if the direct search returns a cycle of length at least three, and $\ell_i=2$ otherwise. By Proposition~\ref{prop:quality} and the exhaustive transposition test,
\[
    0\leq c_i-\OPT(R_i,B_i,F_i,\varnothing)\leq c_i-\ell_i.
\]
Thus every repair of cost two and every direct three-cycle is optimal. On SuiteSparse, these certify 1,347 and 164 repairs, respectively, giving at least 1,511 optimal repairs out of 1,582 successes ($95.5\%$). The mean gap is at most 0.188 (Table~\ref{tab:cert}).

\begin{table}[!htbp]
\caption{First-update solution quality. Optimality certificates and gap bounds use all $S$ successes of \dz. Mean recourse uses common first repairs.}\label{tab:cert}
\setlength{\tabcolsep}{3pt}
\begin{tabular*}{\textwidth}{@{\extracolsep{\fill}}lrrrrr@{}}
\toprule
 & \multicolumn{3}{c}{Successful repairs by \dz} & \multicolumn{2}{c}{Mean recourse}\\
\cmidrule(lr){2-4}\cmidrule(l){5-6}
Collection & $S$ & Certified optimal & Gap bound & \base & \dz\\
\midrule
SuiteSparse & 1,582 & 1,511 (95.5\%) & 0.188 & 2.59 & 2.31\\
\quad Scientific subset & 1,148 & 1,105 (96.3\%) & 0.180 & 2.51 & 2.29\\
COLOR & 106 & 93 (87.7\%) & 0.519 & 2.97 & 2.64\\
SNAP & 41 & 40 (97.6\%) & 0.318 & 2.33 & 2.33\\
\bottomrule
\end{tabular*}
\end{table}

The difference in recourse is most apparent at high load. With $K=24$, the first repair has cost at most three on 375 of the 499 high-load SuiteSparse instances for \dz, compared with 277 for \base. Of the 98 additional instances, \base\ repairs 87 at higher cost and fails on 11.

\paragraph{Completion and computational time.}
Table~\ref{tab:completion} compares completion through three updates. On SuiteSparse, \dz\ completes 44 sequences that \base\ does not, while \base\ alone completes five. Of the net gain of 39, 27 occur at high load. On COLOR the net gain is nine. On SNAP the two methods complete the same sequences.

\begin{table}[!htbp]
\caption{Completion through three updates on $N$ instances. $W/L$ gives completions only by \dz\ and only by \base. The time ratio is the median of paired \base/\dz\ CPU times on $m$ common first repairs.}\label{tab:completion}
\setlength{\tabcolsep}{3pt}
\begin{tabular*}{\textwidth}{@{\extracolsep{\fill}}lrrrrrr@{}}
\toprule
 & & \multicolumn{3}{c}{Three updates} & \multicolumn{2}{c}{First update}\\
\cmidrule(lr){3-5}\cmidrule(l){6-7}
Collection & $N$ & \base & \dz & $W/L$ & $m$ & Time ratio\\
\midrule
\multicolumn{7}{@{}l}{All achieved loads}\\
SuiteSparse & 1,666 & 1,443 & \textbf{1,482} & 44/5 & 1,552 & 2.26\\
\quad Scientific subset & 1,185 & 1,080 & 1,100 & 24/4 & 1,133 & 2.17\\
COLOR & 151 & 82 & \textbf{91} & 9/0 & 101 & 2.15\\
SNAP & 42 & 38 & 38 & 0/0 & 40 & 2.78\\
\addlinespace
\multicolumn{7}{@{}l}{Achieved load $\lambda\geq3$}\\
SuiteSparse & 499 & 327 & \textbf{354} & 32/5 & 411 & 3.66\\
\quad Scientific subset & 259 & 185 & 198 & 17/4 & 223 & 3.83\\
COLOR & 71 & 17 & \textbf{24} & 7/0 & 29 & 6.40\\
SNAP & 7 & 4 & 4 & 0/0 & 6 & 24.39\\
\bottomrule
\end{tabular*}
\end{table}

We compare CPU times on common first repairs, since subsequent states may differ. The times include fallback and verification and exclude generation and the construction of blue adjacency masks. The median paired ratio of \base\ to \dz\ is 2.26 on SuiteSparse and 3.66 at high load. On SuiteSparse, \dz\ is faster on 1,470 of the 1,552 common first repairs (Fig.~\ref{fig:cpu}(a)). It saves 429 positions over 194 repairs and is faster on all 194, with a median time ratio of 6.04. On the 1,358 pairs of equal cost, the median ratio is 2.07 (Fig.~\ref{fig:cpu}(b)).

\begin{figure}[htbp]
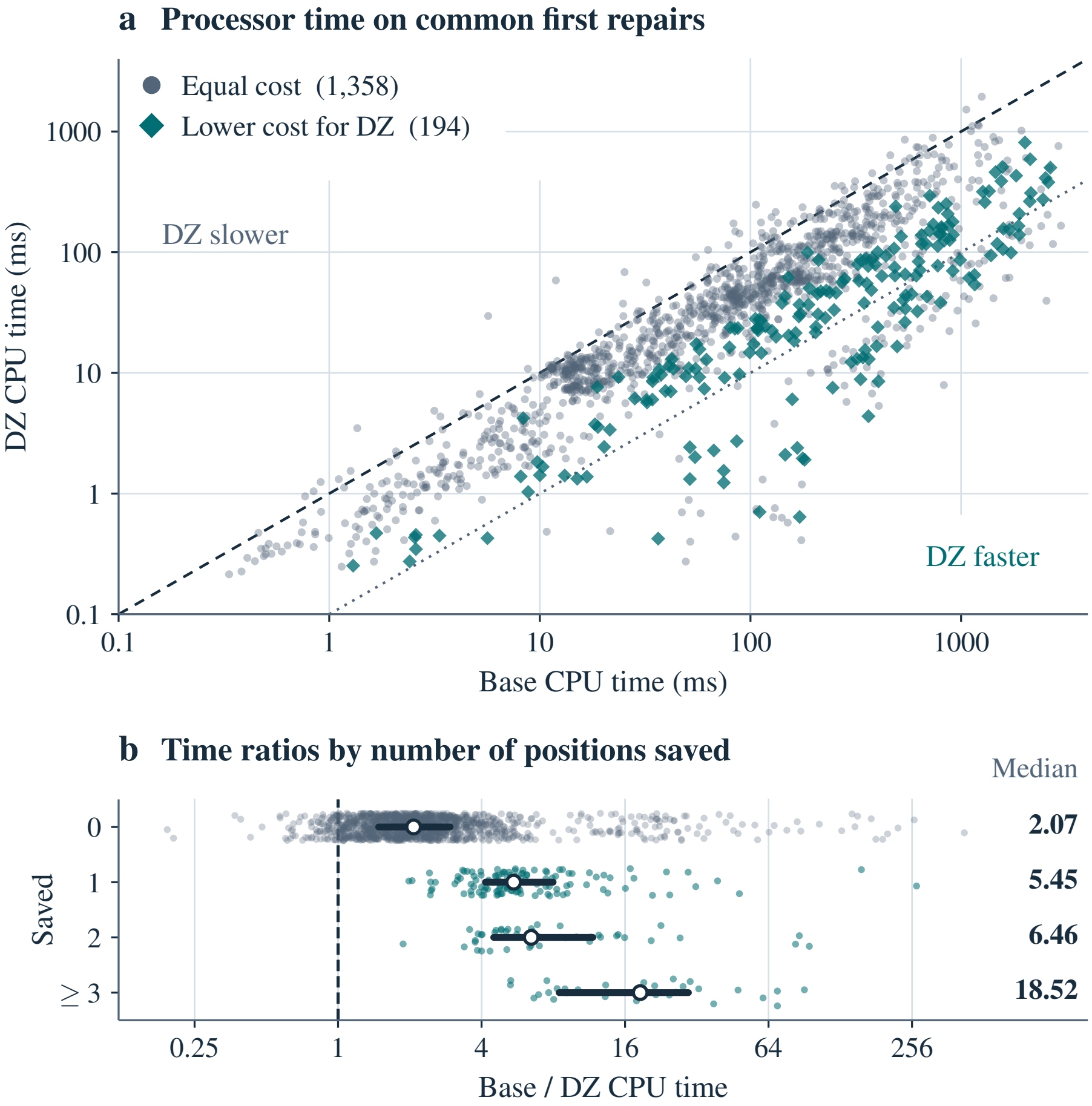

\centering
\resizebox{\linewidth}{!}{%
%
}
\caption{First updates repaired by both methods on SuiteSparse. (a) The dashed and dotted lines mark \base/\dz\ CPU time ratios of 1 and 10, respectively. (b) Positions saved equal the recourse of \base\ minus that of \dz. Circles and bars mark medians and interquartile ranges. Group sizes from top to bottom are 1,358, 120, 44 and 30. Time and ratio axes are logarithmic}\label{fig:cpu}
\end{figure}

\paragraph{Experiment on SuiteSparse.}
We repeat the five-update experiment on SuiteSparse with fresh seeds for the red graph, fixed set and updates. Each requested load contains 833 instances per run. At $\lambda^\star=3.5$, \dz\ completes 631 sequences in each run, compared with 583 and 593 for \base. The paired wins and losses are 52/4 and 40/2. At $\lambda^\star=1.5$, the corresponding completion counts are 801 versus 798 and 807 versus 805, with paired counts 3/0 and 3/1.

The gain varies across matrices and seeds. At $\lambda^\star=3.5$, only 15 matrices belong to both sets of wins for \dz. Two additional seeds on a stratified subset of 64 scientific matrices give eight of 128 matrix and load combinations favoring \dz\ for at least one seed and only one for all four seeds.

\subsection{Effect of transposition selection}\label{sec:batches}

In a preliminary experiment, \base\ and \dz\ both repaired all 64 feasible instances out of 72, but attained 50 and 19 optima, respectively. We now compare the label order in \dz\ with the selection rule~\eqref{eq:rank} for simultaneous conflicts. We use four blue graph families (unions of random matchings, unions of bipartite matchings, disjoint cliques and graphs with heterogeneous degrees) and three degree regimes. The sparse regime uses red and blue degree parameters $(3,4)$. The other two use $d\in\{\lfloor\sqrt{n/2}\rfloor,\lfloor\sqrt{2.5n}\rfloor\}$. The free set has size $n/2$ in the first two regimes and $\max\{16,n/8\}$ in the third. The initial red graph is a union of random matchings with blue edges omitted.

For $n\in\{64,128,256\}$, we cross the graph families and degree regimes with four conflict patterns. We add two to eight blue edges to $R$, sampled uniformly or forming a matching, one star or two stars, and keep their endpoints free. Each heuristic has 1.5~s. The optimization algorithm has 3~s and $10^6$ nodes without an incumbent. The independent integer program confirms 124 optima and 20 negative decisions on the 144 instances within 15~s per instance.

\begin{table}[!htbp]
\caption{Solution quality for simultaneous conflicts. Of the $N$ instances with $\OPT\leq K$, $m$ are repaired by all three methods. Mean gaps use these $m$ common repairs.}\label{tab:rank}
\setlength{\tabcolsep}{2.5pt}
\begin{tabular*}{\textwidth}{@{\extracolsep{\fill}}lrrrrrrrr@{}}
\toprule
 & & & \multicolumn{3}{c}{Optimal repairs} & \multicolumn{3}{c}{Mean gap}\\
\cmidrule(lr){4-6}\cmidrule(l){7-9}
Pattern & $N$ & $m$ & \base & \dz & \ranked & \base & \dz & \ranked\\
\midrule
Uniform & 30 & 30 & 22 & 2 & \textbf{24} & 0.73 & 2.53 & \textbf{0.67}\\
Matching & 32 & 32 & 23 & 4 & \textbf{25} & 0.97 & 2.38 & \textbf{0.56}\\
One star & 31 & 30 & \textbf{29} & 28 & 28 & \textbf{0.03} & 0.17 & 0.17\\
Two stars & 31 & 31 & \textbf{21} & 9 & 20 & 1.10 & 1.23 & \textbf{0.84}\\
\midrule
All & 124 & 123 & 95 & 43 & \textbf{97} & 0.72 & 1.59 & \textbf{0.56}\\
\bottomrule
\end{tabular*}
\end{table}

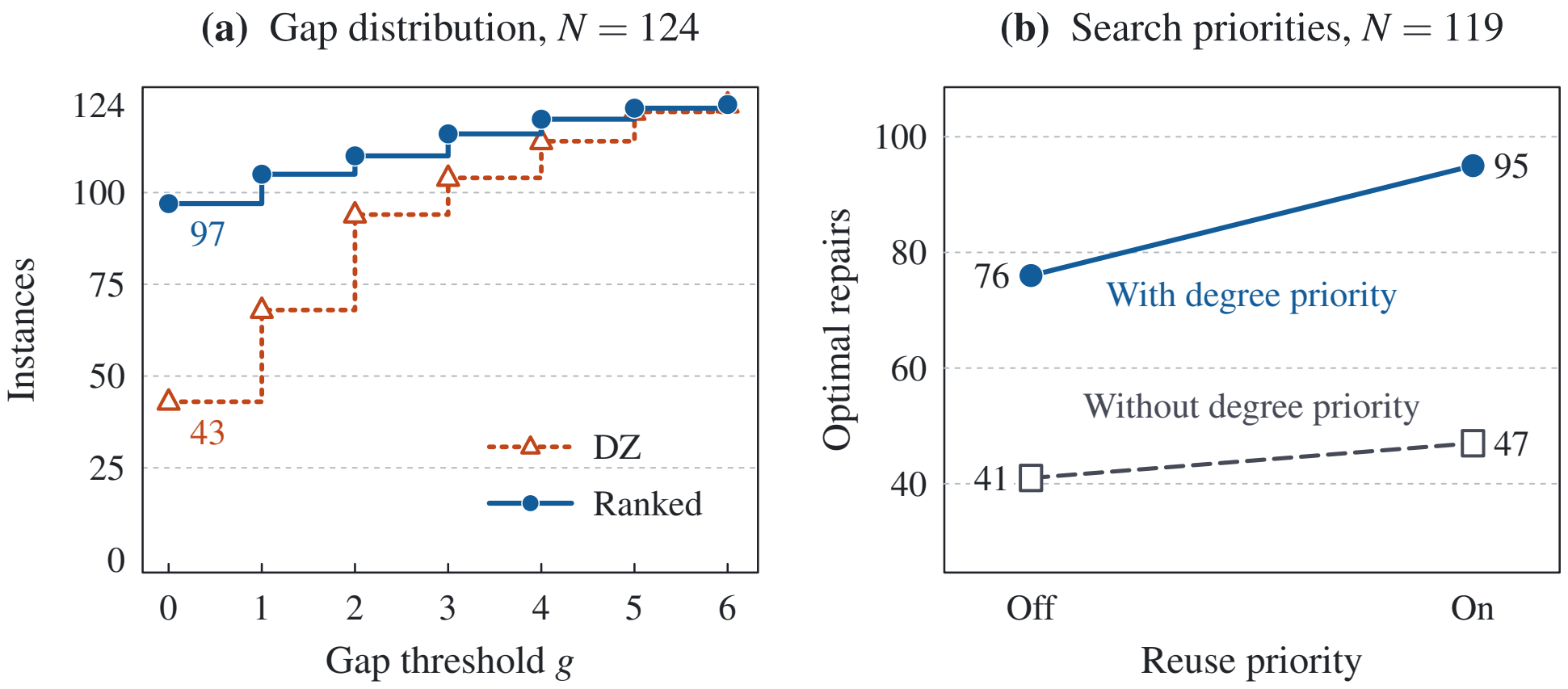
\begin{figure}[htbp]
\centering
\resizebox{\linewidth}{!}{%
\begin{tikzpicture}[x=1bp,y=1bp,line join=round,line cap=round,
 every node/.style={inner sep=0pt,outer sep=0pt,text=figInk,font=\normalfont\fontsize{9bp}{10bp}\selectfont},
 sub/.style={font=\normalfont\fontsize{9.5bp}{11bp}\selectfont},
 sm/.style={font=\normalfont\fontsize{8.3bp}{9.4bp}\selectfont},
 fine/.style={font=\normalfont\fontsize{7.9bp}{8.9bp}\selectfont},
 grid/.style={draw=figGuide,line width=.38bp,dash pattern=on 1bp off 1.55bp},
 edge/.style={draw=figInk,line width=.48bp}]
\definecolor{figInk}{HTML}{202328}
\definecolor{figDark}{HTML}{464956}
\definecolor{figGuide}{HTML}{B6BCC1}
\definecolor{figBlue}{HTML}{125C9A}
\definecolor{figRed}{HTML}{C14619}
\path[use as bounding box] (0,0) rectangle (368.5,163);
\node[sub] at (104,154) {\textbf{(a)}\enspace Gap distribution, $N=124$};
\node[sub] at (289,154) {\textbf{(b)}\enspace Search priorities, $N=119$};
\node[sm] at (39.000,21.000) {0};
\draw[edge] (39.000,29.000)--(39.000,31.000);
\node[sm] at (60.500,21.000) {1};
\draw[edge] (60.500,29.000)--(60.500,31.000);
\node[sm] at (82.000,21.000) {2};
\draw[edge] (82.000,29.000)--(82.000,31.000);
\node[sm] at (103.500,21.000) {3};
\draw[edge] (103.500,29.000)--(103.500,31.000);
\node[sm] at (125.000,21.000) {4};
\draw[edge] (125.000,29.000)--(125.000,31.000);
\node[sm] at (146.500,21.000) {5};
\draw[edge] (146.500,29.000)--(146.500,31.000);
\node[sm] at (168.000,21.000) {6};
\draw[edge] (168.000,29.000)--(168.000,31.000);
\node[anchor=east,sm] at (29.000,32.000) {0};
\draw[grid] (33.000,53.169)--(175.000,53.169);
\node[anchor=east,sm] at (29.000,53.169) {25};
\draw[grid] (33.000,74.339)--(175.000,74.339);
\node[anchor=east,sm] at (29.000,74.339) {50};
\draw[grid] (33.000,95.508)--(175.000,95.508);
\node[anchor=east,sm] at (29.000,95.508) {75};
\draw[grid] (33.000,116.677)--(175.000,116.677);
\node[anchor=east,sm] at (29.000,116.677) {100};
\node[anchor=east,sm] at (29.000,137.000) {124};
\node[rotate=90] at (5.000,85.000) {Instances};
\node[] at (104.000,8.000) {Gap threshold $g$};
\draw[edge] (33.000,29.000) rectangle (175.000,141.000);
\draw[figRed,line width=1.08bp,dash pattern=on 1.05bp off 1.85bp] (39.000,68.411)
   -| (60.500,89.581) -| (82.000,111.597) -| (103.500,120.065) -| (125.000,128.532) -| (146.500,135.306) -| (168.000,137.000) -- (168.000,137.000);
\draw[figRed,fill=white,line width=.78bp] (39.000,71.171) -- (41.400,66.711) -- (36.600,66.711) -- cycle;
\draw[figRed,fill=white,line width=.78bp] (60.500,92.341) -- (62.900,87.881) -- (58.100,87.881) -- cycle;
\draw[figRed,fill=white,line width=.78bp] (82.000,114.357) -- (84.400,109.897) -- (79.600,109.897) -- cycle;
\draw[figRed,fill=white,line width=.78bp] (103.500,122.825) -- (105.900,118.365) -- (101.100,118.365) -- cycle;
\draw[figRed,fill=white,line width=.78bp] (125.000,131.292) -- (127.400,126.832) -- (122.600,126.832) -- cycle;
\draw[figRed,fill=white,line width=.78bp] (146.500,138.066) -- (148.900,133.606) -- (144.100,133.606) -- cycle;
\draw[figRed,fill=white,line width=.78bp] (168.000,139.760) -- (170.400,135.300) -- (165.600,135.300) -- cycle;
\node[anchor=west,sm,text=figRed] at (44.000,61.411) {43};
\draw[figBlue,line width=1.16bp] (39.000,114.137)
   -| (60.500,120.911) -| (82.000,125.145) -| (103.500,130.226) -| (125.000,133.613) -| (146.500,136.153) -| (168.000,137.000) -- (168.000,137.000);
\fill[figBlue,draw=white,line width=.28bp] (39.000,114.137) circle[radius=2.34bp];
\fill[figBlue,draw=white,line width=.28bp] (60.500,120.911) circle[radius=2.34bp];
\fill[figBlue,draw=white,line width=.28bp] (82.000,125.145) circle[radius=2.34bp];
\fill[figBlue,draw=white,line width=.28bp] (103.500,130.226) circle[radius=2.34bp];
\fill[figBlue,draw=white,line width=.28bp] (125.000,133.613) circle[radius=2.34bp];
\fill[figBlue,draw=white,line width=.28bp] (146.500,136.153) circle[radius=2.34bp];
\fill[figBlue,draw=white,line width=.28bp] (168.000,137.000) circle[radius=2.34bp];
\node[anchor=west,sm,text=figBlue] at (44.000,107.137) {97};
\draw[figRed,line width=1.08bp,dash pattern=on 1.05bp off 1.85bp] (113.000,58.000)--(132.000,58.000);
\draw[figRed,fill=white,line width=.78bp] (122.500,60.277) -- (124.480,56.597) -- (120.520,56.597) -- cycle;
\node[sm,anchor=west] at (137.000,58.000) {DZ};
\draw[figBlue,line width=1.16bp] (113.000,45.000)--(132.000,45.000);
\fill[figBlue,draw=white,line width=.28bp] (122.500,45.000) circle[radius=1.99bp];
\node[sm,anchor=west] at (137.000,45.000) {Ranked};
\draw[edge] (218.000,29.000) rectangle (360.000,141.000);
\draw[grid] (218.000,49.494)--(360.000,49.494);
\node[anchor=east,sm] at (214.000,49.494) {40};
\draw[grid] (218.000,76.183)--(360.000,76.183);
\node[anchor=east,sm] at (214.000,76.183) {60};
\draw[grid] (218.000,102.872)--(360.000,102.872);
\node[anchor=east,sm] at (214.000,102.872) {80};
\draw[grid] (218.000,129.562)--(360.000,129.562);
\node[anchor=east,sm] at (214.000,129.562) {100};
\node[rotate=90] at (194.000,85.000) {Optimal repairs};
\draw[figDark,line width=.95bp,dash pattern=on 4bp off 2.25bp] (238.000,50.828)--(340.000,58.835);
\draw[figDark,fill=white,line width=.74bp] (235.550,47.909) rectangle (240.450,53.747);
\node[sm,fill=white,inner sep=.8bp] at (229.000,50.828) {41};
\draw[figDark,fill=white,line width=.74bp] (337.550,55.916) rectangle (342.450,61.754);
\node[sm,fill=white,inner sep=.8bp] at (349.000,58.835) {47};
\node[sm,text=figDark,fill=white,inner sep=.7bp] at (289.000,66.746) {Without degree priority};
\draw[figBlue,line width=1.16bp] (238.000,97.534)--(340.000,122.889);
\fill[figBlue,draw=white,line width=.28bp] (238.000,97.534) circle[radius=2.79bp];
\node[sm,fill=white,inner sep=.8bp] at (229.000,97.534) {76};
\fill[figBlue,draw=white,line width=.28bp] (340.000,122.889) circle[radius=2.79bp];
\node[sm,fill=white,inner sep=.8bp] at (349.000,122.889) {95};
\node[sm,text=figBlue,fill=white,inner sep=.7bp] at (289.000,92.340) {With degree priority};
\node[sm] at (238,21) {Off};
\node[sm] at (340,21) {On};
\node[] at (289,8) {Reuse priority};
\end{tikzpicture}%
}
\caption{Transposition selection. (a) Number of repairs with gap at most $g$. (b) Optimal repairs on instances repaired by all four orderings without fallback or a time limit.}\label{fig:batch}
\end{figure}

Both \dz\ and \ranked\ repair all 124 feasible instances. Ranking reduces recourse on 57, preserves it on 66 and increases it on one. The number of optimal repairs rises from 43 to 97, and the number within one position of the optimum rises from 68 to 105 (Fig.~\ref{fig:batch}(a)). The gains are concentrated in uniform conflicts, matchings and pairs of stars. The rules give identical costs on single stars. \base\ attains one more optimum on each star pattern. Over the 123 common repairs, ranking reduces the mean gap from 1.59 to 0.56.

To separate the two priorities in~\eqref{eq:rank}, we repeat the direct search using an independent implementation, with the same budget and node limit, no time limit and no fallback. Among the 119 instances repaired by all four orderings, label order gives 41 optima, reuse alone 47, conflict degree alone 76 and both priorities 95 (Fig.~\ref{fig:batch}(b)). The degree criterion accounts for most of the increase, while reuse gives a further gain.

\subsection{Effect of cycle length and local verification}\label{sec:ablation}

We compare \dz\ with \dtwo, which restricts the direct search to transpositions, and with \zfull, which uses full relabeling instead of delta replay. We also test \dc, which extends the search at lengths three to six by allowing at most two free obstructions per extension. All obstructions must belong to the final cycle, and safety is checked by Lemma~\ref{lem:safety}. The zero-arc and obstruction searches in \dc\ share the 55~ms allowance.

We select 48 SuiteSparse matrices by order and mean degree. We use five requested loads $\lambda^\star\in\{0.75,1.5,2.5,3.5,4.5\}$ and three pairs of fixed fraction and conflict count $(f,k)\in\{(0.6,1),(0.8,1),(0.6,4)\}$. We construct 705 of the 720 planned states and give each method the same state, time limit and budget. The low, middle and high load groups have $\lambda<1.5$, $1.5\leq\lambda<3$ and $\lambda\geq3$, respectively.

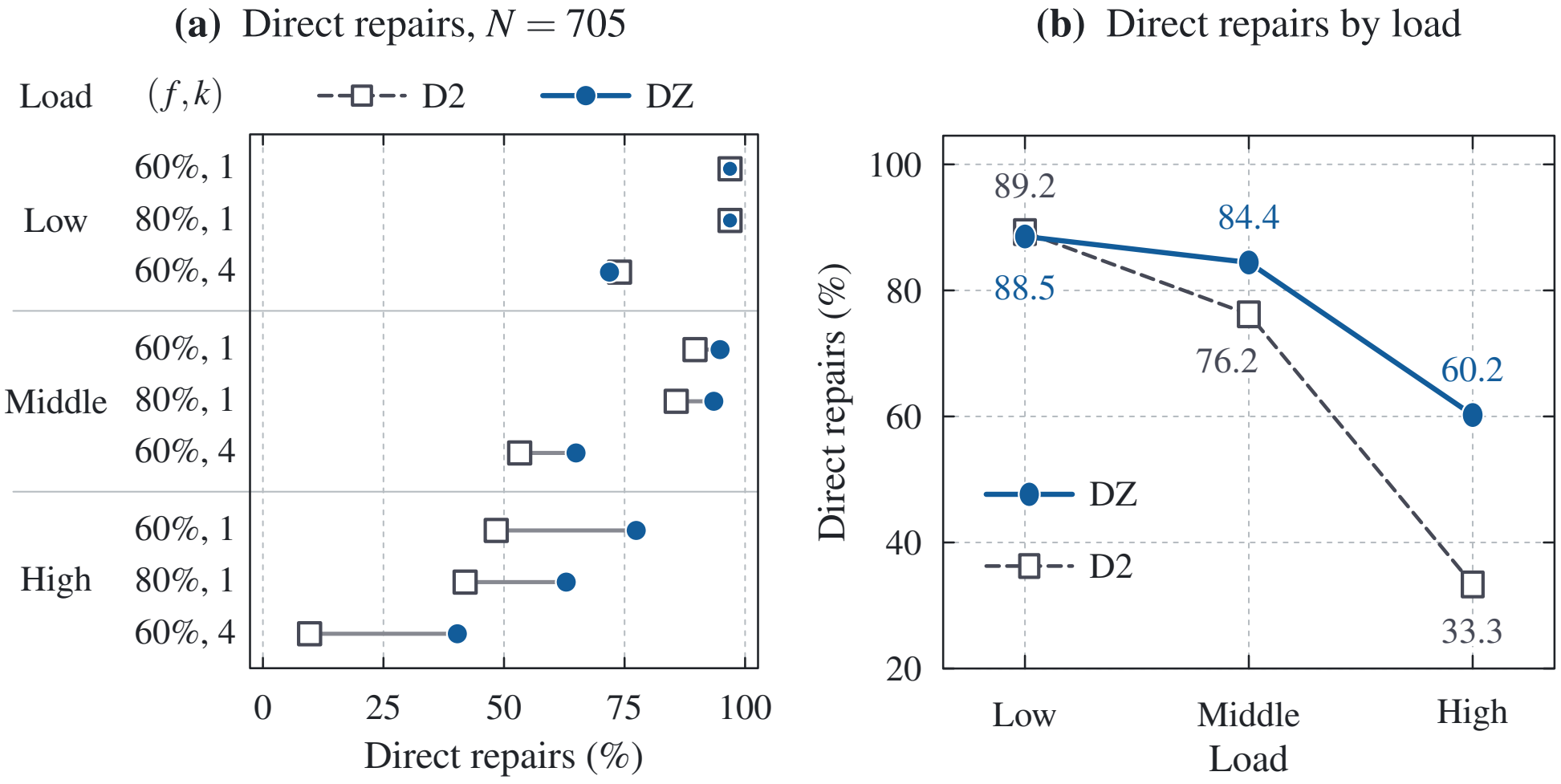
\begin{figure}[htbp]
\centering
\resizebox{\linewidth}{!}{%
\begin{tikzpicture}[x=1bp,y=1bp,line join=round,line cap=round,
 every node/.style={inner sep=0pt,outer sep=0pt,text=figInk,font=\normalfont\fontsize{9bp}{10bp}\selectfont},
 sub/.style={font=\normalfont\fontsize{9.5bp}{11bp}\selectfont},
 sm/.style={font=\normalfont\fontsize{8.3bp}{9.4bp}\selectfont},
 fine/.style={font=\normalfont\fontsize{7.9bp}{8.9bp}\selectfont},
 grid/.style={draw=figGuide,line width=.38bp,dash pattern=on 1bp off 1.55bp},
 edge/.style={draw=figInk,line width=.48bp}]
\definecolor{figInk}{HTML}{202328}
\definecolor{figDark}{HTML}{464956}
\definecolor{figGuide}{HTML}{B6BCC1}
\definecolor{figBlue}{HTML}{125C9A}
\definecolor{figRed}{HTML}{C14619}
\path[use as bounding box] (0,0) rectangle (368.5,182);
\tikzset{
  dTwo/.style={draw=figDark,line width=.85bp,dash pattern=on 3bp off 1.8bp},
  dZed/.style={draw=figBlue,line width=1.2bp},
  boxmark/.style={draw=figDark,fill=white,line width=.78bp},
  dotmark/.style={draw=white,fill=figBlue,line width=.42bp}}
\begin{scope}[yshift=-170bp]
\node[sub] at (92,343) {\textbf{(a)}\enspace Direct repairs, $N=705$};
\node[sm] at (12,327) {Load};
\node[sm] at (42,327) {$(f,k)$};
\draw[dTwo] (73,327)--(93,327);
\draw[boxmark] (80.8,324.8) rectangle (85.2,329.2);
\node[sm,anchor=west] at (97,327) {D2};
\draw[dZed] (125,327)--(145,327);
\draw[dotmark] (135,327) circle (2.45bp);
\node[sm,anchor=west] at (149,327) {DZ};
\foreach \xx/\val in {60/0,88/25,116/50,144/75,172/100}{
  \draw[grid] (\xx,194)--(\xx,318);
  \draw[edge] (\xx,194)--++(0,2.4) (\xx,318)--++(0,-2.4);
  \node[sm] at (\xx,185) {\val};
}
\foreach \yy/\lab in {298/Low,256/Middle,214/High}{
  \node[sm] at (12,\yy) {\lab};
  \node[sm] at (42,\yy+12) {60\%, 1};
  \node[sm] at (42,\yy) {80\%, 1};
  \node[sm] at (42,\yy-12) {60\%, 4};
}
\foreach \yy in {235,277}{\draw[figGuide,line width=.38bp] (2,\yy)--(175,\yy);}
\draw[edge] (57,194) rectangle (175,318);
\foreach \yy/\da/\dz/\nn in {310/93/93/96,298/93/93/96,286/71/69/96,
  268/69/73/77,256/66/72/77,244/41/50/77,
  226/30/48/62,214/26/39/62,202/6/25/62}{
  \pgfmathsetmacro{\xa}{60+112*\da/\nn}
  \pgfmathsetmacro{\xb}{60+112*\dz/\nn}
  \draw[figDark!65,line width=.95bp] (\xa,\yy)--(\xb,\yy);
  \draw[boxmark] (\xa-2.55,\yy-2.55) rectangle (\xa+2.55,\yy+2.55);
  \ifnum\da=\dz
    \fill[figBlue] (\xb,\yy) circle (1.62bp);
  \else
    \draw[dotmark] (\xb,\yy) circle (2.42bp);
  \fi
}
\node at (116,173) {Direct repairs (\%)};
\end{scope}
\node[sub] at (289,173) {\textbf{(b)}\enspace Direct repairs by load};
\begin{scope}[shift={(185bp,-10.58bp)},yscale=1.19]
\foreach \val in {20,40,60,80,100}{
  \pgfmathsetmacro{\yy}{29+1.23*(\val-20)}
  \draw[grid] (33,\yy)--(175,\yy);
  \draw[edge] (33,\yy)--++(2.5,0) (175,\yy)--++(-2.5,0);
  \node[sm,anchor=east] at (28,\yy) {\val};
}
\foreach \xx/\lab in {52/Low,104/Middle,156/High}{
  \draw[grid] (\xx,29)--(\xx,133);
  \draw[edge] (\xx,29)--++(0,2.5) (\xx,133)--++(0,-2.5);
  \node[sm] at (\xx,20) {\lab};
}
\draw[edge] (33,29) rectangle (175,133);
\node[rotate=90] at (8,81) {Direct repairs (\%)};

\foreach \xx/\da/\dz/\nn in {52/257/255/288,104/176/195/231,156/62/112/186}{
  \coordinate (two\xx) at (\xx,{29+1.23*(\da/\nn*100-20)});
  \coordinate (zed\xx) at (\xx,{29+1.23*(\dz/\nn*100-20)});
}
\draw[dTwo] (two52)--(two104)--(two156);
\draw[dZed] (zed52)--(zed104)--(zed156);
\foreach \xx/\va/\vb in {52/89.2/88.5,104/76.2/84.4,156/33.3/60.2}{
  \draw[boxmark] ([shift={(-2.4bp,-2.4bp)}]two\xx) rectangle ++(4.8,4.8);
  \draw[dotmark] (zed\xx) circle (2.5bp);
  \ifnum\xx=52
    \node[sm,text=figDark,fill=white,inner sep=.62bp] at ([yshift=9bp]two\xx) {\va};
    \node[sm,text=figBlue,fill=white,inner sep=.62bp] at ([yshift=-10bp]zed\xx) {\vb};
  \else
    \ifnum\xx=104
      \node[sm,text=figDark,fill=white,inner sep=.62bp] at ([xshift=-5bp,yshift=-9bp]two\xx) {\va};
    \else
      \node[sm,text=figDark,fill=white,inner sep=.62bp] at ([yshift=-9bp]two\xx) {\va};
    \fi
    \node[sm,text=figBlue,fill=white,inner sep=.62bp] at ([yshift=9bp]zed\xx) {\vb};
  \fi
}
\draw[dTwo] (43,49)--(63,49);
\draw[boxmark] (50.8,46.8) rectangle (55.2,51.2);
\node[sm,anchor=west] at (67,49) {D2};
\draw[dZed] (43,63)--(63,63);
\draw[dotmark] (53,63) circle (2.45bp);
\node[sm,anchor=west] at (67,63) {DZ};
\end{scope}
\node at (289,3) {Load};
\end{tikzpicture}%
}
\caption{Effect of longer cycles. (a) Direct repair rates by fixed fraction $f$, conflict count $k$ and achieved load. Each setting $(f,k)$ contains 96, 77 and 62 states at low, middle and high load, respectively. (b) Direct repair rates pooled over the three settings.}\label{fig:ablation}
\end{figure}

Allowing longer cycles raises the direct repair rate at high load from $33.3\%$ to $60.2\%$, while the rate at low load changes from $89.2\%$ to $88.5\%$ (Fig.~\ref{fig:ablation}(b)). At high load, with $60\%$ of positions fixed and one conflict, neither endpoint admits a safe transposition in 32 of the 62 states. The direct phase of \dz\ repairs 18 of these 32 states. With four conflicts and the same fixed fraction, the high-load direct count increases from 6 to 25 out of 62 (Fig.~\ref{fig:ablation}(a)).

\begin{table}[!htbp]
\caption{Repair performance at high load ($N=186$). Fallback repairs are successful repairs by \base\ after a failed direct search. The time ratio is the median paired CPU time of the row method relative to \dz\ on common successes.}\label{tab:ablation}
\setlength{\tabcolsep}{3pt}
\begin{tabular*}{\textwidth}{@{\extracolsep{\fill}}lrrrrr@{}}
\toprule
 & \multicolumn{3}{c}{Successful repairs} & &\\
\cmidrule(lr){2-4}
Method & Direct & Fallback & Total & Calls to \base & Time ratio\\
\midrule
\base & -- & -- & 109 & -- & 4.41\\
\dtwo & 62 & 49 & 111 & 124 & 1.23\\
\zfull & \textbf{112} & 7 & \textbf{119} & 74 & 1.52\\
\dz & \textbf{112} & 7 & \textbf{119} & 74 & 1.00\\
\dc & 107 & 10 & 117 & 79 & 1.06\\
\bottomrule
\end{tabular*}
\end{table}

At high load, \dz\ converts 42 fallback repairs into direct repairs and recovers eight failures of \dtwo\ (Table~\ref{tab:ablation}). The additional search in \dc\ yields three wins and five losses against \dz.

The variants \zfull\ and \dz\ repair the same 119 high-load states, with a median paired CPU time ratio of 1.52. On 560 successful direct traces of \dc, replayed in random order outside the solver timer, both verification procedures produce identical adjacency lists and touched sets. Delta replay is faster on 521 traces. Its median speedup is 2.55 on the 488 traces affecting at most $75\%$ of the lists and 1.71 on the remaining 72.

\FloatBarrier


\section{Conclusions}\label{sec:conclusions}

A repair algorithm must restore feasibility quickly while preserving as much of the current solution as possible. In graph packing, even a single conflict can force arbitrarily many vertices to move. Our central idea is to search globally where assignments interact and repair locally wherever safe exchanges exist.

We develop two complementary algorithms based on this idea. Our decomposition algorithm identifies decisions that can be made independently and reduces a global search to smaller optimization problems. Our cycle-based algorithm searches for short safe exchanges and updates only the affected part of the graph. The transposition selection rule further reduces the cost of successive exchanges.

The computational results demonstrate the benefits of these approaches. Decomposition achieves approximately a $2\times$ speedup in median wall time on instances with independent copies. At high load, longer cycles increase the direct repair rate by a factor of $1.81$, while delta replay achieves a median paired speedup of $1.52\times$ over full relabeling in total CPU time. On SuiteSparse, our cycle-based algorithm achieves a median paired speedup of $2.26\times$ over \base\ on common first repairs, rising to $3.66\times$ at high load. At least $95.5\%$ of its successful first repairs are certified optimal. For simultaneous conflicts, the transposition selection rule more than doubles the number of optimal repairs and reduces the mean optimality gap by approximately $65\%$.

A remaining challenge is to retain the efficiency of cycle search when several dependent cycles must be applied simultaneously. Our algorithms provide two complementary foundations for this direction. Decomposition makes global optimization more tractable, while cycle search delivers fast online repairs with small and often optimal recourse.

\FloatBarrier

\backmatter
\section*{Statements and Declarations}

\noindent\textbf{Funding}\quad Manting Guo and Peiru Kuang were supported by the Shanghai Institute for Mathematics and Interdisciplinary Sciences (Grant No.~SIMIS-ID-26-AMS-003). Yan Wang was supported by the National Key R\&D Program of China (Grant No.~2022YFA1006400) and the National Natural Science Foundation of China (Grant No.~12571376).

\smallskip\noindent\textbf{Competing interests}\quad The authors declare that they have no competing financial or non-financial interests relevant to this work.

\smallskip\noindent\textbf{Author contributions}\quad All authors contributed to the formulation of the problem, the theoretical analysis, the design of the algorithms and the interpretation of the computational results. All authors contributed to the preparation and revision of the manuscript and approved its final version.

\smallskip\noindent\textbf{Data availability}\quad The public graphs were obtained from the SuiteSparse Matrix Collection~\cite{davis}, the DIMACS/COLOR archive~\cite{dimacs,colorarchive} and SNAP~\cite{snap}.

\smallskip\noindent\textbf{Use of artificial intelligence}\quad The authors used ChatGPT (OpenAI) as a supplementary tool, including assistance with code implementation and checking mathematical arguments. The authors take full responsibility for the accuracy and integrity of the work.

\begin{appendices}
\setcounter{figure}{9}
\renewcommand{\thefigure}{\arabic{figure}}
\section{Sharpness of the recourse degree threshold}\label{app:sharp}

We give the family used in Sect.~\ref{sec:bounds}. Figure~\ref{fig:sharp} illustrates the construction.

\begin{figure}[H]
\centering
\resizebox{.80\linewidth}{!}{%
\begin{tikzpicture}[every node/.style={font=\small},
 box/.style={draw=Ink,rounded corners=2pt,minimum width=25mm,minimum height=10mm,align=center,fill=white,line width=.7pt}]
  \node[box,fill=black!7] (C) at (0,0) {$C$\\$t+1$};
  \node[box] (A) at (-4.0,0) {$A$\\$a-t$};
  \node[box] (Z) at (4.0,0) {$Z$\\$b-t$};
  \node[box] (U) at (-4.0,-2.1) {$\bigcup_{u\in A}U_u$\\$b(a-t)$};
  \node[box] (W) at (4.0,-2.1) {$\bigcup_{v\in Z}W_v$\\$a(b-t)$};
  \draw[rededge] (A)--node[above,font=\scriptsize]{complete} (C);
  \draw[blueedge] (C)--node[above,font=\scriptsize]{complete} (Z);
  \draw[blueedge] (A)--node[left,font=\scriptsize]{private stars} (U);
  \draw[rededge] (Z)--node[right,font=\scriptsize]{private stars} (W);
  \node[below=2pt of C] {common clique};
  \draw[rededge] (-1.95,-2.45)--(-1.3,-2.45) node[right,Ink] {$R$};
  \draw[blueedge] (.6,-2.45)--(1.25,-2.45) node[right,Ink] {$B$};
 \path ([xshift=-3pt,yshift=-3pt]current bounding box.south west)
    rectangle ([xshift=3pt,yshift=3pt]current bounding box.north east);
\end{tikzpicture}%
}
\caption{The construction of Theorem~\ref{thm:sharp}. The core $C$ is a clique in both graphs. Solid edges denote red adjacencies and dashed edges denote blue adjacencies}\label{fig:sharp}
\end{figure}
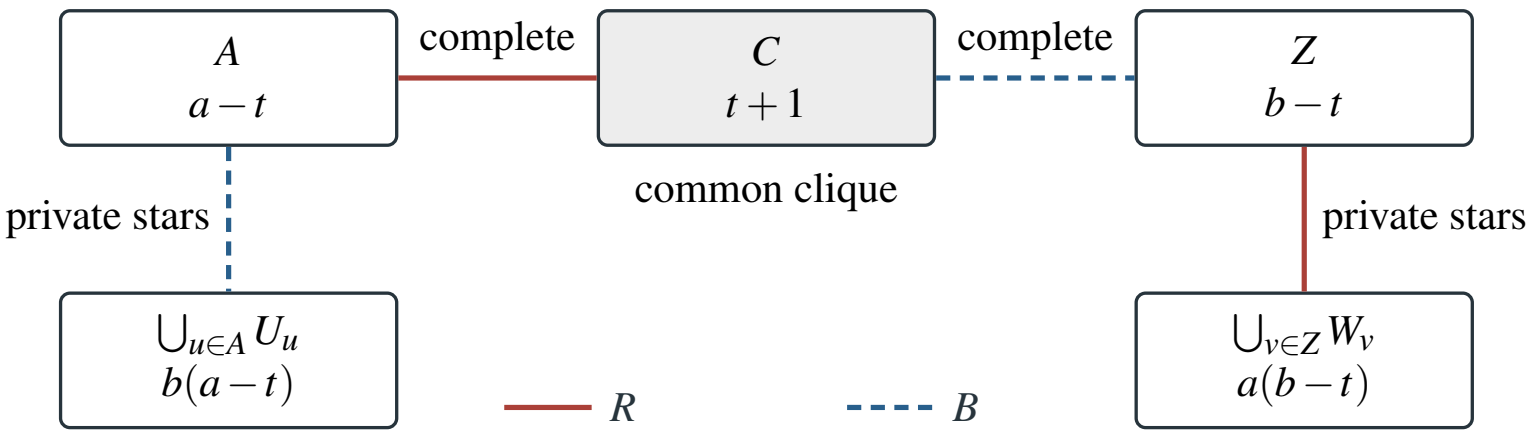

\begin{theorem}\label{thm:sharp}
For integers $t\ge1$ and $a,b\ge t+1$, there exist packable graphs of maximum degrees $a$ and $b$, respectively, on $n=2ab-(t-1)(a+b+1)$ free positions such that $\tau=t$ and $2t<\OPT(R,B,\varnothing,\varnothing)\le3t$.
\end{theorem}
\begin{proof}
Take disjoint sets $C,A,Z$ with $|C|=t+1$, $|A|=a-t$ and $|Z|=b-t$. For each $u\in A$ take a private set $U_u$ of $b$ vertices, and for each $v\in Z$ a private set $W_v$ of $a$ vertices. All these sets are disjoint from one another and from $C,A,Z$. Both graphs contain the clique on $C$. In the red graph join every vertex of $C$ to every vertex of $A$ and each $v\in Z$ to all vertices of $W_v$. In the blue graph join every vertex of $C$ to every vertex of $Z$ and each $u\in A$ to all vertices of $U_u$. There are no other edges. The maximum degrees are $a,b$ and the total order is $t+1+(a-t)+(b-t)+b(a-t)+a(b-t)=2ab-(t-1)(a+b+1)$. The only common edges form the clique on $C$, giving $\tau=t$.

Suppose a repair $\pi$ has support of size at most $2t$. At most one core vertex can have image in $C$, since $C$ is a clique in both graphs. At least $t$ core vertices must map outside $C$, and the same number of outside vertices must map into $C$. The support therefore comprises precisely these $2t$ vertices, with one fixed core vertex $c$. No vertex of $A$ can map into $C$, because it is red-adjacent to $c$. No vertex of $Z$ can be the image of a moving core vertex, because it is blue-adjacent to $c$. The outside positions used as images and as sources are the same set, so all positions in $A\cup Z$ are fixed. A vertex of $U_u$ cannot be the image of a core vertex because its parent $u$ is fixed and red-adjacent to the core. A vertex of $W_v$ cannot map into $C$ because its parent $v$ is fixed and blue-adjacent to $C$. Hence the required outside set of positions is contained both in $\bigcup_vW_v$ and in $\bigcup_uU_u$, which are disjoint. This contradicts $t\ge1$.

For the upper bound, choose $t$ distinct vertices $w_1,\ldots,w_t$ from the sets $W_v$ and $t$ distinct vertices $u_1,\ldots,u_t$ from the sets $U_u$. These choices are possible since $a,b\ge t+1$. Enumerate all but one core vertex as $c_1,\ldots,c_t$ and apply $(c_i,w_i,u_i)$ for $1\le i\le t$. The moved core vertices have blue-isolated images. A red edge from $Z$ to a moved $W$ vertex has its image between $Z$ and a vertex in a set $U_u$, which is not blue. All other red edges also avoid the blue graph, by construction. Thus these disjoint cycles give a repair with recourse $3t$.
\end{proof}

In the case $t=1$, the order is $2ab$, and the optimum is three. Thus the strict inequality in Theorem~\ref{thm:positive} is necessary for a universal $2\tau$ recourse guarantee depending only on the free-pool size and maximum degrees, even among packable inputs.

\section{A quantitative packing bound by simultaneous exchanges}\label{app:bec}

For unrestricted packing, the Bollob\'as--Eldridge--Catlin conjecture concerns the existence of a feasible assignment. Here we require a local change from the current assignment. We give a quantitative bound for the support of such a change. The argument uses red--blue links as in \cite{kaulyu,CBK}. We allow $R$ and $B$ to have common edges throughout. All logarithms are natural.

The proof of Theorem~\ref{thm:layer} has three steps. For a set $W$ we first find assignments with no obstructions in $W$ and few obstructions elsewhere. When no short cycle of these assignments is available, we use pairs of assignments with a common obstruction and arrange to move that obstruction as well. Finally we partition the free vertices into layers and deal with the outstanding obstructions in decreasing order of their layers.

In addition to the conclusions of Theorem~\ref{thm:layer}, the parameters can be chosen so that, as $r\downarrow0$,
\begin{equation}\label{eq:threshold}
    \log M(r)\leq\log D_*(r)\leq
    \frac{1}{r}\left(\log\frac1r+\frac12\log\log\frac1r+O(1)\right).
\end{equation}

For $0<r\le10^{-3}$ our choice is $\eta(r)=\tfrac12(r/(100+\log(1/r)))^8$. It is small even for the largest $r$ in this interval. Theorem~\ref{thm:layer} gives a bounded change at a specified position. It does not require a single cycle or a cycle of zero arcs.

\begin{corollary}\label{thm:main}
Let $D(r)$ be the least integer such that all pairs of graphs with $ab\le(1-r)n$ and $d\ge D(r)$ pack, with no prescribed fixed vertices. Then $D(r)\le D_*(r)$. In particular, for sufficiently large $d$, two graphs pack whenever
\begin{equation}\label{eq:bec}
 ab\le\left(1-\frac{\log\log d}{\log d}\right)n.
\end{equation}
For each fixed $0<\varepsilon<1/2$ the numerator in \eqref{eq:bec} can be replaced by $\log\log d-(1/2-\varepsilon)\log\log\log d$ for all sufficiently large $d$.
\end{corollary}
\begin{proof}
Take $F=\varnothing$ in Theorem~\ref{thm:layer}. With $t=\log\log d$ and $r=(t-c\log t)/\log d$, where $0\le c<1/2$ is fixed, we have $\log(1/r)=t-\log t+o(1)$. Hence $r\log D_*(r)\le t-\tfrac12\log t+O(1)<r\log d$ for large $d$. The choices $c=0$ and $c=1/2-\varepsilon$ give the two assertions.
\end{proof}

\subsection{Counting links across sparse cuts}\label{sec:auxiliary}

For a digraph $D$ let $N_D^+(x)$ and $N_D^-(x)$ denote the out- and in-neighborhoods of $x$, respectively. Write $d_D^\pm(x,S)=|N_D^\pm(x)\cap S|$, omitting $S$ for the whole vertex set. We use $\delta^+(D)$ and $\delta^-(D)$ for the corresponding minimum degrees. We call $z\in L(x,y)=N_R(x)\cap N_B(y)$ a red--blue link from $x$ to $y$. Let $M_{xy}=|L(x,y)|$ and $m_{xy}(W)=|L(x,y)\cap W|$. A common edge may contribute to $M_{xx}$, which is included in the following row and column bounds. For every $x\in V$, we have $\sum_{y\in V}M_{xy}=\sum_{z\in N_R(x)}|N_B(z)|\le ab$. Similarly, $\sum_{x\in V}M_{xy}\le ab$ for every $y\in V$.

Fix $0<r\le10^{-3}$ and assume $ab\le(1-r)n$. For each $W\subseteq V$, we define a digraph that encodes ordered pairs with no links in $W$ and few links outside $W$. Let $\beta=r/(100+\log(1/r))$ and $K(W)=\ceil{64/(\sqrt\beta+1-|W|/n)}$. Define a digraph $D_W$ on $V$ by including the arc $x\to y$ whenever $x\ne y$, $m_{xy}(W)=0$ and $M_{xy}\le K(W)$. Every missing arc $x\to y$ with $x\ne y$ satisfies $M_{xy}\ge1$. The row and column sum bounds therefore imply $\delta^+(D_W),\delta^-(D_W)\ge n-1-ab\ge rn-1$.

For a digraph $D$, let $e_D(S,T)$ denote the number of arcs from $S$ to $T$. For a graph $G$, write $G[S]$ for the subgraph induced by $S$ and $e_G(S)=|E(G[S])|$. The following lemma shows that, when the outgoing cut of $S$ and the incoming cut of $T$ are sufficiently sparse in $D_W$, many pairs of ordered pairs in $S\times T$ share a unique link in $W$.

\begin{lemma}\label{lem:links}
Let $S,T\subseteq V\setminus W$ be disjoint, with $|S|,|T|\ge\beta n$ and $|S|+|T|\ge rn$. Suppose that
\begin{itemize}
    \item[(i)] $e_{D_W}(S,V\setminus S)+e_{D_W}(S,T)\le(r-\beta)|S|n$, and
    \item[(ii)] $e_{D_W}(V\setminus T,T)+e_{D_W}(S,T)\le(r-\beta)|T|n$.
\end{itemize}
Then at least $\beta^5n^3$ ordered tuples $(s_1,t_1,s_2,t_2,z)\in S\times T\times S\times T\times W$ satisfy $M_{s_it_i}\le K(W)$ and $L(s_i,t_i)\cap W=\{z\}$ for $i=1,2$, with either $s_1s_2\notin E(R)$ or $t_1t_2\notin E(B)$.
\end{lemma}

\begin{proof}
The quantities $p$, $\tau$ and $\lambda$ in this proof are local to the counting argument. Write $|S|=\sigma n$ and $|T|=\tau n$. By interchanging $S$ and $T$ and reversing the colors if necessary, we may assume that $\sigma\le\tau$. Let $pn^2$ be the number of pairs $(s,t)\in S\times T$ with $m_{st}(W)=1$ and $M_{st}\le K(W)$. For each ordered pair $(x,y)$, assign weight $1$ to each link in $W$ and weight $\lambda=2/(K(W)+1)$ to each link outside $W$. If $x\ne y$ and $x\to y\notin E(D_W)$, then either $m_{xy}(W)\ge1$ or $M_{xy}\ge K(W)+1$. Thus every such pair has total link weight at least $1$. This weight is at least $2$ unless $m_{xy}(W)=1$ and $M_{xy}\le K(W)$.

Count each missing arc from $S$ to $V\setminus S$ once and each missing arc from $S$ to $T$ a second time, except for the $pn^2$ exceptional pairs. By (i), the total weight of the red--blue links from $S$ to $V\setminus S$ is therefore at least $|S|(n-|S|)+|S||T|-pn^2-(r-\beta)|S|n$. Each red edge incident with a vertex in $S$ contributes to at most $b$ links from that vertex. Since $S\cap W=\varnothing$, each edge of $R[S]$ is counted twice, and all of its corresponding links have weight $\lambda$. Thus the total weight of the links from $S$ to $V\setminus S$ is at most $b(a|S|-2(1-\lambda)e_R(S))$. Comparing these bounds and using $b\le(1-r)n/a$, we obtain
\begin{equation}\label{eq:red-bound}
\frac{2(1-r)(1-\lambda)e_R(S)}{an}
\le p+\sigma(\sigma-\tau)-\beta\sigma.
\end{equation}
Similarly, counting red--blue links from $V\setminus T$ to $T$ gives
\begin{equation}\label{eq:blue-bound}
\frac{2(1-r)(1-\lambda)e_B(T)}{bn}
\le p+\tau(\tau-\sigma)-\beta\tau.
\end{equation}
By \eqref{eq:red-bound} and $\sigma\le\tau$, we have $p\ge\beta\sigma\ge\beta^2$. The product of the right-hand sides of \eqref{eq:red-bound} and \eqref{eq:blue-bound} is $ (p-\beta\sigma)^2+(\tau-\sigma)^2(p-\sigma\tau) -\beta(\tau-\sigma)(p-\beta\sigma). $ Since $p\le\sigma\tau$, $\sigma\le\tau$ and $p\ge\beta\sigma$, the last two terms are nonpositive. Multiplying \eqref{eq:red-bound} and \eqref{eq:blue-bound} and using $ab\le(1-r)n$, we obtain
\[
4e_R(S)e_B(T)\le
\frac{(p-\beta\sigma)^2n^3}{(1-r)(1-\lambda)^2}.
\]

Since $p>0$, we have $W\ne\varnothing$. For each $z\in W$, let $c_z$ be the number of pairs $(s,t)\in S\times T$ with $M_{st}\le K(W)$ and $L(s,t)\cap W=\{z\}$. By the definition of $p$, we have $\sum_{z\in W}c_z=pn^2$. By the Cauchy--Schwarz inequality, \( \sum_{z\in W}c_z^2\ge\frac{p^2n^4}{|W|}. \) The sum counts precisely the ordered tuples satisfying the link conditions of the lemma. At most $4e_R(S)e_B(T)$ of these tuples satisfy both $s_1s_2\in E(R)$ and $t_1t_2\in E(B)$, since $(s_1,t_1)$ determines $z$ uniquely. Hence the number of required tuples is at least
\begin{equation}\label{eq:tuple-count}
\frac{p^2n^4}{|W|}-4e_R(S)e_B(T)
\ge p^2n^3\left(\frac{n}{|W|}-\frac{(1-\beta\sigma/p)^2}{(1-r)(1-\lambda)^2}\right).
\end{equation}

Let $q=1-|W|/n$. Since $q\ge\sigma+\tau\ge r$, we have $(1-r)n/|W|\ge1+q-r$. Also, $\beta\sigma\le p\le\sigma\tau$ and $\lambda\le1/5$ imply $(1-\beta\sigma/p)^2/(1-\lambda)^2\le1+4\lambda-\beta/\tau$. Using $\tau\le q$, $r\le\sqrt\beta/2$ and $4\lambda\le(q+\sqrt\beta)/8$, we obtain $ \frac{(1-r)n}{|W|}-\frac{(1-\beta\sigma/p)^2}{(1-\lambda)^2} \ge q-r+\frac{\beta}{\tau}-4\lambda \ge\frac78\left(q+\frac{\beta}{q}\right)-\frac58\sqrt\beta \ge\sqrt\beta. $ As $p\ge\beta^2$, it follows from \eqref{eq:tuple-count} that the number of required tuples is at least $\beta^5n^3$.
\end{proof}

Fixing any coordinate of a tuple counted in Lemma~\ref{lem:links} leaves at most $(ab)^2\le n^2$ choices for the remaining coordinates. If $z$ is fixed, each pair $(s_i,t_i)$ has at most $ab$ choices. If $s_1$ is fixed, there are at most $a$ choices for $z$, then at most $b$ for $t_1$ and at most $ab$ for $(s_2,t_2)$. The other coordinates are handled symmetrically. Moreover, since $(s_1,t_1)$ determines $z$ uniquely, at most $bn^2$ tuples have $s_1=s_2$ and at most $an^2$ tuples have $t_1=t_2$.

\subsection{Short paths with excluded vertices}\label{sec:paths}
We next find short directed cycles and paths in $D_W$ whose vertices can be chosen to avoid prescribed sets. For the remainder of the proof assume $n\ge\beta^{-8}$ and set $\nu=r\beta/200$ and $P_0=\ceil{10/\beta^3}$. Note that $\nu\ge\beta^2/2$. All digraphs considered here are loopless and have no parallel arcs.

\begin{lemma}\label{lem:digraph}
Let $D$ be a digraph on $n$ vertices with $\delta^+(D),\delta^-(D)\ge rn-1$. There exist two families $\mathcal A$ and $\mathcal B$ of subsets of $V=V(D)$, with $|\mathcal A|,|\mathcal B|\le2/r$, satisfying the following properties.
\begin{enumerate}[label=\textup{(\roman*)}]
\item For every $A\in\mathcal A$, we have $|A|\ge(r-\beta)n$ and $e_D(A,V\setminus A)\le2\nu n|V\setminus A|$. Let $A'=\{x\in A:d_D^+(x,V\setminus A)\le rn/4\}$. Then $|A\setminus A'|\le\beta n$. For every $B\in\mathcal B$, we have $|B|\ge(r-\beta)n$ and $e_D(V\setminus B,B)\le2\nu n|V\setminus B|$. Let $B'=\{x\in B:d_D^-(x,V\setminus B)\le rn/4\}$. Then $|B\setminus B'|\le\beta n$.
\item For every $A\in\mathcal A$, each vertex of $A'$ lies on a directed cycle of length at most $2\ceil{\sqrt{|A|/(\nu n)}}+2$. Similarly, for every $B\in\mathcal B$, each vertex of $B'$ lies on a directed cycle of length at most $2\ceil{\sqrt{|B|/(\nu n)}}+2$.
\item For every $w\in V$, there exist $A(w)\in\mathcal A$ and $B(w)\in\mathcal B$ such that for every $s\in A(w)\setminus\{w\}$ and $t\in B(w)\setminus\{w\}$, there are directed paths from $w$ to $s$ and from $t$ to $w$, each of length between $2$ and $P_0$.
\end{enumerate}
In the constructions in (ii) and (iii), at each vertex-selection step the next vertex may be chosen outside any prescribed set of fewer than $\nu n$ vertices, including all endpoints and previously selected vertices that must be avoided. The sets $A(w)$ and $B(w)$ are independent of these exclusions.
\end{lemma}

\begin{proof}
By symmetry, it suffices to construct $\mathcal A$ and prove the corresponding assertions. Consider the inclusion-minimal sets $A\subseteq V$ satisfying $|A|\ge\beta n$ and $e_D(A,V\setminus A)\le2\nu n|V\setminus A|$. Thus every such set satisfies the minimality condition
\[
e_D(Y,V\setminus Y)>2\nu n|V\setminus Y|
\quad\text{for every }Y\subsetneq A
\text{ with }|Y|\ge\beta n.
\]
Such a set exists because $V$ satisfies the size and cut conditions. For every $x\in A$, we have $d_D^+(x,V\setminus A)\ge\delta^+(D)-|A|+1\ge rn-|A|$. Hence $|A|(rn-|A|)\le e_D(A,V\setminus A)\le2\nu n^2$. If $\beta n\le|A|<(r-\beta)n$, then $|A|(rn-|A|)\ge\beta(r-\beta)n^2>2\nu n^2$, a contradiction. Thus $|A|\ge(r-\beta)n$. For each such $A$, define $A'$ as in (i). Then $|A\setminus A'|\le4e_D(A,V\setminus A)/(rn)\le8\nu n/r\le\beta n$. Therefore $|A'|\ge(r-2\beta)n$ and $d_D^+(x,A)\ge\delta^+(D)-rn/4\ge3rn/4-1\ge\beta n$ for every $x\in A'$.

For every proper subset $Y\subsetneq A$ with $|Y|\ge\beta n$, the minimality condition gives $e_D(Y,V\setminus Y)>2\nu n|V\setminus Y|$. Since $Y\subseteq A$, we also have $e_D(Y,V\setminus A)\le2\nu n|V\setminus A|$. It follows that
\begin{equation}\label{eq:cut}
\begin{aligned}
e_D(Y,A\setminus Y)
&=e_D(Y,V\setminus Y)-e_D(Y,V\setminus A)\\
&>2\nu n\bigl(|V\setminus Y|-|V\setminus A|\bigr)\\
&=2\nu n|A\setminus Y|.
\end{aligned}
\end{equation}
Applying~\eqref{eq:cut} to $Y=A\setminus\{x\}$ gives $d_D^-(x,A)>2\nu n$ for every $x\in A$, since $|A|-1\ge\beta n$.

Let $\mathcal A$ be an inclusion-maximal family of the inclusion-minimal sets defined above, such that distinct members intersect in fewer than $\beta n$ vertices. For distinct $A_1,A_2\in\mathcal A$, let $A'_i=\{x\in A_i:d_D^+(x,V\setminus A_i)\le rn/4\}$ for $i=1,2$. If $x\in A'_1\cap A'_2$, then $d_D^+(x)\le |A_1\cap A_2| +d_D^+(x,V\setminus A_1) +d_D^+(x,V\setminus A_2) <\beta n+rn/2<rn-1\le\delta^+(D)$, a contradiction. Thus the sets $A'$ are pairwise disjoint, and $|\mathcal A|\le1/(r-2\beta)\le2/r$. This proves (i). By maximality, each inclusion-minimal set $C$ satisfying the size and cut conditions has $|C\cap A|\ge\beta n$ for some $A\in\mathcal A$.

\begin{claim}\label{cl:expansion}
Let $A\in\mathcal A$ and $Y_0\subseteq A$ with $|Y_0|\ge\beta n$. For $i\ge0$, define
\[
Y_{i+1}=Y_i\cup\{y\in A:d_D^-(y,Y_i)\ge\nu n\}.
\]
Then $Y_{2k}=A$, where $k=\ceil{\sqrt{|A|/(\nu n)}}$.
\end{claim}

Let $z_i=|A\setminus Y_i|$ denote the number of vertices not yet reached after step $i$. For $i\ge1$, every vertex in $Y_{i+1}\setminus Y_i$ has fewer than $\nu n$ in-neighbors in $Y_{i-1}$ and hence at most $\nu n+z_{i-1}-z_i$ in-neighbors in $Y_i$. Moreover, every vertex in $A\setminus Y_{i+1}$ has fewer than $\nu n$ in-neighbors in $Y_i$. Thus
\begin{align*}
e_D(Y_i,A\setminus Y_i)
&\le(\nu n+z_{i-1}-z_i)(z_i-z_{i+1})
+\nu nz_{i+1}\\
&=(z_{i-1}-z_i)(z_i-z_{i+1})+\nu nz_i.
\end{align*}
Since $|Y_i|\ge|Y_0|\ge\beta n$, it follows from~\eqref{eq:cut} that whenever $z_i>0$, we have $e_D(Y_i,A\setminus Y_i)>2\nu nz_i$. For $z_i>0$, combining these bounds gives $(z_{i-1}-z_i)(z_i-z_{i+1})>\nu nz_i$. Hence $z_i>z_{i+1}$ and
\[
z_{i-1}\ge z_i+\frac{\nu nz_i}{z_i-z_{i+1}}
\ge(\sqrt{z_{i+1}}+\sqrt{\nu n})^2,
\]
where the last inequality follows from the arithmetic--geometric mean inequality. It follows that $\sqrt{z_{i-1}}-\sqrt{z_{i+1}}\ge\sqrt{\nu n}$. Thus the square root of the number of remaining vertices decreases by at least $\sqrt{\nu n}$ every two steps.

Suppose that $z_{2k}>0$. Summing $\sqrt{z_{i-1}}-\sqrt{z_{i+1}} \ge\sqrt{\nu n}$ over $i=1,3,\ldots,2k-1$, we obtain $\sqrt{z_0}-\sqrt{z_{2k}}\ge k\sqrt{\nu n} \ge\sqrt{|A|}\ge\sqrt{z_0}$, a contradiction. Therefore $Y_{2k}=A$.\hfill $\blacksquare$

\medskip

Fix $A\in\mathcal A$ and $w\in A'$. Let $Y_0=N_D^+(w)\cap A$. Since $|Y_0|\ge\beta n$, Claim~\ref{cl:expansion} gives $Y_{2k}=A$, where $k=\ceil{\sqrt{|A|/(\nu n)}}$. Moreover, $d_D^-(w,A)>2\nu n$, so we may choose $y\in N_D^-(w)\cap A$. For each $v\in A$, let $h(v)$ be the smallest index $i$ such that $v\in Y_i$. By the definition of the expansion process, every vertex $v$ with $h(v)\ge1$ has at least $\nu n$ in-neighbors in $Y_{h(v)-1}$. Starting from $y$, repeatedly choose an in-neighbor with smaller $h$ until reaching some $x\in Y_0$. Reversing the order of the chosen vertices yields a directed path from $x$ to $y$ of length at most $2k$ (possibly zero). At each selection, we exclude $w$, so the path avoids $w$. Together with the arcs $w\to x$ and $y\to w$, we obtain a directed cycle through $w$ of length at most $2k+2$, proving (ii).

To prove (iii), let $Y_0=N_D^+(w)$ and apply the expansion rule in Claim~\ref{cl:expansion} with $V$ in place of $A$. Since $d_D^-(y,Y_i)<\nu n$ for every $y\in V\setminus Y_{i+1}$, we have $e_D(Y_i,V\setminus Y_i) \le n|Y_{i+1}\setminus Y_i| +\nu n|V\setminus Y_i|$. Thus, whenever $e_D(Y_i,V\setminus Y_i)>2\nu n|V\setminus Y_i|$, we have $|Y_{i+1}\setminus Y_i|>\nu|V\setminus Y_i|$. If $|V\setminus Y_i|<rn/2$, then $d_D^-(y,Y_i)\ge\delta^-(D)-|V\setminus Y_i|+1 >rn/2>\nu n$ for every $y\in V\setminus Y_i$. Hence $Y_{i+1}=V$. Thus, until $e_D(Y_i,V\setminus Y_i)\le2\nu n|V\setminus Y_i|$, each expansion step either reaches all of $V$ or adds more than $\nu rn/2$ vertices. Therefore the cut inequality holds for some $i\le\ceil{2/(\nu r)}$.

Since $|Y_i|\ge|Y_0|=d_D^+(w)\ge rn-1\ge\beta n$ and $Y_i$ satisfies the cut condition, it contains an inclusion-minimal set $C$ satisfying both conditions. By maximality of $\mathcal A$, some $A\in\mathcal A$ satisfies $|C\cap A|\ge\beta n$. In particular, $|Y_i\cap A|\ge\beta n$. Set $A(w)=A$. By Claim~\ref{cl:expansion}, expansion within $A$ from $Y_i\cap A$ reaches all of $A$ in at most $2\ceil{\sqrt{|A|/(\nu n)}}$ further steps (Figure~\ref{fig:two-stage-expansion}). For backtracking, assign to a vertex its first time of appearance in the global process followed by the local process, keeping the earlier time for vertices in both. A vertex added in the local process has at least $\nu n$ predecessors from earlier steps, as does any vertex added after $Y_0$ in the global process.

For $s\in A(w)\setminus\{w\}$, choose $y\in(N_D^-(s)\cap A)\setminus\{w\}$, which is possible since $d_D^-(s,A)>2\nu n$. As in the proof of (ii), trace back from $y$ to some $x\in Y_0$, choosing vertices distinct from $w$ and $s$. The resulting directed path from $x$ to $y$, together with the arcs $w\to x$ and $y\to s$, gives a directed path from $w$ to $s$ of length between $2$ and $\ceil{2/(\nu r)}+2\ceil{1/\sqrt\nu}+2\le P_0$.

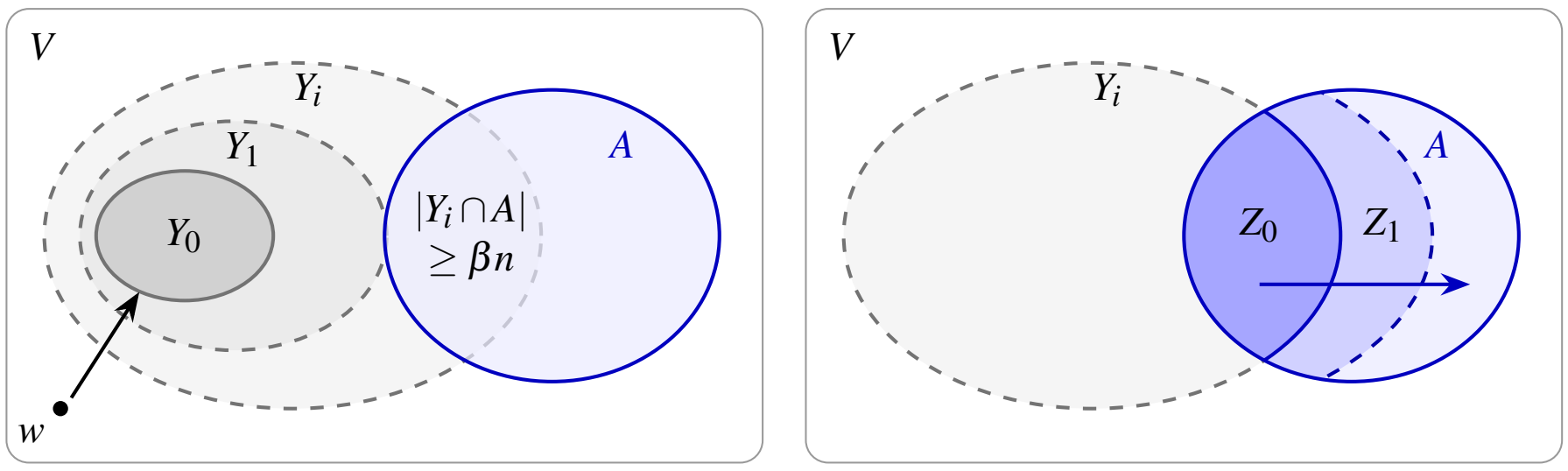
\begin{figure}[htbp]
\centering
\resizebox{119mm}{!}{%
\begin{tikzpicture}[
    scale=0.85,
    >=Stealth,
    every node/.style={font=\small},
    yset/.style={draw=black!55, dashed, thick},
    aset/.style={draw=blue!75!black, thick},
    boundary/.style={draw=black!40, rounded corners=5pt}
]
\begin{scope}
    \draw[boundary] (0,0) rectangle (7,4.2);
    \node at (0.35,3.85) {$V$};
    \fill[black!4] (2.65,2.1) ellipse (2.3 and 1.6);
    \fill[black!8] (2.1,2.1) ellipse (1.42 and 1.06);
    \fill[black!18] (1.65,2.1) ellipse (0.82 and 0.60);
    \draw[yset] (2.65,2.1) ellipse (2.3 and 1.6);
    \draw[yset] (2.1,2.1) ellipse (1.42 and 1.06);
    \draw[black!55,thick] (1.65,2.1) ellipse (0.82 and 0.60);
    \fill[blue!8,opacity=0.7] (5.05,2.1) ellipse (1.55 and 1.35);
    \draw[aset] (5.05,2.1) ellipse (1.55 and 1.35);
    \node at (1.65,2.1) {$Y_0$};
    \node at (2.2,2.9) {$Y_1$};
    \node at (2.8,3.45) {$Y_i$};
    \node[blue!75!black] at (5.7,2.95) {$A$};
    \node[align=center] at (4.3,2.1) {$|Y_i\cap A|$\\$\geq\beta n$};
    \fill (0.5,0.5) circle (2pt);
    \node[below left] at (0.5,0.5) {$w$};
    \draw[->,thick] (0.6,0.6) -- (1.23,1.58);
    \node at (3.5,-0.35) {(a) Expansion in $V$};
\end{scope}
\begin{scope}[xshift=7.4cm]
    \draw[boundary] (0,0) rectangle (7,4.2);
    \node at (0.35,3.85) {$V$};
    \fill[black!4] (2.65,2.1) ellipse (2.3 and 1.6);
    \draw[yset] (2.65,2.1) ellipse (2.3 and 1.6);
    \node at (2.8,3.45) {$Y_i$};
    \fill[blue!6] (5.05,2.1) ellipse (1.55 and 1.35);
    \begin{scope}
        \clip (5.05,2.1) ellipse (1.55 and 1.35);
        \fill[blue!18] (2.65,2.1) ellipse (3.15 and 1.8);
        \draw[blue!65!black,dashed,thick]
            (2.65,2.1) ellipse (3.15 and 1.8);
        \fill[blue!35] (2.65,2.1) ellipse (2.3 and 1.6);
        \draw[blue!75!black,thick]
            (2.65,2.1) ellipse (2.3 and 1.6);
    \end{scope}
    \draw[aset] (5.05,2.1) ellipse (1.55 and 1.35);
    \node at (4.2,2.2) {$Z_0$};
    \node at (5.35,2.2) {$Z_1$};
    \node[blue!75!black] at (5.85,2.95) {$A$};
    \draw[->,blue!75!black,thick] (4.2,1.65) -- (6.15,1.65);
    \node at (3.5,-0.35) {(b) Expansion within $A$};
\end{scope}
 \path ([xshift=-2pt,yshift=-2pt]current bounding box.south west)
    rectangle ([xshift=2pt,yshift=2pt]current bounding box.north east);
\end{tikzpicture}%
}
\caption{Two stages of the expansion in Lemma~\ref{lem:digraph}. (a) The sets $Y_i$ expand in $V$ until the cut inequality holds. (b) Expansion from $Z_0=Y_i\cap A$ in $A=A(w)$ starts with at least $\beta n$ vertices}\label{fig:two-stage-expansion}
\end{figure}

Each selection of a new, unspecified vertex in the backward construction has at least $\nu n$ candidates. Hence a valid choice remains whenever the total number of vertices to be avoided at that step is less than $\nu n$. The prescribed endpoints and previously selected vertices are included in this total whenever they must be avoided. Since $n\ge\beta^{-8}$ gives $\nu n>P_0+2$, the endpoints and previously selected vertices alone never exhaust the supply of candidates. The family $\mathcal A$ and the sets $A(w)$ are determined independently of these exclusions. Applying the same argument to the reverse digraph completes the proof.
\end{proof}

\subsection{Local exchanges}\label{sec:permutations}

For a permutation $\pi$ of $V$, write $X_\pi=\supp\pi=\{x\in V:\pi(x)\ne x\}$ for its \emph{support}. Let $L_\pi=(\bigcup_{x\in X_\pi}L(x,\pi(x)))\setminus X_\pi$ be the set of link vertices outside the support. If $M_{x,\pi(x)}\le K(W)$ for every $x\in X_\pi$, then $|L_\pi|\le\sum_{x\in X_\pi}M_{x,\pi(x)}\le K(W)|X_\pi|$. Our aim is to construct permutations that move a prescribed vertex, have no link vertices in $W$ outside their supports, and map no red edge within their supports to a blue edge.

For $Z\subseteq V$, let $N[Z]$ denote the closed neighborhood of $Z$ in $R\cup B$, so $N[Z]=Z\cup\bigcup_{z\in Z}(N_R(z)\cup N_B(z))$. In particular, $|N[Z]|\le(a+b+1)|Z|$.

Let $E=\ceil{200/\beta^5}$ and $\theta=\beta^8$. For $W\subseteq V$, $w\in W$ and a positive integer $m$, consider the following property, denoted by $\mathsf A(W,w,m)$. The exclusion set $\mathcal Z$ below may include $w$, in which case the exclusion applies to all other moved vertices.

\smallskip
\noindent\textbf{(A)} For every $\mathcal Z\subseteq V$ satisfying $|\mathcal Z|+E(a+b+1)\le\theta n$, there exists a permutation $\pi$ with support $X$ such that $w\in X$, $|X|\le m$ and $(X\setminus\{w\})\cap \mathcal Z=\varnothing$. In addition, $M_{x,\pi(x)}\le K(W)$ for every $x\in X$ and $L_\pi\cap W=\varnothing$. Finally, $\pi(x)\pi(y)\notin E(B)$ for every $xy\in E(R[X])$.

The following lemma provides three bounds on the support sizes of permutations satisfying (A). Let $U=\ceil{100/\sqrt{r\beta}}$ and $U_0=\ceil{100/\sqrt\beta}$.

\begin{lemma}\label{lem:local}
Suppose that $a+b+1\le\theta n$. For every nonempty set $W\subseteq V$, at least one of the following holds.
\begin{enumerate}[label=\textup{(\roman*)}]
\item At least $(r-10\beta)n$ vertices $w\in W$ satisfy \textup{(A)} with $m=U$.
\item At least $2rn/3$ vertices $w\in W$ satisfy \textup{(A)} with $m=U_0$.
\item Every vertex $w\in W$ satisfies \textup{(A)} with $m=E$.
\end{enumerate}
\end{lemma}
\begin{proof}
Fix a nonempty set $W\subseteq V$ and apply Lemma~\ref{lem:digraph} to $D_W$. Let $\mathcal A$ and $\mathcal B$ be the resulting families, with sets $A(w)$ and $B(w)$ for each $w\in V$. For every admissible $\mathcal Z$ in \textup{(A)} and every $Z\subseteq V$ with $|Z|\le E$, the closed-neighborhood bound gives $|\mathcal Z\cup N[Z]|\le\theta n<\nu n$. Thus, when applying Lemma~\ref{lem:digraph}, we may choose each new vertex outside $\mathcal Z\cup N[Z]$, where $Z$ contains the prescribed and previously chosen vertices.

Let $Y$ be the union of the sets $A'$ for $A\in\mathcal A$ and $B'$ for $B\in\mathcal B$. For every $w\in Y\cap W$ and every admissible $\mathcal Z$, Lemma~\ref{lem:digraph}(ii) gives a directed cycle of length at most $U$ in $D_W$ through $w$. Choose its other vertices successively outside $\mathcal Z$ and the closed neighborhoods of the vertices already selected. The support is then independent in $R\cup B$, and the arcs of $D_W$ guarantee the link conditions in \textup{(A)}. Hence the corresponding cyclic permutation satisfies \textup{(A)} with $m=U$. Similarly, every vertex of $W\cap A'$ satisfies \textup{(A)} with $m=U_0$ if $|A|\le2rn$, and the analogous assertion holds for $B'$. We may therefore assume that $|Y\cap W|<(r-10\beta)n$ and that \textup{(ii)} does not hold.

\begin{claim}\label{clm:local-cuts}
For $u\in W$ with $|A(u)\cap B(u)|<\beta n$, the sets $S=A(u)\setminus(W\cup B(u))$ and $T=B(u)\setminus(W\cup A(u))$ satisfy the hypotheses of Lemma~\ref{lem:links}.
\end{claim}

Write $A=A(u)$ and $B=B(u)$. Since $A',B'\subseteq Y$ and $|A\setminus A'|,|B\setminus B'|\le\beta n$, we have $|A\cap W|,|B\cap W|<(r-9\beta)n$ and $|(A\cup B)\cap W|<(r-8\beta)n$. Using $|A\cap B|<\beta n$, we obtain $|A\setminus S|,|B\setminus T|\le(r-8\beta)n$ and $|S|+|T|\ge(r+4\beta)n$.

If $|S|<rn/4$, then $|A|\le|S|+(r-8\beta)n<2rn$ and
\begin{equation*}
|W\cap A'|
\ge |A|-|S|-|A\cap B|-|A\setminus A'|
\ge(3r/4-3\beta)n\ge2rn/3.
\end{equation*}
This contradicts our assumption that \textup{(ii)} does not hold. Similarly, $|T|\ge rn/4$. Thus $|S|,|T|\ge rn/4\ge\beta n$. Together with the preceding bound on $|S|+|T|$, this verifies the size conditions of Lemma~\ref{lem:links}.

Since $T\subseteq V\setminus A$, Lemma~\ref{lem:digraph}(i) gives
\begin{align*}
e_{D_W}(S,V\setminus S)+e_{D_W}(S,T)
&\le |S||A\setminus S|+2e_{D_W}(A,V\setminus A)\\
&\le(r-8\beta)|S|n+4\nu n^2\\
&\le(r-\beta)|S|n.
\end{align*}
The incoming-cut inequality for $T$ follows by applying the same argument to the reverse digraph and $B$. This proves the claim. \hfill $\blacksquare$

\medskip

To prove \textup{(iii)}, fix $w\in W$ and $\mathcal Z$ as in \textup{(A)}. Set $w_0=w$ and choose a sequence of maximum length $k\ge0$ of tuples $(s_j,t_j,s'_j,t'_j,w_{j+1})$, $0\le j<k$, satisfying the following conditions.
\begin{itemize}
    \item The ordered pairs $(A(w_j),B(w_j))$, $0\le j<k$, are distinct, and $|A(w_j)\cap B(w_j)|<\beta n$ for every $j<k$.
    \item Each tuple satisfies the conclusion of Lemma~\ref{lem:links} for the sets $S$ and $T$ specified in Claim~\ref{clm:local-cuts} for $u=w_j$.
    \item Its five entries are distinct and avoid $\mathcal Z\cup N[Z_j]$, where $Z_j$ consists of $w$ and all entries of the preceding tuples.
\end{itemize}

Since $|\mathcal A||\mathcal B|\le4/r^2$, we have $k\le4/r^2$. Let $Z$ consist of $w$ and all vertices of the chosen tuples, so $|Z|=1+5k\le E$. Suppose that $|A(w_k)\cap B(w_k)|<\beta n$ and that $(A(w_k),B(w_k))$ is distinct from all preceding pairs. By Claim~\ref{clm:local-cuts} and Lemma~\ref{lem:links}, there are at least $\beta^5n^3$ candidate tuples for $w_k$. At most $(a+b)n^2+5\theta n^3\le6\theta n^3<\beta^5n^3$ of them have a repeated vertex or meet $\mathcal Z\cup N[Z]$. An admissible tuple would therefore extend the sequence, contradicting the maximality of $k$. Consequently, either $|A(w_k)\cap B(w_k)|\ge\beta n$ or $(A(w_k),B(w_k))=(A(w_j),B(w_j))$ for some $j<k$.

We now construct $k+1$ cyclic permutations, one moving each of $w_0,\ldots,w_k$. For $j<k$, use Lemma~\ref{lem:digraph}(iii) to choose directed paths from $w_j$ to $s_j$ and from $t_j$ to $w_j$ in $D_W$, each of length between $2$ and $P_0$. Choose their internal vertices successively outside $\mathcal Z\cup N[Z]$, adding each newly selected vertex to $Z$. The two paths meet only at $w_j$, and the additional map $s_j\mapsto t_j$ completes a cyclic permutation.

If $|A(w_k)\cap B(w_k)|\ge\beta n$, choose a vertex in $A(w_k)\cap B(w_k)$ outside $\mathcal Z\cup N[Z]$, which is possible since $\theta<\beta$. Add it to $Z$ and join it to $w_k$ in both directions by two internally vertex-disjoint directed paths as above. Otherwise, $(A(w_k),B(w_k))=(A(w_j),B(w_j))$ for some $j<k$, and we use the pair $(s'_j,t'_j)$ to construct the cyclic permutation through $w_k$ in the same way.

The total number of vertices reserved or selected is at most $(k+1)(2P_0+1)+2k\le E$, since each cyclic permutation moves at most $2P_0+1$ vertices and at most two entries of each tuple remain unused. Thus $|Z|\le E$ throughout the construction. In particular, all the required choices outside $\mathcal Z\cup N[Z]$ are possible. The resulting cyclic permutations have pairwise disjoint supports.

Let $\pi$ be the product of these cyclic permutations and $X=\supp\pi$. By construction, $w\in X$, $|X|\le E$ and $(X\setminus\{w\})\cap \mathcal Z=\varnothing$. For every $x\in X$, either $x\to\pi(x)$ is an arc of $D_W$ or $(x,\pi(x))$ is an exceptional pair of the form $(s_j,t_j)$ or $(s'_j,t'_j)$ for some $j<k$. In the latter case, the unique link in $W$ is $w_{j+1}\in X$. Hence $M_{x,\pi(x)}\le K(W)$ for every $x\in X$ and $L_\pi\cap W=\varnothing$.

Finally, suppose that $xy\in E(R[X])$ and $\pi(x)\pi(y)\in E(B)$. The vertex $w_0$ and all vertices selected after the tuples are isolated in $(R\cup B)[X]$. Thus all four vertices $x,y,\pi(x),\pi(y)$ lie in the selected tuples. Since every directed path used in the construction has length at least $2$, the only permutation transitions between tuple vertices are the exceptional maps $s_j\mapsto t_j$ and $s'_j\mapsto t'_j$. Moreover, vertices of distinct tuples are nonadjacent in $R\cup B$. Consequently, $s_js'_j\in E(R)$ and $t_jt'_j\in E(B)$ for some $j$, contradicting Lemma~\ref{lem:links}. This proves \textup{(iii)}.
\end{proof}

\subsection{Layers and a bound on the support}\label{sec:proof}

\begin{proof}[Proof of Theorem~\ref{thm:layer}]
It suffices to consider $0<r\le10^{-3}$. For larger $r$ use the constants for $10^{-3}$. Keep the parameters $\beta,\theta,E,U,U_0$ above. Let $\eta=\theta/2$, $\rho=r-11\beta$, $\rho_0=2r/3-\beta$ and
\begin{equation}\label{eq:constants}
\begin{aligned}
 Q&=\max\{(\log U)/\rho,(\log U_0)/\rho_0\},\\
 M&=\ceil{\frac{66E}{\sqrt\beta}
        \exp\left(Q+\frac{1+\log 66}{\rho_0}\right)},\qquad
 D_*=\ceil{12M/\theta}.
\end{aligned}
\end{equation}
Assume $d\ge D_*$. Since $ab\le(1-r)n$, we have $n\ge d^2\ge\beta^{-8}$ and
\begin{equation}\label{eq:degree}
 (a+b+1)/n\le3/d\le \theta/(4M).
\end{equation}

We partition $P=V\setminus F$ into layers $V_1,\ldots,V_\ell$. At step $i$ let $W_i$ consist of $F$ and all free vertices not yet assigned to a layer. Apply Lemma~\ref{lem:local} to $W_i$. In case (i) take as $V_i$ all free vertices having property $\mathsf A(W_i,w,U)$ and set $m_i=U$. In case (ii) use $U_0$ in place of $U$. The sizes are at least $\rho n$ and $\rho_0n$, respectively, since $|F|\le\eta n\le\beta n$. In case (iii) take all remaining free vertices and set $m_i=E$. Stop as soon as the free vertices are exhausted. The fixed vertices belong to every $W_i$. Consequently an exterior link outside $W_i$ is always a free vertex in an earlier layer.

Write $K_i=K(W_i)$. For all layers except a possible final layer from case (iii), we have $\log m_i\le Q|V_i|/n$. Thus $\sum_i\log m_i\le Q+\log E$. Also $1+K_1\le66/\sqrt\beta$. As $\rho\ge\rho_0$, the first $i-1$ layers together have at least $(i-1)\rho_0n$ vertices for $2\le i\le\ell$. Hence $1+K_i\le66/((i-1)\rho_0)$. Integrating the decreasing function $\log(66/(\rho_0 x))$ over $(0,1/\rho_0]$ gives
\[
 \sum_{i=2}^{\ell}\log(1+K_i)\le(1+\log66)/\rho_0.
\]
Define $H_0=1$ and $H_i=m_i(1+K_i)H_{i-1}$. The preceding estimates give $H_\ell\le M$.

Fix a free vertex $w$. We construct permutations on disjoint supports, always computing the links in the original pair $R,B$ of this construction. Let $X$ be the union of the supports chosen so far and $Y$ the vertices that still have to move. Initially $X=\varnothing$ and $Y=\{w\}$. We maintain disjoint subsets $X,Y$ of $P$ satisfying
\begin{equation}\label{eq:support-budget}
 |X|+\sum_{i=1}^\ell H_i|Y\cap V_i|\le H_\ell.
\end{equation}
Choose $x\in Y\cap V_i$ in a layer of largest index meeting $Y$. Define $Z=X\cup(Y\setminus\{x\})$ and $\mathcal Z=F\cup N[Z]$. Since $|Z|\le M$ and $E\le M$, \eqref{eq:degree} gives
\[
 |\mathcal Z|+E(a+b+1)\le |F|+(M+E)(a+b+1)\le\theta n.
\]
Property $\mathsf A(W_i,x,m_i)$ gives a permutation $\sigma$ moving $x$, with $|X_\sigma|\le m_i$ and $X_\sigma\setminus\{x\}$ disjoint from $\mathcal Z$. Thus $X_\sigma\subseteq P\setminus Z$.

For each $y\in X_\sigma$, at least one of $y$ and $\sigma(y)$ is outside $N[Z]$. A link from $y$ to $\sigma(y)$ is adjacent to both, so it cannot lie in $Z$. The exterior link set $L_\sigma$ lies outside $W_i$ and has size at most $m_iK_i$. Replace $X$ by $X\cup X_\sigma$ and $Y$ by $(Y\setminus\{x\})\cup L_\sigma$. Disjointness is preserved. Each new requirement has weight at most $H_{i-1}$, so the increase on the left of \eqref{eq:support-budget} is at most $m_i+m_iK_iH_{i-1}-H_i\le0$. Each step increases $|X|$. We therefore reach $Y=\varnothing$ with $|X|\le M$ and $L_\sigma\subseteq X$ for every selected $\sigma$.

Let $\pi$ be the product of the selected permutations. To check safety, the inclusion $L_\sigma\subseteq X$ gives condition (i) of Lemma~\ref{lem:safety}. For red edges internal to one support, property $\mathsf A$ gives condition (ii). Suppose a red edge $uv$ joins two supports, with $v$ in the later support. When that support was chosen, all its vertices except the designated vertex avoided the closed neighborhood of the earlier supports. Thus $v$ was the designated vertex and $\pi(v)$ avoids the blue neighborhood of $\pi(u)$. This proves (ii) also for edges joining two supports. Edges disjoint from $X$ may still be conflicts, as permitted by the definition of safety.

If $H[F]$ is edgeless, take a restricted cover of size $\tau$. For each of its vertices still incident with a conflict, apply the construction to the current red graph. Maximum degrees are unchanged. No new conflict arises and every original conflict is eventually removed. The union of the supports has size at most $M\tau$. Finally, with $x=\log(1/r)$, we have $\log U=x+\tfrac12\log x+O(1)$ and $\log U_0=\tfrac12(x+\log x)+O(1)$. Since $\rho=r(1-O(1/x))$ and $\rho_0=r(2/3-O(1/x))$, the first term in the maximum defining $Q$ is larger for sufficiently small $r$. Thus $\log D_*=Q+O(1/r)$ gives \eqref{eq:threshold}.
\end{proof}

For fixed $r$ the existence proof also gives a polynomial-time algorithm. One can enumerate all permutations moving at most $M(r)$ free vertices through a given endpoint and check Lemma~\ref{lem:safety}. Starting with any restricted cover, this takes $n^{O(M(r))}$ time. A cover of size at most $2\tau$ is obtained by taking all forced endpoints adjacent to fixed vertices and then both endpoints of a maximal matching of the remaining conflict graph. This gives recourse at most $2M(r)\tau$ without computing a minimum cover. The size of $M(r)$ limits the practical value of this enumeration.

\end{appendices}
\FloatBarrier

\end{document}